\documentclass[a4paper, oneside, reqno, 12pt]{amsart}
\usepackage{amsmath, amssymb, amsfonts}

\usepackage{subcaption}
\usepackage{fullpage}
\usepackage{textcomp, cmap}
\usepackage{mathtools}

\usepackage[english]{babel}
\usepackage[shellescape,latex]{gmp}

\usepackage[backend=biber, style=alphabetic, sorting=nyt, giveninits=true, maxbibnames=99, doi=false, url=false, isbn=false, eprint=false]{biblatex}

\usepackage{color, xcolor}

\definecolor{myblue}{HTML}{0072B2}
\definecolor{myorange}{HTML}{E69F00}
\definecolor{mygreen}{HTML}{009E73}
\definecolor{myred}{HTML}{D55E00}
\definecolor{mypurple}{HTML}{CC79A7}
\definecolor{myskyblue}{HTML}{56B4E9}

\usepackage{graphicx}
\usepackage{pgf}
\usepackage{pgfplots}
\usepackage{relsize}
\usepackage{wrapfig}
\usepackage{caption}
\usepackage[justification=centering]{caption}
\usepackage{float}

\usepackage{tikz}
\usetikzlibrary{calc, intersections, through, arrows.meta}

\newtheorem{theorem}{Theorem}
\newtheorem{lemma}[theorem]{Lemma}

\newtheorem{observation}[theorem]{Observation}

\theoremstyle{remark}

\newtheorem*{remark*}{Remark}

\DeclareMathOperator{\inter}{int}

\pgfplotsset{compat=1.16}

\usepackage{hyperref}
\hypersetup{colorlinks = true, urlcolor = myblue, linkcolor = myred, citecolor = mygreen}

\title[A Sylvester--Gallai theorem for unit circles]{A Sylvester--Gallai theorem for unit circles}
\author[S. Kiselev, A. Polyanskii]{{Sergey Kiselev and Alexander~Polyanskii}}

\address{Sergei Kiselev} \email{\href{mailto:kiselev.sg@gmail.com}{kiselev.sg@gmail.com}}

\address{Alexander Polyanskii, Department of Mathematics, Emory University, 400 Dowman Drive, Atlanta, GA 30322, USA} \email{\href{mailto:apolian@emory.edu}{apolian@emory.edu}}


\begin{document}
\begin{abstract}
We show that every finite family of unit circles in the plane with at least one intersection point and no tangent pair has an intersection point incident to at most $3$ circles. The number $3$ is the best possible.  This confirms a conjecture of Andr\'as Bezdek.
\end{abstract}

\maketitle

\section{Introduction}

The dual version of the Sylvester--Gallai theorem states that every finite arrangement of lines in the plane that are neither all concurrent nor all parallel has an intersection point incident to exactly two lines; see, for example, \cite[Section 1, Chapter 13]{AignerZiegler2018}. It is natural to ask for analogous statements for arrangements of circles.

The situation for circles is substantially more complicated. Even an arrangement of unit circles with at least one intersecting pair need not have an intersection point incident to exactly two circles; see Figure~\ref{fig:circle-arrangements}. Andr\'as Bezdek conjectured the following: every finite family of unit circles containing an intersecting pair has an intersection point incident to at most three circles; see \cite{Bez92,Bez99}. This conjecture was studied systematically by Noga Alon \textit{et al.}~\cite{ALPS01}, who obtained several partial results.

For pairwise intersecting unit circles, Rom Pinchasi~\cite{Pin02} proved a stronger result: apart from certain configurations of four circles (see Figure~\ref{figure four circles}), there is an intersection point incident to exactly two circles. It is worth mentioning that, using the exceptional configurations, one can easily construct arbitrarily large connected families of unit circles in which every intersection point is incident to three circles.

The conjectured bound of three, however, does not hold without some restriction on tangencies. Hagit Last and Rom Pinchasi~\cite{LP07} constructed a family of unit circles with many tangent pairs for which every intersection point is incident to at least four circles; see Figure~\ref{figure thirteen circles}. Thus, the unrestricted form of Bezdek's conjecture is false.

\begin{figure}[ht]
    \centering

    \begin{subfigure}[b]{0.39\textwidth}
        \centering
        \begin{tikzpicture}[scale=1.5]
            \coordinate (A) at (0.9848,0.1736);
            \coordinate (B) at (-0.5000,0.8660);
            \coordinate (C) at (-0.1736,-0.9848);
            \coordinate (H) at (0.3112,0.0549);

            \coordinate (O1) at (-0.6736,-0.1188);
            \coordinate (O2) at (0.8112,-0.8112);
            \coordinate (O3) at (0.4848,1.0397);
            \coordinate (O4) at (0,0);

            \draw (O1) circle[radius=1];
            \draw (O2) circle[radius=1];
            \draw (O3) circle[radius=1];
            \draw (O4) circle[radius=1];

            \foreach \P in {A,B,C,H}
                \fill (\P) circle[radius=0.75pt];
        \end{tikzpicture}

        \caption{Each intersection point is incident to three unit circles.}
        \label{figure four circles}
    \end{subfigure}
    \hfill
    \begin{subfigure}[b]{0.58\textwidth}
        \centering
        \begin{tikzpicture}[scale=1.3]
            \def\r{1}
            \pgfmathsetmacro{\a}{sqrt(3)/2}

            \coordinate (O) at (0,0);

            \coordinate (A1) at (0,1);
            \coordinate (B1) at (\a,0.5);
            \coordinate (C1) at (\a,-0.5);
            \coordinate (D1) at (0,-1);
            \coordinate (E1) at (-\a,-0.5);
            \coordinate (F1) at (-\a,0.5);

            \coordinate (A2) at (0,2);
            \coordinate (B2) at ({2*\a},1);
            \coordinate (C2) at ({2*\a},-1);
            \coordinate (D2) at (0,-2);
            \coordinate (E2) at ({-2*\a},-1);
            \coordinate (F2) at ({-2*\a},1);

            \foreach \P in {O,A1,B1,C1,D1,E1,F1,A2,B2,C2,D2,E2,F2}
                \draw[line width=0.3pt] (\P) circle[radius=\r];

            \coordinate (P1) at (\a,1.5);
            \coordinate (P2) at ({2*\a},0);
            \coordinate (P3) at (\a,-1.5);
            \coordinate (P4) at (-\a,-1.5);
            \coordinate (P5) at ({-2*\a},0);
            \coordinate (P6) at (-\a,1.5);

            \foreach \P in {O,A1,B1,C1,D1,E1,F1,P1,P2,P3,P4,P5,P6}
                \fill (\P) circle[radius=0.75pt];
        \end{tikzpicture}

        \caption{Each intersection point is\\ incident to at least four unit circles.}
        \label{figure thirteen circles}
    \end{subfigure}

    \caption{}
    \label{fig:circle-arrangements}
\end{figure}

The work~\cite{LP07} is also worth mentioning in the following context. One of the standard corollaries of the Sylvester--Gallai theorem states that if $n$ lines in the plane are pairwise nonparallel and not all concurrent, then they determine at least $n$ intersection points. The same conclusion holds for arrangements of unit circles under additional assumptions. For example, K\'aroly Bezdek and Robert Connelly~\cite{BC88} proved that the number of intersection points determined by a connected finite family of $n$ unit circles without tangent pairs is at least $n$. In~\cite{LP07}, it was shown that the condition of having no tangent pairs can be removed in some sense: the number of intersection points determined by a connected finite family of $n$ unit circles is at least $n-1$. These two results are tight.

In this paper, we confirm the conjecture of Andr\'as Bezdek for families without tangent pairs.  A point is called \textit{light} for a finite family of unit circles, or simply \textit{light}, if it is incident to two or three circles from the family.

Our main result is the following.

\begin{theorem}\label{theorem:main}
Let $\mathcal F$ be a finite family of unit circles in the plane. If $\mathcal F$ contains at least one intersecting pair and no two circles in $\mathcal F$ are tangent, then there is a light point.
\end{theorem}

\subsection*{Structure of the paper} In Section~\ref{section notation}, we introduce notation and state observations about unit circles that we use without proof. In Section~\ref{section proof of theorem}, we prove Theorem~\ref{theorem:main}. In Section~\ref{section discussion}, we briefly discuss some other related problems.

It is worth mentioning that we split the proof of Theorem~\ref{theorem:main} into several steps. A general approach to finding a light point is discussed in Section~\ref{subsection approach}. The crucial geometric observation appears in Section~\ref{subsection geometric step}. For a first reading aimed at understanding how our strategy works, we recommend reading up to and including Section~\ref{subsection non-degenerate case}.

\section{Notation and observations}
\label{section notation}

\subsection{Notation}

For a circle $\sigma$, we denote its center by $o_\sigma$. Let $D_\sigma$ and $\inter D_\sigma$ be the closed and open disks bounded by $\sigma$, respectively.

All arcs of a circle are oriented counterclockwise. Thus, for two distinct points $a,b\in \sigma$, we write $\sigma[ab]$ and $\sigma(ab)$ for the closed and open arcs of $\sigma$ that go from $a$ to $b$ counterclockwise. The half-open arcs $\sigma[ab)$ and $\sigma(ab]$ are defined analogously. For convenience, let $\sigma[aa]$ be the singleton $\{a\}$, and let both $\sigma[aa)$ and $\sigma(aa]$ be empty. (We do not use the notation $\sigma(aa)$ in the paper.) An arc of $\sigma$ is called \emph{short} if its length is less than half the circumference of $\sigma$, and \emph{long} if its length is greater than half the circumference.

Whenever we say that a sequence of points \(a_1,\dots,a_k\) \textit{occurs counterclockwise} on a circle \(\sigma\), we mean that the points can be encountered in the listed order during a single counterclockwise traversal of \(\sigma\). The analogous terminology for an arc of \(\sigma\) refers to traversing that arc counterclockwise from its initial endpoint to its terminal endpoint. Unless explicitly stated otherwise, the points in such a sequence are not required to be distinct. However, instead of a comma, we can also put the symbol \(\ne\) between two consecutive points asserting that those points are distinct. For example, saying that four points \(a_1,a_2\ne a_3,a_4\) occur counterclockwise on \(\sigma\) requires \(a_2\ne a_3\), but permits \(a_1=a_2,a_3=a_4,\) and \(a_4=a_1\).

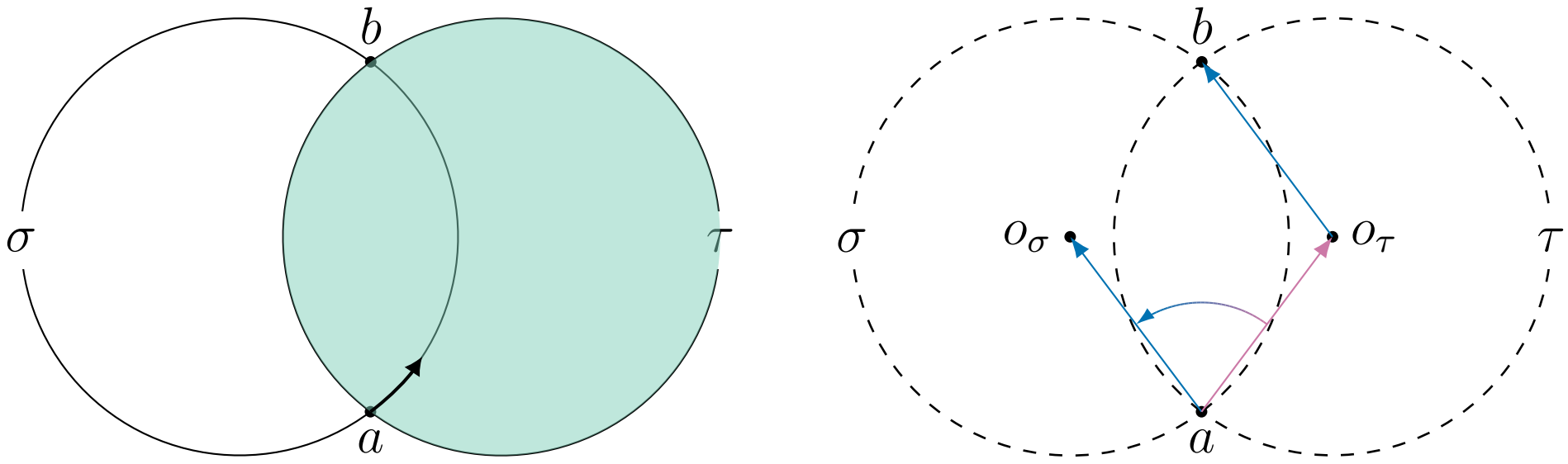
\begin{figure}
    \begin{tikzpicture}[scale=1.75]
    \coordinate (osigma) at (0,0);
    \coordinate (otau) at (1.2,0);
    
    \path[name path=sigma] (osigma) circle [radius=1];
    \path[name path=tau] (otau) circle [radius=1];
    
    \path[overlay, name intersections={of=sigma and tau, by={b,a}}];
    \fill (a)  circle [radius=0.75pt] node[below] {$a$};
    \fill (b) circle [radius =0.75pt] node[above] {$b$};

    \draw
      let
        \p1 = ($(a)-(osigma)$),
        \n1 = {atan2(\y1,\x1)},
    in (a) arc[start angle=\n1, end angle=\n1+360, radius=1]
    node[black, pos=0.65, fill=white] {$\sigma$}; 

    \draw
      let
        \p1 = ($(a)-(otau)$),
        \n1 = {atan2(\y1,\x1)},
    in (a) arc[start angle=\n1, end angle=\n1-360, radius=1]
    node[black, pos=0.65, fill=white] {$\tau$}; 

    \fill[mygreen!50, opacity=0.5]
      let
        \p1 = ($(a)-(otau)$),
        \n1 = {atan2(\y1,\x1)},
    in (a) arc[start angle=\n1, end angle=\n1-360, radius=1]; 

\draw[line width=0.75pt,-{Latex[length=1.5mm,width=1.5mm]}]
  let
    \p1 = ($(a)-(osigma)$),
    \n1 = {atan2(\y1,\x1)}
  in
    (a) arc[
      start angle=\n1,
      end angle=\n1+20,
      radius=1
    ];


    \coordinate (osigma1) at (3.8,0);
    \coordinate (otau1) at (5,0);
    
    \path[name path=sigma1] (osigma1) circle [radius=1];
    \path[name path=tau1] (otau1) circle [radius=1];
    
    \path[overlay, name intersections={of=sigma1 and tau1, by={bb,aa}}];
    \fill (aa)  circle [radius=0.75pt] node[below] {$a$};
    \fill (bb) circle [radius =0.75pt] node[above] {$b$};

    \draw[dashed, line width=0.5pt]
      let
        \p1 = ($(aa)-(osigma1)$),
        \n1 = {atan2(\y1,\x1)},
    in (aa) arc[start angle=\n1, end angle=\n1+360, radius=1]
    node[black, pos=0.65, fill=white] {$\sigma$}; 

    \draw[dashed, line width=0.5pt]
      let
        \p1 = ($(aa)-(otau1)$),
        \n1 = {atan2(\y1,\x1)},
    in (aa) arc[start angle=\n1, end angle=\n1-360, radius=1]
    node[black, pos=0.65, fill=white] {$\tau$}; 

    \fill (osigma1) circle [radius=0.75pt] node [left] {$o_\sigma$};
    \fill (otau1) circle [radius=0.75pt] node [right] {$o_\tau$};

    \draw[myblue, -{Latex}] (aa)--(osigma1);
    \draw[mypurple, -{Latex}] (aa)--(otau1);

\pgfmathanglebetweenpoints
  {\pgfpointanchor{aa}{center}}
  {\pgfpointanchor{otau1}{center}}
\let\startangle\pgfmathresult

\pgfmathanglebetweenpoints
  {\pgfpointanchor{aa}{center}}
  {\pgfpointanchor{osigma1}{center}}
\let\endangle\pgfmathresult

\pgfmathsetmacro{\endangleccw}{
  \endangle < \startangle ? \endangle+360 : \endangle
}

\pgfmathsetmacro{\arrowstart}{\endangleccw-8}

\def\nsteps{30}
\pgfmathtruncatemacro{\laststep}{\nsteps-1}

\foreach \k in {0,...,\laststep}{
  \pgfmathsetmacro{\anglestart}{
    \startangle+(\arrowstart-\startangle)*\k/\nsteps
  }
  \pgfmathsetmacro{\angleend}{
    \startangle+(\arrowstart-\startangle)*(\k+1)/\nsteps
  }
  \pgfmathsetmacro{\mix}{100*\k/\laststep}

  \draw[draw={myblue!\mix!mypurple}]
    ($(aa)+(\anglestart:5mm)$)
    arc[
      start angle=\anglestart,
      end angle=\angleend,
      radius=5mm
    ];
}

\draw[
  myblue,
  -{Latex[length=1.5mm,width=1mm]}
]
  ($(aa)+(\arrowstart:5mm)$)
  arc[
    start angle=\arrowstart,
    end angle=\endangleccw,
    radius=5mm
  ];

    \draw[myblue, -{Latex}] (otau1)--(bb);
    
    \end{tikzpicture}

    \caption{\(\sigma\) points counterclockwise into \(\tau\) at \(a\).}
    \label{figure sigma points counterclockwise into tau}
\end{figure}

Let $\sigma$ and $\tau$ be two distinct unit circles intersecting at two points, and let $a$ be one of them. We say that $\sigma$ \emph{points into} $\tau$ at $a$ \textit{counterclockwise} if, when one starts at $a$ and moves along the arc of $\sigma$ lying inside $D_{\tau}$, one moves counterclockwise; see the left subfigure of Figure~\ref{figure sigma points counterclockwise into tau}. Similarly, we say that $\sigma$ \emph{points into} $\tau$ at $a$ \textit{clockwise} if this direction is clockwise. Note that if $\sigma$ points into $\tau$ at $a$ counterclockwise, then $\tau$ points into $\sigma$ at $a$ clockwise, and vice versa. One can show that a circle $\sigma$ points into $\tau$ at $a$ counterclockwise if and only if the vector \(\overrightarrow{ao_\sigma}\) is obtained from the vector \(\overrightarrow{ao_\tau}\) by a counterclockwise rotation around $a$ through an angle in \((0,\pi)\); see the right subfigure of Figure~\ref{figure sigma points counterclockwise into tau}. Analogously, $\sigma$ points into $\tau$ at $a$ clockwise if and only if this rotation is clockwise.

\subsection{Observations}

Throughout the paper, we regularly use the following three simple observations, which we state without proof.

\begin{observation}
\label{observation short arc in the disk}
If distinct unit circles $\sigma$ and $\tau$ intersect at two distinct points, then the arc $\sigma\cap D_{\tau}$ is short, while the arc $\sigma\setminus \inter D_{\tau}$ is long; see the left subfigure of Figure~\ref{figure sigma points counterclockwise into tau}.
\end{observation}

\begin{observation}
\label{observation vector equalities}
If distinct unit circles $\sigma$ and $\tau$ intersect at two distinct points $a$ and $b$, then \(\overrightarrow{ao_{\sigma}} = \overrightarrow{o_{\tau}b}\); see the blue vector in the right subfigure of Figure~\ref{figure sigma points counterclockwise into tau}.
\end{observation}

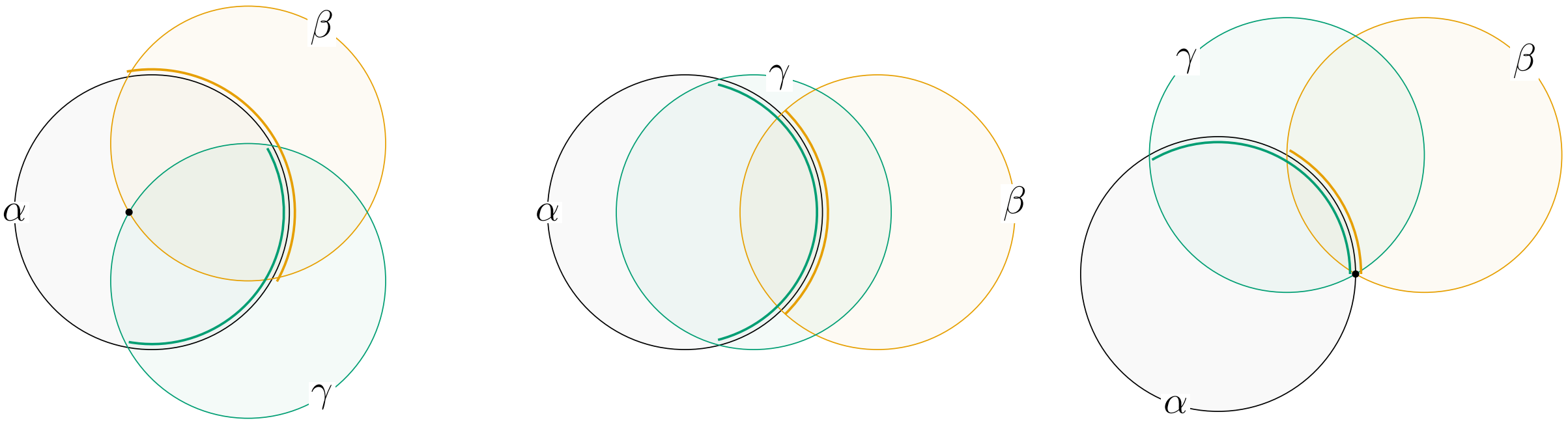
\begin{figure}[h]
\centering

\begin{subfigure}[t]{0.32\textwidth}
\vspace{0pt}
\centering
\resizebox{\linewidth}{!}{%
\begin{tikzpicture}[
  scale=1.5,
  every node/.style={text=black}
]
  \path[use as bounding box]
    (-1.1,-1.55) rectangle (2.55,1.55);

  \coordinate (A1) at (0,0);
  \coordinate (B1) at (0.7,0.5);
  \coordinate (G1) at (0.7,-0.5);

  \coordinate (aA1) at ($(A1)+(1,0)$);
  \coordinate (aB1) at ($(B1)+(1,0)$);
  \coordinate (aG1) at ($(G1)+(1,0)$);

  \coordinate (c1) at (-0.1660254,0);

  \fill[fill opacity=0.025]
    (A1) circle[radius=1];
  \fill[myorange,fill opacity=0.045]
    (B1) circle[radius=1];
  \fill[mygreen,fill opacity=0.045]
    (G1) circle[radius=1];

  \draw[line width=0.35pt]
    let
      \p1 = ($(aA1)-(A1)$),
      \n1 = {atan2(\y1,\x1)}
    in
      (aA1)
      arc[
        start angle=\n1,
        end angle=\n1+360,
        radius=1
      ]
      node[
        black,
        pos=0.50,
        fill=white,
        inner sep=0.7pt
      ] {$\alpha$};

  \draw[myorange,line width=0.35pt]
    let
      \p1 = ($(aB1)-(B1)$),
      \n1 = {atan2(\y1,\x1)}
    in
      (aB1)
      arc[
        start angle=\n1,
        end angle=\n1+360,
        radius=1
      ]
      node[
        black,
        pos=0.16,
        fill=white,
        inner sep=0.7pt
      ] {$\beta$};

  \draw[mygreen,line width=0.35pt]
    let
      \p1 = ($(aG1)-(G1)$),
      \n1 = {atan2(\y1,\x1)}
    in
      (aG1)
      arc[
        start angle=\n1,
        end angle=\n1+360,
        radius=1
      ]
      node[
        black,
        pos=0.84,
        fill=white,
        inner sep=0.7pt
      ] {$\gamma$};

  \draw[mygreen,line width=0.75pt]
    ({-100.1}:0.96)
    arc[
      start angle=-100.1,
      end angle=29.0,
      radius=0.96
    ];

  \draw[myorange,line width=0.75pt]
    ({-29.0}:1.04)
    arc[
      start angle=-29.0,
      end angle=100.1,
      radius=1.04
    ];

  \fill[black]
    (c1) circle[radius=0.75pt];
\end{tikzpicture}%
}
\caption{Crossing in \(\inter D_\alpha\)}
\label{figure three circles crossing}
\end{subfigure}
\hfill
\begin{subfigure}[t]{0.32\textwidth}
\vspace{0pt}
\centering
\resizebox{\linewidth}{!}{%
\begin{tikzpicture}[
  scale=1.5,
  every node/.style={text=black}
]
  \path[use as bounding box]
    (-1.1,-1.55) rectangle (2.55,1.55);

  \coordinate (A2) at (0,0);
  \coordinate (B2) at (1.4,0);
  \coordinate (G2) at (0.5,0);

  \coordinate (aA2) at ($(A2)+(1,0)$);
  \coordinate (aB2) at ($(B2)+(1,0)$);
  \coordinate (aG2) at ($(G2)+(1,0)$);

  \fill[fill opacity=0.025]
    (A2) circle[radius=1];
  \fill[myorange,fill opacity=0.045]
    (B2) circle[radius=1];
  \fill[mygreen,fill opacity=0.045]
    (G2) circle[radius=1];

  \draw[line width=0.35pt]
    let
      \p1 = ($(aA2)-(A2)$),
      \n1 = {atan2(\y1,\x1)}
    in
      (aA2)
      arc[
        start angle=\n1,
        end angle=\n1+360,
        radius=1
      ]
      node[
        black,
        pos=0.50,
        fill=white,
        inner sep=0.7pt
      ] {$\alpha$};

  \draw[myorange,line width=0.35pt]
    let
      \p1 = ($(aB2)-(B2)$),
      \n1 = {atan2(\y1,\x1)}
    in
      (aB2)
      arc[
        start angle=\n1,
        end angle=\n1+360,
        radius=1
      ]
      node[
        black,
        pos=0.01,
        fill=white,
        inner sep=0.7pt
      ] {$\beta$};

  \draw[mygreen,line width=0.35pt]
    let
      \p1 = ($(aG2)-(G2)$),
      \n1 = {atan2(\y1,\x1)}
    in
      (aG2)
      arc[
        start angle=\n1,
        end angle=\n1+360,
        radius=1
      ]
      node[
        black,
        pos=0.22,
        fill=white,
        inner sep=0.7pt
      ] {$\gamma$};

  \draw[mygreen,line width=0.75pt]
    ({-75.5}:0.96)
    arc[
      start angle=-75.5,
      end angle=75.5,
      radius=0.96
    ];

  \draw[myorange,line width=0.75pt]
    ({-45.6}:1.04)
    arc[
      start angle=-45.6,
      end angle=45.6,
      radius=1.04
    ];
\end{tikzpicture}%
}
\caption{No intersection in \(D_\alpha\)}
\label{figure three circles outside}
\end{subfigure}
\hfill
\begin{subfigure}[t]{0.32\textwidth}
\vspace{0pt}
\centering
\resizebox{\linewidth}{!}{%
\begin{tikzpicture}[
  scale=1.5,
  every node/.style={text=black}
]
  \path[use as bounding box]
    (-1.1,-1.10) rectangle (2.55,2.00);

  \coordinate (A3) at (0,0);
  \coordinate (B3) at (1.5,0.8660254);
  \coordinate (G3) at (0.5,0.8660254);

  \coordinate (aA3) at ($(A3)+(1,0)$);
  \coordinate (aB3) at ($(B3)+(1,0)$);
  \coordinate (aG3) at ($(G3)+(1,0)$);

  \coordinate (c3) at (1,0);

  \fill[fill opacity=0.025]
    (A3) circle[radius=1];
  \fill[myorange,fill opacity=0.045]
    (B3) circle[radius=1];
  \fill[mygreen,fill opacity=0.045]
    (G3) circle[radius=1];

  \draw[line width=0.35pt]
    let
      \p1 = ($(aA3)-(A3)$),
      \n1 = {atan2(\y1,\x1)}
    in
      (aA3)
      arc[
        start angle=\n1,
        end angle=\n1+360,
        radius=1
      ]
      node[
        black,
        pos=0.70,
        fill=white,
        inner sep=0.7pt
      ] {$\alpha$};

  \draw[myorange,line width=0.35pt]
    let
      \p1 = ($(aB3)-(B3)$),
      \n1 = {atan2(\y1,\x1)}
    in
      (aB3)
      arc[
        start angle=\n1,
        end angle=\n1+360,
        radius=1
      ]
      node[
        black,
        pos=0.12,
        fill=white,
        inner sep=0.7pt
      ] {$\beta$};

  \draw[mygreen,line width=0.35pt]
    let
      \p1 = ($(aG3)-(G3)$),
      \n1 = {atan2(\y1,\x1)}
    in
      (aG3)
      arc[
        start angle=\n1,
        end angle=\n1+360,
        radius=1
      ]
      node[
        black,
        pos=0.38,
        fill=white,
        inner sep=0.7pt
      ] {$\gamma$};

  \draw[mygreen,line width=0.75pt]
    (0:0.96)
    arc[
      start angle=0,
      end angle=120,
      radius=0.96
    ];

  \draw[myorange,line width=0.75pt]
    (0:1.04)
    arc[
      start angle=0,
      end angle=60,
      radius=1.04
    ];

  \fill[black]
    (c3) circle[radius=0.75pt];
\end{tikzpicture}%
}
\caption{Common point on \(\alpha\)}
\label{figure three circles common point}
\end{subfigure}

\caption{Observation~\ref{observation digon inside of a disk}.}
\label{figure three-circle configurations}
\end{figure}

\begin{observation}
\label{observation digon inside of a disk}
Let $\alpha$, $\beta$, and $\gamma$ be distinct unit circles such that the arcs $\alpha\cap \inter D_{\beta}$ and $\alpha\cap \inter D_\gamma$ intersect. Then the circles $\beta$ and $\gamma$ have at most one common point in $D_{\alpha}$. 

Moreover, if $\alpha \cap \inter D_{\beta}\subset \alpha\cap \inter D_{\gamma}$, then $\beta \cap \inter D_\alpha$ lies in $D_\gamma$; see Figure~\ref{figure three-circle configurations}.
\end{observation}

\section{Proof of Theorem~\ref{theorem:main}}
\label{section proof of theorem}

\subsection{Approach}
\label{subsection approach}

\begin{figure}[ht]
    \centering
    \begin{tikzpicture}[scale=2.5]
        \coordinate (a) at (0,0);
        \fill (a) circle [radius=.5pt] node [below] {$v$};
        
        \coordinate (osigma) at ($(a)+(75:1)$);
        \path[overlay, name path=sigma] (osigma) circle [radius=1];

        \coordinate (okappa) at ($(a)+(35:1)$);
        \path[overlay, name path=kappa] (okappa) circle [radius=1];
        
        \coordinate (osigmap) at ($(a)+(180-45:1)$);
        \path[overlay, name path=sigmap] (osigmap) circle [radius=1];

        \coordinate (otau) at (0,1.7);
        \path[overlay, name path=tau] (otau) circle [radius=1];
        \path[overlay, name intersections={of=sigma and tau, by={xx,left}}];

        \path[overlay, name intersections={of= kappa and tau, by={notx,x}}];

        \path[overlay, name intersections={of= sigmap and tau, by={right,yy}}];

        \coordinate (otaup) at ($(x)+(-45:1)$);
        \path[overlay, name path=taup] (otaup) circle [radius =1];
        \path[overlay, name intersections={of=taup and sigma, by={zz,xx}}];
        \fill (xx) circle [radius=0.5pt];
        
        \fill (x) circle [radius=0.5pt] node [above] {$u$};
        \fill (left) circle [radius=0.5pt];
        \fill (right) circle [radius=0.5pt];
        \fill[mygreen!50, opacity=0.5]
    let
        \p1 = ($(a)-(osigma)$),
        \n1 = {atan2(\y1,\x1)},
        \p2 = ($(left)-(osigma)$),
        \n2 = {atan2(\y2,\x2)},
        \p3 = ($(left)-(otau)$),
        \n3 = {atan2(\y3,\x3)},
        \p4 = ($(x)-(otau)$),
        \n4 = {atan2(\y4,\x4)},
        \p5 =($(x)-(okappa)$),
        \n5={atan2(\y5,\x5)},
        \p6 =($(a)-(okappa)$),
        \n6={atan2(\y6,\x6)},
    in
    (a)
        arc[start angle=\n1, end angle=\n2-360, radius=1]
        arc[start angle=\n3, end angle=\n4, radius=1]
        arc[start angle=\n5, end angle=\n6+360, radius=1]
        -- cycle;

        \draw
    let
        \p1 = ($(a)-(osigma)$),
        \n1 = {atan2(\y1,\x1)},
        \p2 = ($(left)-(osigma)$),
        \n2 = {atan2(\y2,\x2)},
        \p3 = ($(left)-(otau)$),
        \n3 = {atan2(\y3,\x3)},
        \p4 = ($(x)-(otau)$),
        \n4 = {atan2(\y4,\x4)},
        \p5 =($(x)-(okappa)$),
        \n5={atan2(\y5,\x5)},
        \p6 =($(a)-(okappa)$),
        \n6={atan2(\y6,\x6)},
        \p7=($(a)-(osigmap)$),
        \n7={atan2(\y7,\x7)},
        \p8=($(right)-(osigmap)$),
        \n8={atan2(\y8,\x8)},
        \p9=($(right)-(otau)$),
        \n9={atan2(\y9,\x9)},
        \p0=($(x)-(otau)$),
        \n0={atan2(\y0,\x0)},
    in
    (a)
        arc[start angle=\n1, end angle=\n2-360, radius=1]
        node [pos=0.6, below left] {$\alpha$}
        arc[start angle=\n3, end angle=\n4, radius=1]
        node [pos=0.4, above] {$\gamma$}
        arc[start angle=\n5, end angle=\n6+360, radius=1]
        node [pos=0.5, right] {$\delta$}
        arc[start angle=\n7, end angle=\n8, radius=1]
        node [pos=0.6, right] {$\beta$}
        arc[start angle=\n9, end angle=\n0, radius=1]
        ;

         \draw[dashed]
    let
        \p1 = ($(x)-(otaup)$),
        \n1 = {atan2(\y1,\x1)},
        \p2 = ($(xx)-(otaup)$),
        \n2 = {atan2(\y2,\x2)},
        in
    (x)
        arc[start angle=\n1, end angle=\n2, radius=1]
        node [pos=0.4, left] {$\varepsilon$};

    \end{tikzpicture}
    \caption{The green region is a smaller MR region.}
    \label{figure Motzkin-Rabin-reduction}
\end{figure}
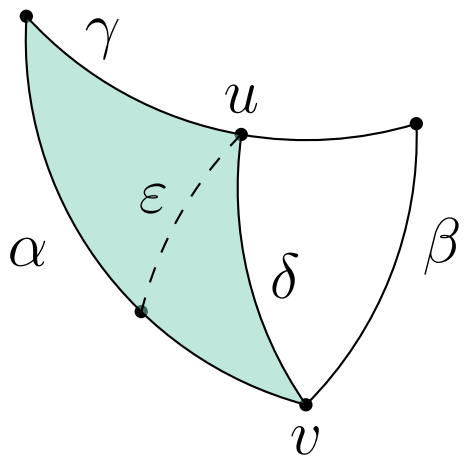

Let $\mathcal G$ be a family of unit circles without tangent pairs. A compact planar region $\Omega$ is called a \textit{$\mathcal G$-Motzkin--Rabin region}\footnote{This terminology is motivated by Motzkin's minimal-area proof of the Motzkin--Rabin theorem, which is a bipartite version of the Sylvester--Gallai theorem. In that proof, one considers a similar triangular region formed by a tuple of four lines; see Figure~13 in \cite{BM90}. The proof of Lemma~\ref{Motzkin-Rabin lemma} repeats the same descent argument.} or, for short, \textit{a $\mathcal G$-MR region} (and simply an \textit{MR region} in figures) formed by a tuple $(\alpha,\beta,\gamma,\delta)$ of distinct circles from $\mathcal G$ (see Figure~\ref{figure Motzkin-Rabin-reduction}) if the following conditions hold:
\begin{itemize}
\item[1.] The region $\Omega$ is enclosed by three arcs contained in $\alpha$, $\beta$, and $\gamma$, respectively.
\item[2.] The circle $\delta$ enters $\inter \Omega$ at the common endpoint of the boundary arcs $\alpha\cap \Omega$ and $\beta \cap \Omega$.
\item[3.] Any two circles from $\mathcal G$ have at most one common point in $\Omega$.
\end{itemize}

The following lemma is the main tool that we use to find a light point.

\begin{lemma}
	\label{Motzkin-Rabin lemma}
	A $\mathcal G$-MR region $\Omega$ contains a point incident to exactly two circles from $\mathcal G$.
\end{lemma}

\begin{proof}
	Since $\mathcal G$ is a finite family of circles, there are finitely many $\mathcal G$-MR regions contained in $\Omega$, including $\Omega$ itself. Among these regions, let $\Omega'$ be any minimal one with respect to inclusion. Assume that $\Omega'$ is formed by a tuple $(\alpha,\beta,\gamma,\delta)$, where $\alpha, \beta,\gamma, \delta\in \mathcal G$; see Figure~\ref{figure Motzkin-Rabin-reduction}. Let $v$ be the common point of the circles $\alpha$, $\beta$, and $\delta$. By definition, $v$ is the unique common point of $\alpha$ and $\delta$ lying in $\Omega'$ and the unique common point of $\beta$ and $\delta$ lying in $\Omega'$. Therefore, $\delta$ intersects the relative interior of the closed boundary arc $\gamma\cap\Omega'$ at a unique point, denoted by $u$.
	
	Suppose that $u$ is incident to a circle $\varepsilon \in\mathcal G$ distinct from $\gamma$ and $\delta$. By Condition 3, $\varepsilon$ is also distinct from $\alpha$ and $\beta$. Since $\mathcal G$ contains no tangent pairs, the circles $\varepsilon$ and $\gamma$ are not tangent, and so the circle $\varepsilon$ enters, at $u$, the interior of one of the two subregions into which $\delta$ divides $\Omega'$. Consequently, one of the tuples $(\gamma,\delta,\alpha,\varepsilon)$ or $(\gamma,\delta,\beta,\varepsilon)$ forms a $\mathcal G$-MR region properly contained in $\Omega'$; see Figure~\ref{figure Motzkin-Rabin-reduction}. This contradiction shows that the point $u$ is incident to exactly two circles from $\mathcal G$.
\end{proof}

\subsection{Beginning of the proof}\label{subsection introduction}

Put \(U\coloneqq \bigcup_{\sigma\in\mathcal F}\inter D_\sigma\). We may assume that \(U\) is connected; otherwise, restrict \(\mathcal F\) to a connected subfamily containing an intersecting pair. Among the connected components of \(\mathbb R^2\setminus U\), there is exactly one unbounded component, denoted by \(U'\). The set $\partial U'\subseteq \partial U$ is called the \textit{outer boundary}; a portion of it is drawn in red 
in Figure~\ref{figure outer boundary}. Since \(U\) is connected and $\mathcal F$ has no tangent pair, the outer boundary is a simple closed curve. Let the outer boundary contain precisely \(n\geq 2\) distinct intersection points, denoted by \(x_1,\dots,x_n\), occurring counterclockwise. We take the indices modulo \(n\), so \(x_{n+1}\coloneqq x_1\) and \(x_0\coloneqq x_n\).

\begin{figure}[ht]

\begin{subfigure}{0.49\textwidth}
\centering
\begin{tikzpicture}[scale=2]

\coordinate (oalphai) at (0.23,1.50562);
\coordinate (oalphai1) at (-0.68,1.32625);

\draw[name path=alphai] (oalphai) circle[radius=1];
\draw[name path=alphai1] (oalphai1) circle[radius=1];

\path[overlay, name intersections={of=alphai and alphai1, by={xi,yi}}];

\fill (xi) circle[radius=0.75pt] node[black, above] {$x_i$};

\coordinate (obetai) at ($(xi)+(-93:1)$);

\coordinate (ogammai) at ($(xi)+(-78:1)$);

\draw[dashed, name path =betai]
    let
        \p1 = ($(xi)-(obetai)$),
        \n1 = {atan2(\y1,\x1)},
    in (xi) arc[start angle=\n1, end angle=\n1+360, radius=1]    node[black, pos=0.29, fill=white] {$\beta_i$}; 

\draw[dashed, name path = gammai]
    let
        \p1 = ($(xi)-(ogammai)$),
        \n1 = {atan2(\y1,\x1)},
    in (xi) arc[start angle=\n1, end angle=\n1+360, radius=1]    node[black, pos=0.27, fill=white] {$\gamma_i$};

\coordinate (xim1) at ($(oalphai)+(30:1)$);
\coordinate (xi1) at ($(oalphai1)+(200:1)$);

 \draw[myred, line width=1pt]
    let
        \p1 = ($(xim1)-(oalphai)$),
        \n1 = {atan2(\y1,\x1)},
        \p2 = ($(xi)-(oalphai)$),
        \n2 = {atan2(\y2,\x2)},
        \p3 = ($(xi)-(oalphai1)$),
        \n3 = {atan2(\y3,\x3)},
        \p4 = ($(xi1)-(oalphai1)$),
        \n4 = {atan2(\y4,\x4)},
    in
    (xim1)
        arc[start angle=\n1, end angle=\n2, radius=1] node[black, pos=0.6, fill=white] {$\alpha_{i}$}
        arc[start angle=\n3, end angle=\n4+360, radius=1] node[black, pos=0.6, fill=white] {$\alpha_{i+1}$};

\draw[myred, line width=1pt] (xim1) arc[start angle=135, end angle =110, radius=1];

\draw[myred, line width=1pt] (xi1) arc[start angle=70, end angle =95, radius=1];

    \fill (xim1) circle[radius=0.75pt] node[black, right] {$x_{i-1}$};

    \fill (xi1) circle[radius=0.75pt] node[black, below left] {$x_{i+1}$};

    \fill (oalphai1) circle [radius=0.75pt] node[black,left] {$o_{\alpha_{i+1}}$};
  
    \fill (oalphai) circle [radius=0.75pt] node[black,right] {$o_{\alpha_i}$};

\draw[myskyblue, -{Latex}] (xi) -- (oalphai1);

\draw[mygreen, -{Latex}] (xi) -- (obetai);

\draw[myorange, -{Latex}] (xi) -- (ogammai);

\draw[mypurple, -{Latex}] (xi) -- (oalphai);

    \draw[myblue, line width=0.75pt]
    let
        \p1 = ($(oalphai1)-(xi)$),
        \n1 = {atan2(\y1,\x1)},
        \p2 = ($(oalphai)-(xi)$),
        \n2 = {atan2(\y2,\x2)},
    in (oalphai1) arc[start angle=\n1, end angle=\n2, radius=1]; 

    \draw[myblue, dashed]
      let
        \p1 = ($(oalphai1)-(xi)$),
        \n1 = {atan2(\y1,\x1)},
        \p2 = ($(oalphai)-(xi)$),
        \n2 = {atan2(\y2,\x2)},
    in (oalphai1) arc[start angle=\n1, end angle=\n2-360, radius=1]
    node[black, pos=0.35, fill=white] {$\omega_i$}; 

\fill (obetai) circle [radius=0.75pt] node [black, below] {$o_{\beta_i}$};

\fill (ogammai) circle [radius=0.75pt] node [black, below right] {$o_{\gamma_i}$};

\path[overlay, name intersections={of=gammai and alphai1, by={xiiiii, ti1}}];

\end{tikzpicture}

\caption{The points $o_{\beta_i}$ and $o_{\gamma_i}$ lie on $\omega_i(o_{\alpha_{i+1}}o_{\alpha_i})$.}
\label{figure outer boundary}
\end{subfigure}
\hfill
\begin{subfigure}{0.47\textwidth}
\centering
\begin{tikzpicture}[scale=2]

\coordinate (oalphai) at (0.23,1.50562);
\coordinate (oalphai1) at (-0.68,1.32625);

\draw[name path=alphai] (oalphai) circle[radius=1];
\draw[name path=alphai1] (oalphai1) circle[radius=1];

\path[overlay, name intersections={of=alphai and alphai1, by={xi,yi}}];

\fill (xi) circle[radius=0.75pt] node[black, above] {$x_i$};

\coordinate (obetai) at ($(xi)+(-93:1)$);

\coordinate (ogammai) at ($(xi)+(-78:1)$);

\coordinate (xii) at ($(yi)-(oalphai1)+(oalphai)$);

\draw[dashed, name path =betai]
    let
        \p1 = ($(xi)-(obetai)$),
        \n1 = {atan2(\y1,\x1)},
    in (xi) arc[start angle=\n1, end angle=\n1+360, radius=1]    node[black, pos=0.29, fill=white] {$\beta_i$}; 

\draw[dashed, name path = gammai]
    let
        \p1 = ($(xi)-(ogammai)$),
        \n1 = {atan2(\y1,\x1)},
    in (xi) arc[start angle=\n1, end angle=\n1+360, radius=1]    node[black, pos=0.27, fill=white] {$\gamma_i$};

\path[overlay, name intersections={of=betai and alphai1, by={xii2, elli1}}];

\path[overlay, name intersections={of=betai and alphai, by={xiii, ri}}];

\path[overlay, name intersections={of=gammai and alphai, by={xiii, ui}}];

\path[overlay, name intersections={of=gammai and alphai1, by={xiiiii, ti1}}];

    \draw[myblue,  line width=0.75pt]
      let
        \p1 = ($(yi)-(oalphai)$),
        \n1 = {atan2(\y1,\x1)},
        \p2 = ($(xii)-(oalphai)$),
        \n2 = {atan2(\y2,\x2)},
    in (yi) arc[start angle=\n1, end angle=\n2, radius=1];

\fill (ri) circle[radius=0.75pt] node[below right, inner sep=2pt] {$r_{i}$};

\fill (elli1) circle[radius=0.75pt] node[below left,  inner sep=0pt] {$\ell_{i+1}$};

\fill (ui) circle[radius=0.75pt] node[below right] {$u_{i}$};

\fill (ti1) circle[radius=0.75pt] node[below] {$t_{i+1}$};

\coordinate (xim1) at ($(oalphai)+(30:1)$);
\coordinate (xi1) at ($(oalphai1)+(200:1)$);

 \draw
    let
        \p1 = ($(xim1)-(oalphai)$),
        \n1 = {atan2(\y1,\x1)},
        \p2 = ($(xi)-(oalphai)$),
        \n2 = {atan2(\y2,\x2)},
        \p3 = ($(xi)-(oalphai1)$),
        \n3 = {atan2(\y3,\x3)},
        \p4 = ($(xi1)-(oalphai1)$),
        \n4 = {atan2(\y4,\x4)},
    in
    (xim1)
        arc[start angle=\n1, end angle=\n2, radius=1] node[black, pos=0.5, fill=white] {$\alpha_{i}$}
        arc[start angle=\n3, end angle=\n4+360, radius=1] node[black, pos=0.5, fill=white] {$\alpha_{i+1}$};

\fill (xim1) circle[radius=0.75pt] node[black, right] {$x_{i-1}$};

\fill (xi1) circle[radius=0.75pt] node[black, left] {$x_{i+1}$};

\fill (xii) circle[radius=0.75pt] node[black, below right] {$x_i'$};

\fill (yi) circle[radius=0.75pt] node[above,  inner sep=10pt] {$y_i$};

\fill (oalphai1) circle [radius=0.75pt] node[black,left] {$o_{\alpha_{i+1}}$};

\fill (oalphai) circle [radius=0.75pt] node[black,right] {$o_{\alpha_i}$};

\draw[myskyblue, -{Latex}] (oalphai) -- (yi);
\draw[mygreen, -{Latex}] (oalphai) -- (ri);
\draw[myorange, -{Latex}] (oalphai) -- (ui);
\draw[mygreen, -{Latex}] (oalphai1) -- (elli1);
\draw[myorange, -{Latex}] (oalphai1) -- (ti1);
\draw[mypurple, -{Latex}] (oalphai1) -- (yi);
\draw[mypurple, -{Latex}] (oalphai) -- (xii);
\draw[mypurple, -{Latex}] (xi) -- (oalphai);

\end{tikzpicture}

\caption{Arrangement of points on $\alpha_i$ and $\alpha_{i+1}$.}
\label{figure arrangement of points on alphai and alphai1}
\end{subfigure}
\caption{}
\end{figure}

An arc of a circle in $\mathcal F$ is called \textit{intersection-free} if no intersection point lies on it. In the rest of the paper, if an argument uses the fact that an arc is intersection-free and refers to a figure, then we color that arc red.

For each \(i\), denote by \(\alpha_i\) the circle in \(\mathcal F\) passing through \(x_{i-1}\) and \(x_i\) such that its intersection-free arc \(\alpha_i(x_{i-1}x_i)\) lies in the outer boundary. In other words, the outer boundary is obtained by concatenating all the arcs \(\alpha_i[x_{i-1}x_i]\) into a simple closed curve. For each $i$, the consecutive circles $\alpha_i$ and $\alpha_{i+1}$ are distinct; however, some of the circles \(\alpha_j\) may coincide. 

To emphasize that the points $x_i$ and the arcs $\alpha_i(x_{i-1}x_i)$ and $\alpha_i[x_{i-1}x_i]$ belong to the outer boundary, throughout the paper, we call them \textit{outer}.

For each $i$, let $\mathcal F_i$ be the subfamily of all the circles from $\mathcal F$ passing through $x_i$, that is, \( \mathcal F_i\coloneqq\{\sigma\in \mathcal F:x_i\in \sigma\}.\) Note that the circles $\alpha_i$ and $\alpha_{i+1}$ belong to $\mathcal F_i$. Since the arc $\alpha_i(x_{i-1}x_i)$ is outer, any circle from $\mathcal F_i\setminus\{\alpha_i\}$ points into $\alpha_i$ at $x_i$ clockwise. Analogously, any circle from $\mathcal F_i\setminus\{\alpha_{i+1}\}$ points into $\alpha_{i+1}$ at $x_i$ counterclockwise.

Suppose that, for some \(i\), the point \(x_i\) lies in the convex hull of the centers \(o_\sigma\), where \(\sigma\in\mathcal F_i\). Since no two circles in \(\mathcal F_i\subseteq\mathcal F\) are tangent, the union \(\bigcup_{\sigma\in\mathcal F_i}\inter D_\sigma\) contains a punctured neighborhood of the outer point \(x_i\), which is impossible. Therefore, \(x_i\) does not lie in this convex hull. Consequently, the centers \(o_\sigma\), where \(\sigma\in\mathcal F_i\), lie on a short arc of the unit circle centered at \(x_i\). Denote this circle by \(\omega_i\); see the blue circle in Figure~\ref{figure outer boundary}. Note that \(\omega_i\notin\mathcal F\). Moreover, by the preceding paragraph, the arc \(\omega_i[o_{\alpha_{i+1}}o_{\alpha_i}]\) is such an arc, that is, it is short and contains all the centers \(o_\sigma\), where \(\sigma\in\mathcal F_i\).

If, for some \(i\), the point \(x_i\) is a light point, then there is nothing to prove. Therefore, we assume that for each \(i\), the set \(\mathcal F_i\setminus\{\alpha_i,\alpha_{i+1}\}\) contains at least two distinct circles. Let \(\beta_i\) be the circle in \(\mathcal F_i\setminus\{\alpha_{i+1}\}\) such that the arc \(\omega_i(o_{\alpha_{i+1}}o_{\beta_i})\) contains no other center; see Figure~\ref{figure outer boundary}. Then \(\beta_i\) points into every circle in \(\mathcal F_i\setminus\{\alpha_{i+1},\beta_i\}\) at \(x_i\) clockwise. Analogously, let \(\gamma_i\) be the circle in \(\mathcal F_i\setminus\{\alpha_i\}\) such that the arc \(\omega_i(o_{\gamma_i}o_{\alpha_i})\) contains no other center. Then \(\gamma_i\) points into every circle in \(\mathcal F_i\setminus\{\alpha_i,\gamma_i\}\) at \(x_i\) counterclockwise. By assumption, the circles $\beta_i$ and $\gamma_i$ are distinct.

In the rest of the paper, to recall that, for any $i$, the circle $\gamma_i$ points, at $x_i$, into $\alpha_i$ clockwise, into $\beta_i$ counterclockwise, and into $\alpha_{i+1}$ counterclockwise, we refer to these facts as \textit{by the properties of $\gamma_i$ at $x_i$}.

Next, we introduce the intersection points of some pairs of circles from $\mathcal F_i$ for each $i$; see Figure~\ref{figure arrangement of points on alphai and alphai1}. For the sake of brevity, in this paragraph, we omit the phrase ``distinct from $x_i$''. Let $y_i$ be the intersection point of $\alpha_{i+1}$ and $\alpha_i$. Analogously, let $\ell_{i+1}$ be the intersection point of $\beta_i$ and $\alpha_{i+1}$, and let $r_i$ be the intersection point of $\beta_i$ and $\alpha_i$. Similarly, let $t_{i+1}$ be the intersection point of $\gamma_i$ and $\alpha_{i+1}$, and let $u_i$ be the intersection point of $\gamma_i$ and $\alpha_i$. 

Finally, we study the arrangement of the newly introduced points on $\alpha_i$ and $\alpha_{i+1}$. In the rest of the subsection, we refer to the colored vectors in Figures~\ref{figure outer boundary} and~\ref{figure arrangement of points on alphai and alphai1}.

Let $x_i'$ be the point on $\alpha_i$ antipodal to $x_i$; that is, $\overrightarrow{x_i o_{\alpha_i}}=\overrightarrow{o_{\alpha_i}x_i'}$. By Observation~\ref{observation vector equalities} applied to $\{\alpha_{i+1},\alpha_i\}$, we have \(\overrightarrow{x_i o_{\alpha_{i+1}}}=\overrightarrow{o_{\alpha_i}y_i}\). Therefore, the arc $\alpha_i[y_i x_i')$ is a translate of the short arc $\omega_i[o_{\alpha_{i+1}}o_{\alpha_i})$, so it is also short. By Observation~\ref{observation vector equalities} applied separately to $\{\beta_i,\alpha_i\}$ and $\{\gamma_i,\alpha_i\}$, we have \(\overrightarrow{x_i o_{\beta_i}}=\overrightarrow{o_{\alpha_i}r_i}\) and \(\overrightarrow{x_i o_{\gamma_i}}=\overrightarrow{o_{\alpha_i}u_i}\). Since $o_{\alpha_{i+1}}\ne o_{\beta_i}\ne o_{\gamma_i}$ occur counterclockwise on $\omega_i[o_{\alpha_{i+1}}o_{\alpha_i})$, we conclude that $y_i \ne r_i\ne u_i$ occur counterclockwise on the short arc $\alpha_i[y_i x_i')$, which is a subset of the half-circle $\alpha_i(x_i x_i')$. Since the intersection points $y_i$, $r_i$, and $u_i$, all distinct from $x_i$, lie on $\alpha_i(x_i x_{i-1}]$, and since the intersection of $\alpha_i(x_i x_i')$ and $\alpha_i(x_i x_{i-1}]$ is an arc (rather than a union of two arcs), we obtain
\begin{equation}
    \label{equation yi ri ui distinct and occur counterclockwise on alphai}
    \text{$y_i\ne r_i\ne u_i$ occur counterclockwise on $\alpha_i(x_i x_{i-1}]$.}
\end{equation}
More generally, this shows that the centers $o_\sigma$, where $\sigma\in\mathcal F_i\setminus\{\alpha_i\}$, occur on $\omega_i[o_{\alpha_{i+1}}o_{\alpha_i})$ in the same order as the corresponding intersection points of $\alpha_i$ and $\sigma$, distinct from $x_i$, occur on $\alpha_i(x_i x_{i-1}]$. Thus, among all circles in $\mathcal F_i\setminus\{\alpha_i\}$, only $\gamma_i$ intersects $\alpha_i[u_i x_{i-1}]$. In particular, $r_i\ne x_{i-1}$.

Analogously, we have
\begin{equation}
\label{equation elli1 ti1 yi distinct and occur counterclockwise on alphai1}
\ell_{i+1}\ne t_{i+1}\ne y_i\text{ occur counterclockwise on }\alpha_{i+1}[x_{i+1}x_i),
\end{equation}
and, among all circles from $\mathcal F_i\setminus \{\alpha_{i+1}\}$, only $\beta_i$ intersects $\alpha_{i+1}[x_{i+1}\ell_{i+1}]$.

From the above, we conclude that 
\begin{equation}\label{equation sigma passes through xi and xi1}
\text{if a circle $\sigma \in \mathcal F\setminus \{\alpha_{i+1}\}$ passes through $x_i$ and $x_{i+1}$, then $\sigma=\beta_i=\gamma_{i+1}$.}
\end{equation}
\subsection{Key geometric step}
\label{subsection geometric step}

For each \(i\) and any \(a,b\in\alpha_i[x_ix_{i-1}]\), let \(\measuredangle_i(a,b)\) denote the signed angular displacement from \(a\) to \(b\) along this arc. Its absolute value is the angular measure of the unique subarc of \(\alpha_i[x_ix_{i-1}]\) with endpoints \(a\) and \(b\); it is positive if \(a\ne b\) occur counterclockwise on \(\alpha_i[x_ix_{i-1}]\), negative if \(b\ne a\) occur counterclockwise, and zero if \(a=b\). In particular, for all \(a,b,c\in\alpha_i[x_ix_{i-1}]\), we have \(\measuredangle_i(a,b)+\measuredangle_i(b,c)=\measuredangle_i(a,c)\).

By contrast, for three distinct points \(a,b,c\), we use \(\angle abc\) to denote the unique angle \(\theta\in[0,2\pi)\) such that the counterclockwise rotation about \(b\) through the angle \(\theta\) maps the ray emanating from \(b\) and passing through \(a\) to the ray emanating from \(b\) and passing through \(c\).

We are now ready to state the main geometric ingredient.

\begin{lemma}
\label{lemma general sum of angles}
We have
\[
\sum_{i=1}^n \measuredangle_i(\ell_i,r_i)=2\pi.
\]
\end{lemma}

\begin{proof}
A \textit{polygonal chain} on vertices \(a_1,\dots,a_m\), where \(m\geq 2\), denoted by \([a_1,a_2,\dots,a_m]\), is the union of the line segments \([a_1,a_2],\dots,[a_{m-1},a_m]\), which are called its \textit{edges}. A polygonal chain \([a_1,a_2,\dots,a_m,a_1]\), where $m\geq 2$, is called \textit{closed}. A closed polygonal chain is called \emph{simple} if it is a simple closed curve, that is, if any two nonconsecutive edges are disjoint, while any two consecutive edges intersect only at their common endpoint.

By the Jordan curve theorem, a simple closed polygonal chain divides the plane into two connected components, exactly one of which is bounded. We call the bounded component the \textit{interior} of the chain. We say that a simple closed polygonal chain \([a_1,\dots,a_m,a_1]\) is \textit{traversed counterclockwise} if, in the displayed order, its interior lies locally to the left of every edge. Then \(\angle a_{i+1}a_i a_{i-1}\) is its interior angle at \(a_i\) for each \(i\), where the indices are taken modulo \(m\), and
\[
\sum_{i=1}^m \angle a_{i+1}a_i a_{i-1}=\pi(m-2).
\]

Consider the closed polygonal chain
\[
Q\coloneqq [o_{\alpha_1},x_1,o_{\alpha_2},x_2,\dots,o_{\alpha_n},x_n,o_{\alpha_1}]
\]
on $2n$ vertices, counted with multiplicity. Next, we show that $Q$ satisfies the preceding angle-sum formula; see~\eqref{eq:sum-angles-Q}. Since the proof is standard, we omit all technical details.

Although \(Q\) need not be simple, its only possible self-intersections occur at repeated centers. Indeed, an elementary triangle-inequality argument gives the following observation: for distinct \(i\) and \(j\), and for \(a_i\in\alpha_i[x_{i-1}x_i]\) and \(a_j\in\alpha_j[x_{j-1}x_j]\), the segments \([o_{\alpha_i},a_i]\) and \([o_{\alpha_j},a_j]\) can intersect only at the common endpoint of two consecutive outer arcs or at their common center when \(\alpha_i=\alpha_j\). For each \(i\), let \(R_i\) be the union of the segments \([o_{\alpha_i},a]\), where \(a\in\alpha_i[x_{i-1}x_i]\); see the green region in Figure~\ref{figure region Ri}. By the preceding observation, the interiors of the regions \(R_i\) are pairwise disjoint. Consequently, for every sufficiently small \(\varepsilon>0\), moving each occurrence of a repeated center by a distance smaller than \(\varepsilon\) toward the midpoint of the corresponding outer arc produces a closed polygonal chain \(Q_\varepsilon\) with \(2n\) distinct vertices approximating \(Q\). For such a perturbation, the relative interiors of the two incident edges lie in $\inter R_i$, so the resulting chain is simple.

It remains only to determine the orientation of \(Q_\varepsilon\). For each \(i\), the perturbed two-edge chain in \(Q_\varepsilon\)     can be continuously deformed inside \(R_i\) into the outer arc \(\alpha_i[x_{i-1}x_i]\), while keeping its endpoints fixed. Since the interiors of the regions \(R_i\) are pairwise disjoint, these deformations may be performed simultaneously through simple closed curves. They transform \(Q_\varepsilon\) into the outer boundary while preserving its orientation. As the points \(x_1,\dots,x_n\) occur counterclockwise on the outer boundary, \(Q_\varepsilon\) is traversed counterclockwise. Applying the preceding angle-sum formula to \(Q_\varepsilon\) and taking the limit, we obtain
\begin{equation}
\label{eq:sum-angles-Q}
\sum_{i=1}^n\left(\angle o_{\alpha_{i+1}}x_i o_{\alpha_i}+\angle x_i o_{\alpha_i}x_{i-1}\right)=\pi(2n-2).
\end{equation}

By the definition of $\beta_i$ (see Figure~\ref{figure outer boundary}), the ray emanating from \(x_i\) and passing through \(o_{\beta_i}\) lies in the interior angle of \(Q\) at \(x_{i}\), which has angular measure $\angle o_{\alpha_{i+1}}x_io_{\alpha_i}<\pi$; see Figure~\ref{figure lemma sum of angles}. Therefore,
\[
    \angle o_{\alpha_{i+1}}x_io_{\alpha_i} = \angle o_{\alpha_{i+1}}x_io_{\beta_i} + \angle o_{\beta_i}x_io_{\alpha_i}.
\]

\begin{figure}
    \centering
\begin{subfigure}[b]{0.45\textwidth}
\centering
    \begin{tikzpicture}[scale=1.75]
    \coordinate (oalphai) at (0,0);

    \coordinate (xi)  at ($(oalphai) +(135:1)$);
    \coordinate (xim1) at ($(oalphai)+(50:1)$);

    \draw (oalphai)  circle (1);

    \draw[myskyblue, line width=0.75pt]  let
        \p1 = ($(xim1)-(oalphai)$),
        \n1 = {atan2(\y1,\x1)},
        \p2 = ($(xi)-(oalphai)$),
        \n2 = {atan2(\y2,\x2)},
    in (xi)--(oalphai)--(xim1) arc[start angle=\n1, end angle=\n2, radius=1] node [black, pos=0.5, fill=white] {$\alpha_i$};

    \foreach \P in {oalphai,xi,xim1}
        \fill (\P) circle (0.025);

    \node[below] at (oalphai) {$o_{\alpha_i}$};
    \node[above left] at (xi) {$x_i$};
    \node[above] at (xim1) {$x_{i-1}$};
\begin{scope}[local bounding box=region]
    \fill[mygreen!50, opacity=0.5] 
    let
        \p1 = ($(xim1)-(oalphai)$),
        \n1 = {atan2(\y1,\x1)},
        \p2 = ($(xi)-(oalphai)$),
        \n2 = {atan2(\y2,\x2)},
    in (xi)--(oalphai)--(xim1) arc[start angle=\n1, end angle=\n2, radius=1];
       \end{scope}
        
\node[black, inner sep=1.5pt] at ($(region.center)$) {$R_i$}; 
    
\end{tikzpicture}
    \caption{Regions $R_i$ have disjoint interiors.}
    \label{figure region Ri}
\end{subfigure}
\hfill
\begin{subfigure}[b]{0.53\textwidth} 
    \centering
    \begin{tikzpicture}[scale=1.75]
    \coordinate (OaI) at (0,0);

    \coordinate (Xi)  at ($(OaI) +(135:1)$);
    \coordinate (Xim) at ($(OaI)+(50:1)$);
    \coordinate (Ri)  at ($(OaI)+(-81:1)$);
    \coordinate (Li)  at ($(OaI)+(-95:1)$);

    \coordinate (Obi)  at ($ (Xi)+(Ri) $);     
    
    \coordinate (Obim) at ($ (Xim)+(Li) $);    
    \coordinate (Oap)  at ($(Xi)+(-125:1)$);         
    \coordinate (Oam)  at ($(Xim)+(-55:1)$);          

    \draw[dashed] (Oap)  circle (1);
    \draw[line width=0.65pt] (OaI)  circle (1);
    \draw[dashed] (Oam)  circle (1);
    \draw[dashed] (Obim) circle (1);
    \draw[dashed] (Obi)  circle (1);

    \draw[myblue, line width=1pt] (Li)--(OaI)--(Xim)--(Obim)--cycle;
    \draw[mypurple, line width=1pt] (Xi)--(OaI)--(Ri)--(Obi)--cycle;

    \draw[line width=0.45pt] (Oap)--(Xi);
    
    \draw[line width=0.45pt] (Xim)--(Oam);

    \foreach \P in {OaI,Xi,Xim,Ri,Li,Obi,Obim,Oap,Oam}
        \fill (\P) circle (0.025);

    \node[above] at (OaI) {$o_{\alpha_i}$};
    \node[left] at (Oap) {$o_{\alpha_{i+1}}$};
    \node[right] at (Oam) {$o_{\alpha_{i-1}}$};
    \node[below left] at (Obi) {$o_{\beta_i}$};
    \node[below right] at (Obim) {$o_{\beta_{i-1}}$};

    \node[above left] at (Xi) {$x_i$};
    \node[above] at (Xim) {$x_{i-1}$};
    \node[below right] at (Ri) {$r_i$};
    \node[below left] at (Li) {$\ell_i$};
\end{tikzpicture}
    \caption{Proof of Lemma~\ref{lemma general sum of angles}.}
    \label{figure lemma sum of angles}
\end{subfigure}

\caption{}
\end{figure}

Since the points \(\ell_i\) and \(r_i\) lie on the arc \(\alpha_i[x_ix_{i-1}]\), the rays emanating from \(o_{\alpha_i}\) and passing through \(\ell_i\) and \(r_i\) lie in the interior angle of \(Q\) at \(o_{\alpha_i}\), the angular sector swept counterclockwise from the ray through $x_i$ to the ray through $x_{i-1}$. (Although Figure~\ref{figure lemma sum of angles} shows \(\ell_i\) and \(r_i\) in a particular order along the arc \(\alpha_i[x_i x_{i-1}]\), their order is not important for the proof.) Hence,
\begin{align*}
\angle x_i o_{\alpha_i}x_{i-1}
&= \measuredangle_i(x_i,x_{i-1}) \\
&= \measuredangle_i(x_i,r_i) + \measuredangle_i(r_i,\ell_i) + \measuredangle_i(\ell_i,x_{i-1}) \\
&= \angle x_io_{\alpha_i}r_i - \measuredangle_i(\ell_i,r_i) + \angle \ell_io_{\alpha_i}x_{i-1}.
\end{align*}

Substituting these two equalities into~\eqref{eq:sum-angles-Q} and reindexing the first term, we obtain
\begin{align*}
\pi(2n-2) &= \sum_{i=1}^n \Bigl( \angle o_{\alpha_{i+1}}x_io_{\beta_i} + \angle o_{\beta_i}x_io_{\alpha_i}+\angle x_i o_{\alpha_i}r_i - \measuredangle_i(\ell_i,r_i) + \angle \ell_i o_{\alpha_i}x_{i-1} \Bigr) \\
&=
\sum_{i=1}^n \Bigl[ \bigl( \angle x_i o_{\alpha_i}r_i + \angle o_{\beta_i}x_i o_{\alpha_i} \bigr) - \measuredangle_i(\ell_i,r_i) + \bigl( \angle \ell_i o_{\alpha_i}x_{i-1} + \angle o_{\alpha_i}x_{i-1}o_{\beta_{i-1}} \bigr) \Bigr].
\end{align*}

Since \(\alpha_i[x_ir_i]=\alpha_i\cap D_{\beta_i}\), it is short by Observation~\ref{observation short arc in the disk}, and hence \(\angle x_i o_{\alpha_i}r_i<\pi\). The same argument gives \(\angle \ell_i o_{\alpha_i}x_{i-1}<\pi\). Since the circles \(\alpha_i\), \(\beta_{i-1}\), and $\beta_i$ are unit circles, the quadrilaterals \(o_{\alpha_i}\ell_i o_{\beta_{i-1}}x_{i-1}\) and \(o_{\beta_i}r_i o_{\alpha_i}x_i\) are parallelograms; see the blue and purple parallelograms in Figure~\ref{figure lemma sum of angles}. The preceding inequalities ensure that the angles appearing below are their ordinary interior angles. Consequently,
\[
    \angle x_i o_{\alpha_i}r_i + \angle o_{\beta_i}x_i o_{\alpha_i}=\pi
    \quad\text{and}\quad
    \angle \ell_i o_{\alpha_i}x_{i-1} + \angle o_{\alpha_i}x_{i-1}o_{\beta_{i-1}} =\pi.
\]

It follows that
\[
\pi(2n-2) = \sum_{i=1}^n \left( 2\pi-\measuredangle_i(\ell_i,r_i) \right) =2\pi n- \sum_{i=1}^n\measuredangle_i(\ell_i,r_i),
\]
as required.
\end{proof}

We need the so-called cyclic lemma; see~\cite{dvoretzky1947problem}.

\begin{lemma}
\label{cyclic lemma}
For any real numbers \(x_1,\dots,x_m\) with \(x_1+\dots+x_m>0\), there exists \(i\) such that \(x_i+\dots+x_{i+j-1}>0\) for every \(j=1,\dots,m\), where the indices are taken modulo \(m\).
\end{lemma}

By Lemma~\ref{lemma general sum of angles}, the sequence $\measuredangle_1(r_1,\ell_1),\dots, \measuredangle_n(r_n,\ell_n)$ has positive sum. By Lemma~\ref{cyclic lemma} applied to this sequence in reverse order, there exists \(i\) such that
\begin{equation}
\label{equation corollary of 2pi-lemma} 
    \measuredangle_{i+1} (\ell_{i+1}, r_{i+1}) >0\text{\quad and\quad}\measuredangle_{i+1} (\ell_{i+1},r_{i+1}) + \measuredangle_i (\ell_i, r_i)>0.
\end{equation}
For the rest of the proof, we fix any \(i\) satisfying these inequalities.

\subsection{Non-degenerate case}
\label{subsection non-degenerate case}

In this subsection, we suppose that \(\ell_{i+1}\ne x_{i+1}\).

By~\eqref{equation yi ri ui distinct and occur counterclockwise on alphai} and the paragraph after it, we have $r_{i+1}\ne x_i$. Therefore, by the first inequality in \eqref{equation corollary of 2pi-lemma}, we conclude that \(\ell_{i+1}\ne r_{i+1}\) occur counterclockwise on \(\alpha_{i+1}(x_{i+1}x_i)\); see Figure~\ref{figure Omegaip1 is F-Motzkin--Rabin region}. Thus, the arcs \(\beta_{i+1}(r_{i+1}x_{i+1})=\beta_{i+1}\cap \inter D_{\alpha_{i+1}}\) and \(\beta_i(x_i\ell_{i+1})=\beta_i \cap \inter D_{\alpha_{i+1}} \) share a common point, denoted by \(s_{i+1}\).

Let \(\Omega_{i+1}\) be the compact region bounded by the union of the arcs
\[
    \alpha_{i+1}[x_i x_{i+1}]     \cup \beta_{i+1}[s_{i+1}x_{i+1}]    \cup \beta_i[x_i s_{i+1}],
\]
which lies in \(D_{\alpha_{i+1}}\) and outside \(\inter D_{\beta_{i+1}}\) and \(\inter D_{\beta_i}\); see the green region in Figure~\ref{figure Omegaip1 is F-Motzkin--Rabin region}. We claim that this is an \(\mathcal F\)-MR region formed by the tuple \((\alpha_{i+1},\beta_{i+1},\beta_i,\gamma_{i+1})\). By the properties of $\gamma_{i+1}$ at $x_{i+1}$ (see Section~\ref{subsection introduction}), it enters \(\inter \Omega_{i+1}\) at \(x_{i+1}\). Therefore, to apply Lemma~\ref{Motzkin-Rabin lemma} and thereby find a light point, it remains to prove the following lemma.

\begin{figure}[ht]
    \centering
\begin{subfigure}[b]{0.48\textwidth}
    \begin{tikzpicture}[scale=1.75]
        \coordinate (oalphai1) at (0,0);
        \coordinate (obetai) at (0.8,-0.8);
        \coordinate (obetai1) at (-0.8,-0.65);
        
        \path [name path =alphai1] ($(oalphai1)+(1,0)$) arc[start angle = 0, end angle =360, radius = 1];

        \path [name path =betai] ($(obetai)+(1,0)$) arc[start angle = 0, end angle =360, radius = 1];

        \path [name path =betai1] ($(obetai1)+(1,0)$) arc[start angle = 0, end angle =360, radius = 1];

        \path[overlay, name intersections={of=alphai1 and betai1, by={xi1,ri1}}];

        \path[overlay, name intersections={of=alphai1 and betai, by={xi,elli1}}];

        \path[overlay, name intersections={of=betai1 and betai, by={si1,si11}}];

\draw[line width=0.75pt]     let
        \p1 = ($(xi1)-(oalphai1)$),
        \n1 = {atan2(\y1,\x1)},
        \p2 = ($(xi)-(oalphai1)$),
        \n2 = {atan2(\y2,\x2)},
    in (xi1) arc[start angle=\n1, end angle=\n2, radius=1]    node[black, pos=0.48, fill=white] {$\alpha_{i+1}$};
    
    \draw[dashed]     let
        \p1 = ($(xi1)-(oalphai1)$),
        \n1 = {atan2(\y1,\x1)},
        \p2 = ($(xi)-(oalphai1)$),
        \n2 = {atan2(\y2,\x2)},
    in (xi1) arc[start angle=\n1, end angle=\n2+360, radius=1]; 

\draw[line width=0.75pt]     let
        \p1 = ($(xi)-(obetai)$),
        \n1 = {atan2(\y1,\x1)},
        \p2 = ($(si1)-(obetai)$),
        \n2 = {atan2(\y2,\x2)},
    in (xi) arc[start angle=\n1, end angle=\n2, radius=1];
    
    \draw[dashed, black!50]     let
        \p1 = ($(xi)-(obetai)$),
        \n1 = {atan2(\y1,\x1)},
        \p2 = ($(si1)-(obetai)$),
        \n2 = {atan2(\y2,\x2)},
    in (xi) arc[start angle=\n1, end angle=\n2-360, radius=1]    node[black, pos=0.1, fill=white] {$\beta_i$}; 

\draw[line width=0.75pt]     let
        \p1 = ($(xi1)-(obetai1)$),
        \n1 = {atan2(\y1,\x1)},
        \p2 = ($(si1)-(obetai1)$),
        \n2 = {atan2(\y2,\x2)},
    in (xi1) arc[start angle=\n1, end angle=\n2, radius=1];
    
    \draw[dashed, black!50]     let
        \p1 = ($(xi1)-(obetai1)$),
        \n1 = {atan2(\y1,\x1)},
        \p2 = ($(si1)-(obetai1)$),
        \n2 = {atan2(\y2,\x2)},
    in (xi1) arc[start angle=\n1, end angle=\n2+360, radius=1]    node[black, pos=0.18, fill=white] {$\beta_{i+1}$};

\begin{scope}[local bounding box=region]
        \fill[mygreen!50, opacity=0.5]
    let
        \p1 = ($(xi)-(obetai)$),
        \n1 = {atan2(\y1,\x1)},
        \p2 = ($(si1)-(obetai)$),
        \n2 = {atan2(\y2,\x2)},
        \p3 = ($(si1)-(obetai1)$),
        \n3 = {atan2(\y3,\x3)},
        \p4 = ($(xi1)-(obetai1)$),
        \n4 = {atan2(\y4,\x4)},
        \p5 =($(xi1)-(oalphai1)$),
        \n5={atan2(\y5,\x5)},
        \p6 =($(xi)-(oalphai1)$),
        \n6={atan2(\y6,\x6)},
    in
    (xi)
        arc[start angle=\n1, end angle=\n2, radius=1]
        arc[start angle=\n3, end angle=\n4, radius=1]
        arc[start angle=\n5, end angle=\n6, radius=1]
        -- cycle;
        \end{scope}

        \node[black, inner sep=1.5pt] at ($(region.center)+(0,-0.05)$) {$\Omega_{i+1}$};

        \fill (xi1) circle[radius=0.75pt] node[above left] {$x_{i+1}$};

        \draw[dashed] (xi1) arc[start angle = 135, end angle =135+360, radius=1] node [pos=0.675, fill= white] {$\gamma_{i+1}$};

        \fill (xi) circle[radius=0.75pt] node[above right] {$x_i$};

        \fill (si1) circle[radius=0.75pt] node[left] {$s_{i+1}$};

        \fill (ri1) circle[radius=0.75pt] node[below right] {$r_{i+1}$};

        \fill (elli1) circle[radius=0.75pt] node[below left] {$\ell_{i+1}$};

    \end{tikzpicture}
    \caption{$\Omega_{i+1}$ is an MR region.}
    \label{figure Omegaip1 is F-Motzkin--Rabin region}
\end{subfigure}
\hfill
\begin{subfigure}[b]{0.48\textwidth}  
    \begin{tikzpicture}[scale=1.75]
        \coordinate (oalphai1) at (0,0);
        \coordinate (obetai) at (0.8,-0.8);
        \coordinate (obetai1) at (-0.8,-0.65);
        \coordinate (osigma) at (-0.1,-0.78);
        \coordinate (osigmab) at (-1,-1);
        
        \path [name path =alphai1] ($(oalphai1)+(1,0)$) arc[start angle = 0, end angle =360, radius = 1];

        \path [name path =betai] ($(obetai)+(1,0)$) arc[start angle = 0, end angle =360, radius = 1];

        \path [name path =betai1] ($(obetai1)+(1,0)$) arc[start angle = 0, end angle =360, radius = 1];

        \draw [dashed, name path =sigma, mypurple] ($(osigma)+(1,0)$) arc[start angle = 0, end angle =360, radius = 1];

        \draw [name path =sigmab, dashed, myblue] ($(osigmab)+(1,0)$) arc[start angle = 0, end angle =360, radius = 1];

        \path[overlay, name intersections={of=alphai1 and betai1, by={xi1,ri1}}];

        \path[overlay, name intersections={of=alphai1 and betai, by={xi,elli1}}];

        \path[overlay, name intersections={of=alphai1 and sigma, by={c,d}}];

        \path[overlay, name intersections={of=betai1 and betai, by={si1,si11}}];

        \path[overlay, name intersections={of=sigma and betai1, by={c,cc}}];

        \path[overlay, name intersections={of=sigma and betai, by={d,dd}}];

        \path[overlay, name intersections={of=alphai1 and sigmab, by={aa,bb}}];

        \draw[line width=0.75pt]     let
        \p1 = ($(xi1)-(oalphai1)$),
        \n1 = {atan2(\y1,\x1)},
        \p2 = ($(xi)-(oalphai1)$),
        \n2 = {atan2(\y2,\x2)},
    in (xi1) arc[start angle=\n1, end angle=\n2, radius=1]    node[black, pos=0.48, fill=white] {$\alpha_{i+1}$};
    
    \draw[dashed]     let
        \p1 = ($(xi1)-(oalphai1)$),
        \n1 = {atan2(\y1,\x1)},
        \p2 = ($(xi)-(oalphai1)$),
        \n2 = {atan2(\y2,\x2)},
    in (xi1) arc[start angle=\n1, end angle=\n2+360, radius=1]; 

\draw[line width=0.75pt]     let
        \p1 = ($(xi)-(obetai)$),
        \n1 = {atan2(\y1,\x1)},
        \p2 = ($(si1)-(obetai)$),
        \n2 = {atan2(\y2,\x2)},
    in (xi) arc[start angle=\n1, end angle=\n2, radius=1];
    
    \draw[dashed, black!50]     let
        \p1 = ($(xi)-(obetai)$),
        \n1 = {atan2(\y1,\x1)},
        \p2 = ($(si1)-(obetai)$),
        \n2 = {atan2(\y2,\x2)},
    in (xi) arc[start angle=\n1, end angle=\n2-360, radius=1]    node[black, pos=0.1, fill=white] {$\beta_i$}; 

\draw[line width=0.75pt]     let
        \p1 = ($(xi1)-(obetai1)$),
        \n1 = {atan2(\y1,\x1)},
        \p2 = ($(si1)-(obetai1)$),
        \n2 = {atan2(\y2,\x2)},
    in (xi1) arc[start angle=\n1, end angle=\n2, radius=1];
    
    \draw[dashed, black!50]     let
        \p1 = ($(xi1)-(obetai1)$),
        \n1 = {atan2(\y1,\x1)},
        \p2 = ($(si1)-(obetai1)$),
        \n2 = {atan2(\y2,\x2)},
    in (xi1) arc[start angle=\n1, end angle=\n2+360, radius=1]    node[black, pos=0.18, fill=white] {$\beta_{i+1}$};

\begin{scope}[local bounding box=region]
        \fill[mygreen!50, opacity=0.5]
    let
        \p1 = ($(xi)-(obetai)$),
        \n1 = {atan2(\y1,\x1)},
        \p2 = ($(si1)-(obetai)$),
        \n2 = {atan2(\y2,\x2)},
        \p3 = ($(si1)-(obetai1)$),
        \n3 = {atan2(\y3,\x3)},
        \p4 = ($(xi1)-(obetai1)$),
        \n4 = {atan2(\y4,\x4)},
        \p5 =($(xi1)-(oalphai1)$),
        \n5={atan2(\y5,\x5)},
        \p6 =($(xi)-(oalphai1)$),
        \n6={atan2(\y6,\x6)},
    in
    (xi)
        arc[start angle=\n1, end angle=\n2, radius=1]
        arc[start angle=\n3, end angle=\n4, radius=1]
        arc[start angle=\n5, end angle=\n6, radius=1]
        -- cycle;
        \end{scope}
        
        \node[black, inner sep=1.5pt] at ($(region.center)+(0.15,0.05)$) {$\Omega_{i+1}$};

        \fill (xi1) circle[radius=0.75pt] node[above left] {$x_{i+1}$};

        \fill (xi) circle[radius=0.75pt] node[above right] {$x_i$};

        \fill (ri1) circle[radius=0.75pt] node[below right] {$r_{i+1}$};

        \fill (elli1) circle[radius=0.75pt] node[below left] {$\ell_{i+1}$};

    \end{tikzpicture}
    \caption{Proof of Lemma~\ref{lemma any two circles from F have at most one common point in omegai1}.}
    \label{figure proof of lemma any two circles have at most one common point in Omegai1}
\end{subfigure}
\caption{}
\end{figure}

\begin{lemma}
\label{lemma any two circles from F have at most one common point in omegai1}
Any two circles from \(\mathcal F\) have at most one common point in \(\Omega_{i+1}\).
\end{lemma}

\begin{proof}
By~\eqref{equation sigma passes through xi and xi1}, a circle from $\mathcal F\setminus \{\alpha_{i+1}\}$ passing through $x_i$ and $x_{i+1}$ coincides with $\beta_i$, which means $\ell_{i+1}=x_{i+1}$. However, we have $\ell_{i+1}\ne x_{i+1}$, so no circle from $\mathcal F\setminus \{\alpha_{i+1}\}$ passes through $x_i$ and $x_{i+1}$. Since the arc $\alpha_{i+1}(x_ix_{i+1})$ is outer and so intersection-free, any circle from $\mathcal F\setminus \{\alpha_{i+1}\}$ shares at most one common point with $\alpha_{i+1}$ lying in $\Omega_{i+1}$.

We claim that if a circle \(\sigma\in\mathcal F\setminus \{\alpha_{i+1}, \beta_{i+1}\}\) and \(\alpha_{i+1}\) share two common points that lie on $\alpha_{i+1}[x_{i+1}r_{i+1})$, then $\sigma$ meets $\Omega_{i+1}$ in at most one point; see the blue dashed circle in Figure~\ref{figure proof of lemma any two circles have at most one common point in Omegai1}. Indeed, since the arc $\alpha_{i+1}(x_{i}x_{i+1})$ is outer, it is disjoint from $\inter D_{\sigma}$. Thus, the arc $\alpha_{i+1}\cap \inter D_{\sigma}$ is contained in $\alpha_{i+1}[x_{i+1}x_i]$. Since the intersection $\sigma\cap \alpha_{i+1}$ lies in $\alpha_{i+1}[x_{i+1}r_{i+1})\subset \alpha_{i+1}[x_{i+1}x_i]$, we conclude that $\alpha_{i+1}\cap \inter D_{\sigma}\subset
\alpha_{i+1}(x_{i+1}r_{i+1})=\alpha_{i+1}\cap \inter D_{\beta_{i+1}}$. By Observation~\ref{observation digon inside of a disk} applied to $\{\alpha_{i+1}, \sigma, \beta_{i+1}\}$, the arc $\sigma\cap D_{\alpha_{i+1}}$ lies in $D_{\beta_{i+1}}$ and has at most one common point with $\beta_{i+1}$. Thus, $\sigma$ has at most one common point with $\Omega_{i+1}\subset D_{\alpha_{i+1}}\setminus \inter D_{\beta_{i+1}}$. Analogously, if a circle \(\sigma\in\mathcal F\setminus \{\alpha_{i+1}, \beta_i\}\) and $\alpha_{i+1}$ share two common points on $\alpha_{i+1}(\ell_{i+1}x_i]$, then $\sigma$ meets $\Omega_{i+1}$ in at most one point.

The preceding two cases show that any circle from $\mathcal F\setminus\{\alpha_{i+1}\}$ that meets $\Omega_{i+1}$ in more than one point must intersect both $\alpha_{i+1}[x_{i+1}\ell_{i+1}]$ and $\alpha_{i+1}[r_{i+1}x_i]$. It remains to consider distinct circles $\sigma, \tau \in \mathcal F\setminus \{\alpha_{i+1}\}$ such that each of them intersects these two disjoint arcs; see the purple dashed circle in Figure~\ref{figure proof of lemma any two circles have at most one common point in Omegai1}. We show that $\sigma$ and $\tau$ have at most one common point in $\Omega_{i+1}\subset D_{\alpha_{i+1}}$. Since the arc $\alpha_{i+1}(x_{i+1}x_i)$ is outer, it is disjoint from $\inter D_{\sigma}$ and $\inter D_{\tau}$. Therefore, the arcs $\alpha_{i+1}\cap \inter D_{\sigma}$ and $\alpha_{i+1}\cap \inter D_{\tau}$ are contained in $\alpha_{i+1}[x_{i+1}x_i]$. Since each of the circles $\sigma$ and $\tau$ intersects each of the disjoint arcs $\alpha_{i+1}[x_{i+1}\ell_{i+1}]$ and $\alpha_{i+1}[r_{i+1}x_i]$, which are subarcs of $\alpha_{i+1}[x_{i+1}x_i]$, the arcs $\alpha_{i+1}\cap \inter D_{\sigma}$ and $\alpha_{i+1}\cap \inter D_{\tau}$ share $\alpha_{i+1}(\ell_{i+1}r_{i+1})$; see Figure~\ref{figure proof of lemma any two circles have at most one common point in Omegai1}. By Observation~\ref{observation digon inside of a disk} applied to $\{\alpha_{i+1},\sigma,\tau\}$, the circles $\sigma$ and $\tau$ have at most one common point in $D_{\alpha_{i+1}}$. This finishes the proof.
\end{proof}

\subsection{Degenerate case: preliminary step} \label{subsection degenerate}
For the rest of the proof, we assume that \(\ell_{i+1}=x_{i+1}\). Thus, $\beta_i$ passes through $x_{i+1}$ and $x_i$. Since the arc \(\alpha_{i+1}(x_ix_{i+1})\) is outer, we have \(\alpha_{i+1}[x_{i+1}x_i]=\alpha_{i+1}\cap D_{\beta_i}\). By Observation~\ref{observation short arc in the disk}, the arc $\alpha_{i+1}[x_{i+1}x_i]$  is short, while \(\alpha_{i+1}(x_ix_{i+1})\) is long.

\begin{lemma}
\label{lemma any two circles have at most one common point in Dalphai1}
Any two circles from \(\mathcal F\setminus\{\alpha_{i+1}\}\) have at most one common point in \(D_{\alpha_{i+1}}\). 
\end{lemma}

\begin{proof}
Suppose, to the contrary, that both intersection points of two circles \(\sigma,\tau\in\mathcal F\setminus\{\alpha_{i+1}\}\), denoted by \(a\) and \(b\), lie in \(D_{\alpha_{i+1}}\); see Figure~\ref{figure lemma any two circles have at most one common point in Dalphai1}.

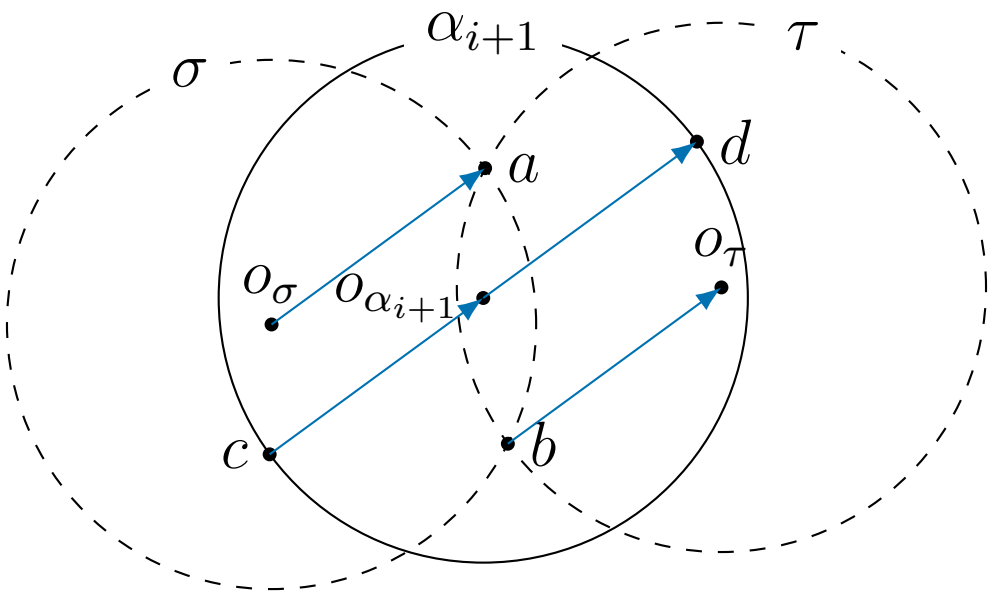
\begin{figure}[ht]
    \centering
    \begin{tikzpicture}[scale=1.75]
        \coordinate (oalphai1) at (0,0);
        \fill (oalphai1) circle[radius=0.75pt] node[left] {$o_{\alpha_{i+1}}$};
        
        \draw[ name path = alphai1] ($(oalphai1)+(1,0)$) arc[start angle =0, end angle =360, radius=1] node[pos =0.25, fill=white] {$\alpha_{i+1}$};
        
        \coordinate (osigma) at (-0.8,-0.1);
        \fill (osigma) circle[radius=0.75pt] node[above] {$o_{\sigma}$};
        \coordinate (otau) at (0.9,0.04);
        \fill (otau) circle[radius=0.75pt] node[above] {$o_{\tau}$};

        \draw[dashed, name path = sigma] ($(osigma)+(1,0)$) arc[start angle=0,end angle=360, radius=1] node[pos=0.3,fill=white] {$\sigma$};

        \draw[dashed, name path = tau] ($(otau)+(1,0)$) arc[start angle=0, end angle=360,radius=1] node[    pos=0.2,fill=white] {$\tau$};

        \path[name intersections={of=sigma and tau,by={a,b}}];

        \fill (a) circle[radius=0.75pt] node[right] {$a$};
        \fill (b) circle[radius=0.75pt] node[right] {$b$};

        \draw[myblue, -{Latex}] (osigma) -- (a);
        \draw[myblue, -{Latex}] (b) -- (otau);

        \coordinate (c) at ($(osigma)-(a)+(oalphai1)$);
        \fill (c) circle[radius=0.75pt] node[left] {$c$};

        \draw[myblue, -{Latex}] (c) -- (oalphai1);

        \coordinate (d) at ($(oalphai1)+(oalphai1)-(c)$);
        \fill (d) circle[radius=0.75pt] node[right] {$d$};

        \draw[myblue, -{Latex}] (oalphai1) -- (d);

    \end{tikzpicture}
    \caption{The antipodal points $c$ and $d$ lie on $\alpha_{i+1}[x_{i+1}x_i]$.}
    \label{figure lemma any two circles have at most one common point in Dalphai1}

\end{figure}

By Observation~\ref{observation vector equalities} applied to \(\{\tau, \sigma\}\), we have \(\overrightarrow{bo_{\tau}}=\overrightarrow{o_{\sigma}a}\). Let \(c\) and \(d\) be the antipodal points on \(\alpha_{i+1}\) such that \( \overrightarrow{co_{\alpha_{i+1}}} = \overrightarrow{o_{\alpha_{i+1}}d} = \overrightarrow{o_{\sigma}a} = \overrightarrow{bo_{\tau}}\). Therefore, the points \(a\) and \(c\), as well as the disks \(D_{\alpha_{i+1}}\) and \(D_{\sigma}\), are symmetric with respect to the midpoint of the line segment \([o_{\sigma},o_{\alpha_{i+1}}]\). Since \(a\in D_{\alpha_{i+1}}\), we have \(c\in D_{\sigma}\). Analogously, \(d\in D_{\tau}\). Therefore, neither \(c\) nor \(d\) lies on the outer arc \(\alpha_{i+1}(x_ix_{i+1})\). However, since \(c\) and \(d\) are antipodal on \(\alpha_{i+1}\), at least one of them lies on the long arc \(\alpha_{i+1}(x_ix_{i+1})\), a contradiction.
\end{proof}

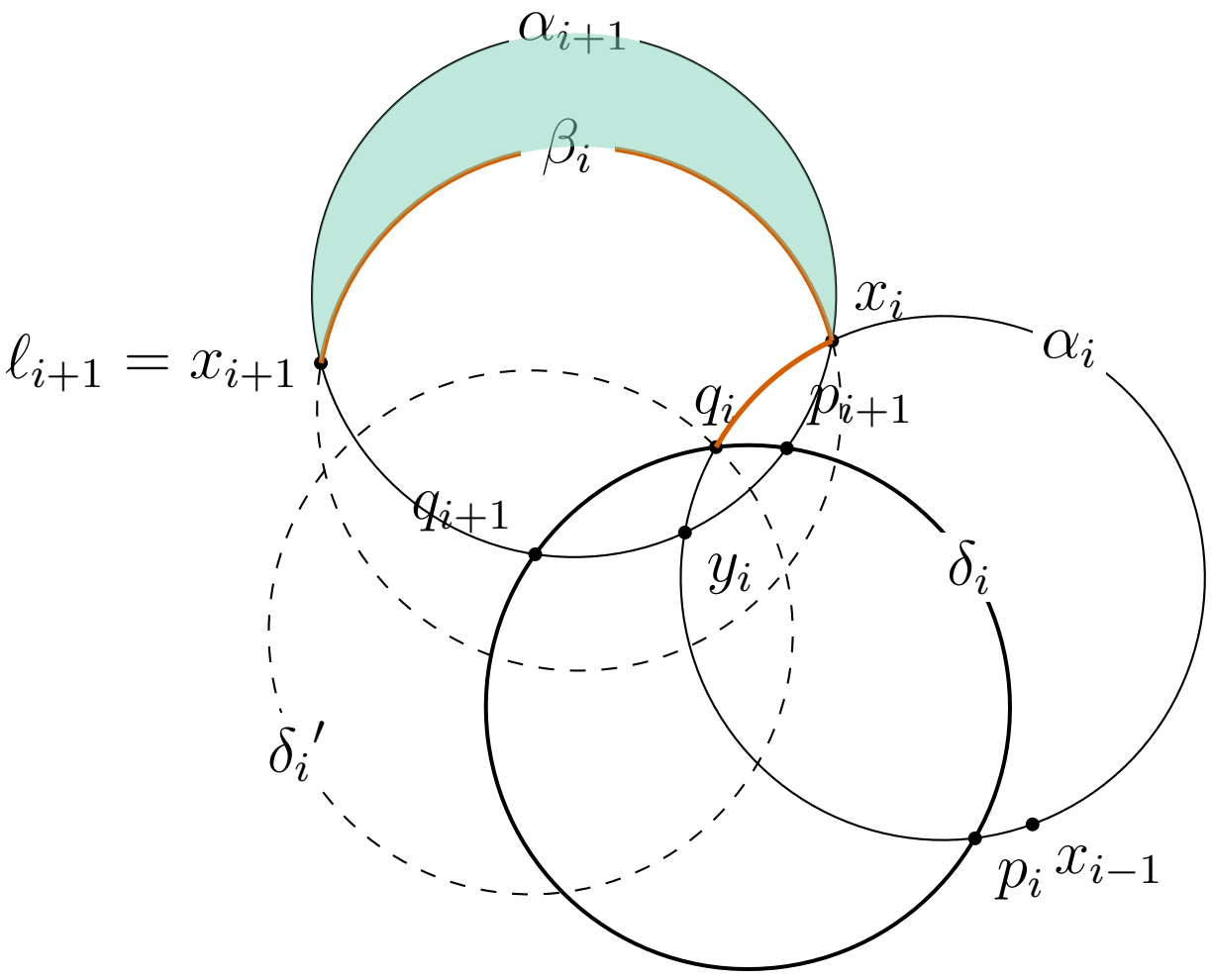
\begin{figure}[ht]
    \centering
    \begin{tikzpicture}[scale=1.75]
        \coordinate (oalphai1) at (0,0);
        \coordinate (alphai1start) at ($(oalphai1)+(1,0)$);
        \draw (1,0) arc[start angle =0, end angle=360, radius=1] node[pos=0.25,fill=white,
    inner sep=1.5pt] {$\alpha_{i+1}$};

    \coordinate (xi) at (-10:1);
    \draw (xi) arc[ start angle = 115, end angle=115+360, radius = 1] node [ pos=0.85, fill=white, inner sep=1.5pt] {$\alpha_i$};

    \coordinate (oalphai) at ($(xi)+(-180+115:1)$);
    \coordinate (qi) at ($(oalphai)+(150:1)$);
    \coordinate (odeltai) at ($(qi)+(-83:1)$);

    \draw[line width=0.75pt] (qi) arc[start angle=180-83, end angle = 360+180-83, radius = 1] node [pos=0.82, fill = white, inner sep=1.5pt] {${\delta_i}$};

    \path[name path=circleAi1] (oalphai1) circle[radius=1];
    \path[name path=circleAi] (oalphai) circle[radius=1];
    \path[name path=circleD] (odeltai) circle[radius=1];
    \path[name intersections={of=circleAi1 and circleAi,by={xi,yi} } ];
    \path[name intersections={of=circleAi1 and circleD, by={qi1,pi1} } ];
    \path[name intersections={of=circleD and circleAi,by={qii,pi} } ];

    \fill (yi) circle[radius=0.75pt] node[below right] {$y_i$};

    \fill (pi) circle[radius=0.75pt] node[below right] {$p_i$};
    \fill (qi1) circle[radius=0.75pt] node[above left] {$q_{i+1}$};
    \fill (pi1) circle[radius=0.75pt] node[above right] {$p_{i+1}$};

    \coordinate (obetai) at ($(xi)+(-165:1)$);

    \path [name path =circleBi] (obetai) circle[radius =1];
    \path[name intersections={of=circleAi1 and circleBi, by ={xi1,xii}}];
    \fill (xi1) circle[radius=0.75pt] node[left] {$\ell_{i+1}=x_{i+1}$};

    \coordinate (xim1) at ($(oalphai)+(-70:1)$);
    \fill (xim1) circle[radius=0.75pt] node[below right] {$x_{i-1}$};

    \fill (xi) circle[radius=0.75pt] node[above right] {$x_i$};

    \draw[myred, line width=1pt]
    let
        \p1 = ($(xi)-(obetai)$),
        \n1 = {atan2(\y1,\x1)},
        \p2 = ($(xi1)-(obetai)$),
        \n2 = {atan2(\y2,\x2)},
    in (xi)
    arc[start angle=\n1, end angle=\n2, radius=1] node[black, pos=0.5, fill=white] {$\beta_i$}
       ;

        \draw[dashed]
    let
        \p1 = ($(xi)-(obetai)$),
        \n1 = {atan2(\y1,\x1)},
        \p2 = ($(xi1)-(obetai)$),
        \n2 = {atan2(\y2,\x2)},
    in (xi)
    arc[start angle=\n1, end angle=\n2-360, radius=1]
       ;

     \draw[dashed] (qi) arc[start angle=180-135, end angle = 180-135+360, radius = 1] node [black, pos=0.45, fill = white, inner sep=1.5pt] {${\delta_i}'$};

    \fill (qi) circle[radius=0.75pt] node[above] {$q_i$};

\draw[myred, line width=1pt]
    let
        \p1 = ($(qi)-(oalphai)$),
        \n1 = {atan2(\y1,\x1)},
        \p2 = ($(xi)-(oalphai)$),
        \n2 = {atan2(\y2,\x2)},
    in
    (qi)
        arc[start angle=\n1, end angle=\n2, radius=1]
       ;

\fill[mygreen!50, opacity=0.5]
    let
        \p1 = ($(xi)-(oalphai1)$),
        \n1 = {atan2(\y1,\x1)},
        \p2 = ($(xi1)-(oalphai1)$),
        \n2 = {atan2(\y2,\x2)},
        \p3= ($(xi1)-(obetai)$),
        \n3={atan2(\y3,\x3)},
        \p4= ($(xi)-(obetai)$),
        \n4={atan2(\y4,\x4)},
    in (xi)
    arc[start angle=\n1, end angle=\n2+360, radius=1] 
   arc[start angle=\n3, end angle=\n4, radius =1] 
       ;

    \end{tikzpicture}
    \caption{The red arcs are intersection-free.}
    \label{figure definition of qi pi qi1 pi1}
\end{figure}

We claim that the arc \(\beta_i(x_ix_{i+1})\) is intersection-free; see one of the red arcs in Figure~\ref{figure definition of qi pi qi1 pi1}. Indeed, suppose that a circle from \(\mathcal F\setminus\{\beta_i, \alpha_{i+1}\}\) intersects this arc, which means that it enters, at a point of this arc, the interior of the compact region bounded by $\beta_i[x_ix_{i+1}]\cup \alpha_{i+1}[x_ix_{i+1}]$; see the green region in the same figure. Therefore, it meets the boundary of this region at another point. However, the arc $\alpha_{i+1}(x_ix_{i+1})$ is outer and so intersection-free. Hence, this circle and $\beta_i$ share two common points in $D_{\alpha_{i+1}}$, a contradiction to the preceding lemma.

In the rest of the paper, to recall that the arc $\beta_{i}(x_ix_{i+1})$ is intersection-free, we call it \textit{almost-outer}. As usual, if needed, in figures, we color this arc in red.

Let \(q_i\) be the intersection point on $\alpha_i(x_iy_i]$ such that the arc \(\alpha_i(x_iq_i)\subset D_{\alpha_{i+1}}\) is intersection-free; see one of the red arcs in Figure~\ref{figure definition of qi pi qi1 pi1}. It can happen that \(q_i=y_i\). 

In the rest of the paper, to recall that $\alpha_i(x_iq_i)$ is intersection-free, we simply say that it is \textit{intersection-free by definition}. Also, if needed, in figures, we color this arc in red.

If $q_i$ is a light point, then there is nothing to prove. Therefore, we assume that there exist at least two circles from \(\mathcal F\setminus\{\alpha_i,\alpha_{i+1}\}\) passing through \(q_i\). Choose two of them and denote them by \(\delta_i\) and \(\delta_i'\). Without loss of generality, we may assume that $\delta_i'$ points into $\delta_i$ at $q_i$ clockwise; see Figure~\ref{figure definition of qi pi qi1 pi1}.

Since \(q_i\in D_{\alpha_{i+1}}\), the circle \(\delta_i\) intersects \(\alpha_{i+1}\) at two points, which we denote by \(q_{i+1}\) and \(p_{i+1}\). Note that if \(q_i=y_i\), then either \(q_{i+1}\) or \(p_{i+1}\) coincides with \(y_i\). Without loss of generality, assume that the points \(q_{i+1}\ne p_{i+1}\) occur counterclockwise on \(\alpha_{i+1}[x_{i+1}x_i]\); see Figure~\ref{figure definition of qi pi qi1 pi1}. Since the arc \(\alpha_{i+1}(x_ix_{i+1})\) is outer, it is disjoint from \(\alpha_{i+1}\cap D_{\delta_i}\), so  \(\alpha_{i+1}\cap D_{\delta_i}= \alpha_{i+1}[q_{i+1}p_{i+1}]\). Thus, \(\delta_i[p_{i+1}q_{i+1}] =\delta_i\cap D_{\alpha_{i+1}}\) and so $q_i\in D_{\alpha_{i+1}}$ lies on that arc.

By Lemma~\ref{lemma any two circles have at most one common point in Dalphai1}, the only circle from $\mathcal F\setminus \{\alpha_{i+1}\}$ passing through $x_i$ and $q_i$ is $\alpha_i$, so $\delta_i$ does not pass through $x_i$, that is, $p_{i+1}\ne x_i$ and $q_{i+1}\ne x_i$. 

By the same lemma, the point \(q_i\) is the only intersection point of the arc \(\delta_i\cap D_{\alpha_{i+1}}\) and \(\alpha_i\). Hence, one of the endpoints of the arc \(\delta_i\cap D_{\alpha_{i+1}}\), the points $p_{i+1}$ and $q_{i+1}$, lies on $\alpha_{i+1}[x_{i+1}y_i]\subset \alpha_{i+1}\setminus \inter D_{\alpha_i}$, while the other lies on $\alpha_{i+1}[y_ix_i)\subseteq \alpha_{i+1}\cap D_{\alpha_i}$. Since the points \(q_{i+1}\ne p_{i+1}\) occur counterclockwise on $\alpha_{i+1}[x_{i+1}x_i]$, we conclude that \(q_{i+1}\in \alpha_{i+1}[x_{i+1}y_i]\) and \(p_{i+1}\in\alpha_{i+1}[y_ix_i)\). Therefore, $q_{i+1}\not \in \inter D_{\alpha_{i}}$ and $p_{i+1}\in D_{\alpha_i}$.

Since $p_{i+1},q_i,q_{i+1}$ occur counterclockwise on $\delta_i$, with $p_{i+1}\in D_{\alpha_i}$, $q_{i+1}\notin\inter D_{\alpha_i}$, and $p_{i+1}\ne q_{i+1}$, we conclude that \(\delta_i\) points into \(\alpha_i\) at \(q_i\) clockwise. Using the same argument, we show that \(\delta_i'\) points into \(\alpha_i\) at \(q_i\) clockwise.

In the rest of the paper, to recall that $\delta_i'$ points, at $q_i$, into $\alpha_i$ clockwise and into $\delta_i$ clockwise, we refer to these facts as \textit{by the properties of $\delta_i'$ at $q_i$}.

We claim that \(q_{i+1}\ne x_{i+1}\), that is, \(q_{i+1}\in \alpha_{i+1}(x_{i+1}y_i]\). Indeed, by Lemma~\ref{lemma any two circles have at most one common point in Dalphai1}, the point \(q_i\) is the only common point of the circles \(\delta_i\) and \(\delta_i'\) lying in \(D_{\alpha_{i+1}}\). By the properties of $\delta_i'$ at $q_i$, the circle \(\delta_i'\) points into \(\delta_i\) at \(q_i\) clockwise, so $\delta_i$ points into $\delta_i'$ at $q_i$ counterclockwise. Combining these statements, we conclude that \( \delta_i(q_iq_{i+1}]=\delta_i\cap D_{\alpha_{i+1}}\cap \inter D_{\delta_i'}\). Suppose that \(q_{i+1}=x_{i+1}\). Then $q_i\ne q_{i+1}$, which implies that the arc $\delta_i(q_iq_{i+1}]$ is not empty, hence its endpoint $q_{i+1}=x_{i+1}$ lies in the open disk $\inter D_{\delta_i'}$. However, $x_{i+1}$ is an outer point, a contradiction.

In the rest of the paper, to recall that $q_{i+1}\in \alpha_{i+1}(x_{i+1}y_i]$ and $p_{i+1}\in\alpha_{i+1}[y_ix_i)$, as shown above, we refer to these facts as \textit{according to the positions of $q_{i+1}$ and $p_{i+1}$ on $\alpha_{i+1}$}.

Finally, let \(p_i\) be the intersection point of \(\delta_i\) and \(\alpha_i\) distinct from \(q_i\). As discussed above, the circle \(\delta_i\) points into \(\alpha_i\) at \(q_i\) clockwise. Therefore, \(\delta_i[p_iq_i]=\delta_i\cap D_{\alpha_i}\), so \(\alpha_i[q_ip_i]=\alpha_i\cap D_{\delta_i}\). In particular, \(\alpha_i[q_ip_i]\subseteq\alpha_i(x_ix_{i-1}]\).

\subsection{Degenerate case: Step 1}
In this subsection, we suppose that $r_{i+1}\in \alpha_{i+1}[q_{i+1}x_i)$; see the purple arc in Figure~\ref{figure red blue and green}. 

We claim that the circle $\beta_{i+1}$ passing through $r_{i+1}$ and $x_{i+1}$ intersects the arc $\delta_i[q_iq_{i+1}]$. If $r_{i+1}=q_{i+1}$, there is nothing to prove. So, we assume $r_{i+1}\ne q_{i+1}$. Hence, the circle $\beta_{i+1}$ enters, at the point $r_{i+1}\in \alpha_{i+1}(q_{i+1}x_i)$, the interior of the compact region bounded by the union of the arcs
\[
\alpha_i[x_iq_i]\cup \delta_i[q_iq_{i+1}]\cup \alpha_{i+1}[q_{i+1}x_i];
\]
see the green region in Figure~\ref{figure red blue and green}. Therefore, it meets the boundary of this region at another point. According to the position of $q_{i+1}$ on $\alpha_{i+1}$ (see Section~\ref{subsection degenerate}), we have $q_{i+1}\in \alpha_{i+1}(x_{i+1}x_i]$, and so the only point at which $\beta_{i+1}$ intersects the arc $\alpha_{i+1}[q_{i+1}x_i]$ is $r_{i+1}$. However, the arc $\alpha_i(x_iq_i)$ is intersection-free by definition, so $\beta_{i+1}$ intersects the arc $\delta_i[q_iq_{i+1})$. 

Lemma~\ref{lemma any two circles have at most one common point in Dalphai1} implies that $\beta_{i+1}$ and $\delta_i$ share at most one common point in $D_{\alpha_{i+1}}$. It follows that they have a unique intersection point in $D_{\alpha_{i+1}}$, denoted by $s_{i+1}$, and this point lies on $\delta_i[q_iq_{i+1}]$; see the blue arc in Figure~\ref{figure red blue and green}.

\begin{figure}[ht]
    \centering
\begin{subfigure}{0.495\textwidth}
\centering
    \begin{tikzpicture}[scale=1.75]
        \coordinate (oalphai1) at (0,0);

    \coordinate (xi) at (-10:1);
    
    \coordinate (oalphai) at ($(xi)+(-180+105:1)$);
    \coordinate (qi) at ($(oalphai)+(150:1)$);
    \coordinate (odeltai) at ($(qi)+(-83:1)$);
    
    \path[overlay,name path=circleAi1] (oalphai1) circle[radius=1];
    \path[overlay,name path=circleAi] (oalphai) circle[radius=1];
    \path[overlay,name path=circleD] (odeltai) circle[radius=1];
    \path[overlay,name intersections={of=circleAi1 and circleAi,by={xi,yi} } ];
    \path[overlay,name intersections={of=circleAi1 and circleD, by={qi1,pi1} } ];
    \path[overlay,name intersections={of=circleD and circleAi,by={qii,pi} } ];

    \fill (qi1) circle[radius=0.75pt] node[below left] {$q_{i+1}$};

    \coordinate (obetai) at ($(xi)+(-165:1)$);

    \path[overlay,name path =circleBi] (obetai) circle[radius =1];
    \path[overlay,name intersections={of=circleAi1 and circleBi, by ={xi1,xii}}];
    \fill (xi1) circle[radius=0.75pt] node[left] {$x_{i+1}$};

    \coordinate (obetai1) at ($(xi1)+(-70:1)$);

    \path[overlay,name path=CircleBi1] (obetai1) circle[radius=1];

    \path[overlay,name intersections={of = CircleBi1 and circleD, by={si1,xi111}}];

    \path[overlay,name intersections={of = CircleBi1 and circleAi1, by={ri1, xxx}}];

    \fill (xi) circle[radius=0.75pt] node[above right] {$x_i$};

    \coordinate (odeltai1) at ($(qi)+(-135:1)$);

    \path[overlay,name path=deltai1] (odeltai1) circle[radius=1];

    \path[overlay,name intersections={of=deltai1 and CircleBi1, by={hi1, tii}}];

\fill (qi) circle[radius=0.75pt] node[above left] {$q_i$};

\draw[mypurple, line width=1pt]
    let
        \p1 = ($(qi1)-(oalphai1)$),
        \n1 = {atan2(\y1,\x1)},
        \p2 = ($(xi)-(oalphai1)$),
        \n2 = {atan2(\y2,\x2)},
    in
    (qi1)
        arc[start angle=\n1, end angle=\n2, radius=1]
       ;

\draw[dashed, line width=0.75pt]
    let
        \p1 = ($(qi1)-(oalphai1)$),
        \n1 = {atan2(\y1,\x1)},
        \p2 = ($(xi)-(oalphai1)$),
        \n2 = {atan2(\y2,\x2)},
    in
    (qi1)
        arc[start angle=\n1+360, end angle=\n2, radius=1]  node [black, pos =0.63, fill=white] {$\alpha_{i+1}$}
       ;

\draw[myred, line width=1pt]
    let
        \p1 = ($(qi)-(oalphai)$),
        \n1 = {atan2(\y1,\x1)},
        \p2 = ($(xi)-(oalphai)$),
        \n2 = {atan2(\y2,\x2)},
    in
    (qi)
        arc[start angle=\n1, end angle=\n2, radius=1]
       ;

\draw[dashed, black!50]
    let
        \p1 = ($(qi)-(oalphai)$),
        \n1 = {atan2(\y1,\x1)},
        \p2 = ($(xi)-(oalphai)$),
        \n2 = {atan2(\y2,\x2)},
    in
    (qi)
        arc[start angle=\n1-360, end angle=\n2, radius=1] node [black, pos =0.8, fill=white] {$\alpha_i$}
       ;

\draw[myblue, line width=1pt]
    let
        \p1 = ($(qi1)-(odeltai)$),
        \n1 = {atan2(\y1,\x1)},
        \p2 = ($(qi)-(odeltai)$),
        \n2 = {atan2(\y2,\x2)},
    in
    (qi1)
        arc[start angle=\n1, end angle=\n2, radius=1];
       
\draw[dashed, black!50]
    let
        \p1 = ($(qi1)-(odeltai)$),
        \n1 = {atan2(\y1,\x1)},
        \p2 = ($(qi)-(odeltai)$),
        \n2 = {atan2(\y2,\x2)},
    in (qi1) arc[start angle=\n1-360, end angle=\n2, radius=1] node[black, pos=0.83, fill=white] {$\delta_i$}
       ;

\draw[dashed, black!50]
    let
        \p1 = ($(xi1)-(obetai)$),
        \n1 = {atan2(\y1,\x1)},
        \p2 = ($(xi)-(obetai)$),
        \n2 = {atan2(\y2,\x2)},
    in (xi1) arc[start angle=\n1-360, end angle=\n2, radius=1] 
       ;

\coordinate (obetai1) at ($(xi1)+(-80:1)$);

\draw[dashed, name path = betai1]
    let
        \p1 = ($(xi1)-(obetai1)$),
        \n1 = {atan2(\y1,\x1)},
    in (xi1) arc[start angle = \n1, end angle =\n1 - 360, radius = 1] node [black, pos=0.8, fill =white] {$\beta_{i+1}$};

\path[overlay,name intersections={of=circleAi1 and betai1,by={xiii,ri1} } ];

\fill[black] (ri1) circle [radius=0.75pt] node [below right] {$r_{i+1}$};
        
\draw[dashed]
    let
        \p1 = ($(xi1)-(obetai)$),
        \n1 = {atan2(\y1,\x1)},
        \p2 = ($(xi)-(obetai)$),
        \n2 = {atan2(\y2,\x2)},
    in (xi1) arc[start angle=\n1, end angle=\n2, radius=1] node[black, pos=0.5, fill=white] {$\beta_i$}
       ;

\fill[mygreen!50, opacity=0.5]
    let
        \p1 = ($(qi)-(odeltai)$),
        \n1 = {atan2(\y1,\x1)},
        \p2 = ($(qi1)-(odeltai)$),
        \n2 = {atan2(\y2,\x2)},
        \p3= ($(qi1)-(oalphai1)$),
        \n3={atan2(\y3,\x3)},
        \p4= ($(xi)-(oalphai1)$),
        \n4={atan2(\y4,\x4)},
        \p5= ($(xi)-(oalphai)$),
        \n5={atan2(\y5,\x5)},
        \p6= ($(qi)-(oalphai)$),
        \n6={atan2(\y6,\x6)},
    in (qi)
    arc[start angle=\n1, end angle=\n2, radius=1] 
   arc[start angle=\n3, end angle=\n4, radius =1] 
arc[start angle=\n5, end angle=\n6, radius=1]
       ;

    \end{tikzpicture}
    \caption{The circle $\beta_{i+1}$ meets the blue arc.}
    \label{figure red blue and green}
\end{subfigure}
\hfill
\begin{subfigure}{0.495\textwidth}
\centering
    \begin{tikzpicture}[scale=1.75]
        \coordinate (oalphai1) at (0,0);

    \coordinate (xi) at (-10:1);

    \coordinate (oalphai) at ($(xi)+(-180+105:1)$);
    \coordinate (qi) at ($(oalphai)+(150:1)$);
    \coordinate (odeltai) at ($(qi)+(-83:1)$);

    \path[overlay,name path=circleAi1] (oalphai1) circle[radius=1];
    \path[overlay,name path=circleAi] (oalphai) circle[radius=1];
    \path[overlay,name path=circleD] (odeltai) circle[radius=1];
    \path[overlay,name intersections={of=circleAi1 and circleAi,by={xi,yi} } ];
    \path[overlay,name intersections={of=circleAi1 and circleD, by={qi1,pi1} } ];
    \path[overlay,name intersections={of=circleD and circleAi,by={qii,pi} } ];
    
    \coordinate (obetai) at ($(xi)+(-165:1)$);

    \path[overlay,name path =circleBi] (obetai) circle[radius =1];
    \path[overlay,name intersections={of=circleAi1 and circleBi, by ={xi1,xii}}];
    \fill (xi1) circle[radius=0.75pt] node[left] {$x_{i+1}$};

    \coordinate (obetai1) at ($(xi1)+(-60:1)$);

    \path[overlay,name path=CircleBi1] (obetai1) circle[radius=1];

    \path[overlay,name intersections={of = CircleBi1 and circleD, by={si1,xi111}}];

    \path[overlay,name intersections={of = CircleBi1 and circleAi1, by={ri1, xxx}}];

    \fill (xi) circle[radius=0.75pt] node[above right] {$x_i$};

    \coordinate (ogammai) at ($(xi)+(-105:1)$);

    \draw[dashed] 
    let
        \p1=($(xi)-(ogammai)$),
        \n1 = {atan2(\y1,\x1)},
    in (xi)      
    arc[start angle=\n1, end angle=\n1-360, radius=1] 
    node [black, pos =0.15, fill=white] {$\gamma_i$};
    
    \coordinate (odeltai1) at ($(qi)+(-135:1)$);

    \path[overlay,name path=deltai1] (odeltai1) circle[radius=1];

    \path[overlay,name intersections={of=deltai1 and CircleBi1, by={hi1, tii}}];

\draw[dashed, line width=0.75pt]
    let
        \p1 = ($(qi1)-(oalphai1)$),
        \n1 = {atan2(\y1,\x1)},
    in
    (qi1)
        arc[start angle=\n1+360, end angle=\n1, radius=1]  node [black, pos =0.48, fill=white] {$\alpha_{i+1}$}
       ;

\draw
    let
        \p1 = ($(qi)-(oalphai)$),
        \n1 = {atan2(\y1,\x1)},
        \p2 = ($(xi)-(oalphai)$),
        \n2 = {atan2(\y2,\x2)},
    in
    (qi)
        arc[start angle=\n1, end angle=\n2, radius=1]
       ;

\draw[dashed, black!50]
    let
        \p1 = ($(qi)-(oalphai)$),
        \n1 = {atan2(\y1,\x1)},
        \p2 = ($(xi)-(oalphai)$),
        \n2 = {atan2(\y2,\x2)},
    in
    (qi)
        arc[start angle=\n1-360, end angle=\n2, radius=1] node [black, pos =0.8, fill=white] {$\alpha_i$}
       ;

\draw[dashed]
    let
        \p1 = ($(qi1)-(odeltai)$),
        \n1 = {atan2(\y1,\x1)},
        \p2 = ($(qi)-(odeltai)$),
        \n2 = {atan2(\y2,\x2)},
    in
    (qi1)
        arc[start angle=\n1, end angle=\n2, radius=1]
       ;

\draw[dashed, black!50]
    let
        \p1 = ($(xi1)-(obetai)$),
        \n1 = {atan2(\y1,\x1)},
        \p2 = ($(xi)-(obetai)$),
        \n2 = {atan2(\y2,\x2)},
    in (xi1) arc[start angle=\n1-360, end angle=\n2, radius=1] 
       ;

\draw
    let
        \p1 = ($(xi1)-(obetai)$),
        \n1 = {atan2(\y1,\x1)},
        \p2 = ($(xi)-(obetai)$),
        \n2 = {atan2(\y2,\x2)},
    in (xi1) arc[start angle=\n1, end angle=\n2, radius=1] node[black, pos=0.5, fill=white] {$\beta_i$}
       ;

\path[overlay,name path=unit1] (xi1) circle [radius=1];
\path[overlay,name path=unit2] (qi) circle [radius=1];
\path[overlay, name intersections={of=unit1 and unit2, by={cent2, cent1}}];

\draw
    let
        \p1 = ($(qi)-(cent1)$),
        \n1 = {atan2(\y1,\x1)},
        \p2 = ($(xi1)-(cent1)$),
        \n2 = {atan2(\y2,\x2)},
    in (qi) arc[start angle=\n1, end angle=\n2, radius=1]
       ;

\draw[dashed]
    let
        \p1 = ($(qi)-(cent1)$),
        \n1 = {atan2(\y1,\x1)},
        \p2 = ($(xi1)-(cent1)$),
        \n2 = {atan2(\y2,\x2)},
    in (qi) arc[start angle=\n1, end angle=\n2-360, radius=1] node [black, pos=0.8, fill=white] {$\beta_{i+1}$}
       ;

\fill[myblue!50, opacity=0.5]
    let
        \p1 = ($(qi)-(cent1)$),
        \n1 = {atan2(\y1,\x1)},
        \p2 = ($(xi1)-(cent1)$),
        \n2 = {atan2(\y2,\x2)},
        \p3= ($(xi1)-(obetai)$),
        \n3={atan2(\y3,\x3)},
        \p4= ($(xi)-(obetai)$),
        \n4={atan2(\y4,\x4)},
        \p5= ($(xi)-(oalphai)$),
        \n5={atan2(\y5,\x5)},
        \p6= ($(qi)-(oalphai)$),
        \n6={atan2(\y6,\x6)},
    in (qi)
    arc[start angle=\n1, end angle=\n2, radius=1] 
   arc[start angle=\n3, end angle=\n4, radius =1] 
arc[start angle=\n5, end angle=\n6, radius=1]
       ;

\fill (qi) circle[radius=1pt] node[below left,fill=white] {$s_{i+1}=q_i$};

    \end{tikzpicture}
    \caption{The blue region is an MR region.}
\label{figure si1 = qi}
\end{subfigure}    
    
\caption{}
    \label{figure degenerate case step 1}
\end{figure}

Suppose $s_{i+1}=q_i$. Consider the compact region bounded by the union of the arcs
\[
    \beta_{i}[x_ix_{i+1}]\cup \beta_{i+1}[q_{i}x_{i+1}]\cup \alpha_i[x_iq_{i}],
\]
which lies in $D_{\alpha_{i+1}}$; see the blue region in Figure~\ref{figure si1 = qi}. Lemma~\ref{lemma any two circles have at most one common point in Dalphai1} implies that this is an $\mathcal F\setminus\{\alpha_{i+1}\}$-MR region formed by the tuple $(\beta_i,\alpha_i, \beta_{i+1},\gamma_i)$. Indeed, by the properties of $\gamma_i$ at $x_i$, it enters the interior of this region at $x_i$. Therefore, Lemma~\ref{Motzkin-Rabin lemma} gives a light point.

\begin{figure}[ht]
    \centering
    \begin{tikzpicture}[scale=1.75]
        \coordinate (oalphai1) at (0,0);

    \coordinate (xi) at (-10:1);

    \coordinate (oalphai) at ($(xi)+(-180+115:1)$);
    \coordinate (qi) at ($(oalphai)+(150:1)$);
    \coordinate (odeltai) at ($(qi)+(-83:1)$);

    \path[name path=circleAi1] (oalphai1) circle[radius=1];
    \path[name path=circleAi] (oalphai) circle[radius=1];
    \path[name path=circleD] (odeltai) circle[radius=1];
    \path[name intersections={of=circleAi1 and circleAi,by={xi,yi} } ];
    \path[name intersections={of=circleAi1 and circleD, by={qi1,pi1} } ];
    \path[name intersections={of=circleD and circleAi,by={qii,pi} } ];

    \fill (qi1) circle[radius=0.75pt] node[below left] {$q_{i+1}$};

    \coordinate (obetai) at ($(xi)+(-165:1)$);

    \path [name path =circleBi] (obetai) circle[radius =1];
    \path[name intersections={of=circleAi1 and circleBi, by ={xi1,xii}}];
    \fill (xi1) circle[radius=0.75pt] node[left] {$x_{i+1}$};

    \coordinate (obetai1) at ($(xi1)+(-70:1)$);

    \path [name path=CircleBi1] (obetai1) circle[radius=1];

    \path [name intersections={of = CircleBi1 and circleD, by={si1,xi111}}];

    \path [name intersections={of = CircleBi1 and circleAi1, by={ri1, xxx}}];

    \fill (si1) circle [radius=0.75pt] node[left] {$s_{i+1}$};

    \fill (xi) circle[radius=0.75pt] node[above right] {$x_i$};

    \coordinate (odeltai1) at ($(qi)+(-135:1)$);

    \path [name path=deltai1] (odeltai1) circle[radius=1];

    \path [name intersections={of=deltai1 and CircleBi1, by={hi1, tii}}];

    \fill (hi1) circle[radius=0.75pt] node[above] {$h_{i+1}$};

    \fill (qi) circle[radius=0.75pt] node[above] {$q_i$};

\draw[dashed]
    let
        \p1 = ($(qi1)-(oalphai1)$),
        \n1 = {atan2(\y1,\x1)}
    in
    (qi1)
        arc[start angle=\n1, end angle=\n1-360, radius=1] node[pos= 0.48, fill=white] {$\alpha_{i+1}$};

\draw[dashed]
    let
        \p1 = ($(xi1)-(obetai1)$),
        \n1 = {atan2(\y1,\x1)},
        \p2 = ($(si1)-(obetai1)$),
        \n2 = {atan2(\y2,\x2)},
    in
    (xi1)
        arc[start angle=\n1-360, end angle=\n2, radius=1] node [black, pos=0.3, fill=white] {$\beta_{i+1}$}
       ;       

\draw
    let
        \p1 = ($(xi1)-(obetai1)$),
        \n1 = {atan2(\y1,\x1)},
        \p2 = ($(si1)-(obetai1)$),
        \n2 = {atan2(\y2,\x2)},
    in
    (xi1)
        arc[start angle=\n1, end angle=\n2, radius=1]
       ;  
       
\draw[myred, line width=1pt]
    let
        \p1 = ($(qi)-(oalphai)$),
        \n1 = {atan2(\y1,\x1)},
        \p2 = ($(xi)-(oalphai)$),
        \n2 = {atan2(\y2,\x2)},
    in
    (qi)
        arc[start angle=\n1, end angle=\n2, radius=1]
       ;

\draw[dashed]
    let
        \p1 = ($(yi)-(oalphai)$),
        \n1 = {atan2(\y1,\x1)},
        \p2 = ($(qi)-(oalphai)$),
        \n2 = {atan2(\y2,\x2)},
    in
    (yi)
        arc[start angle=\n1, end angle=\n2, radius=1]
       ;

\draw[dashed, black!50]
    let
        \p1 = ($(yi)-(oalphai)$),
        \n1 = {atan2(\y1,\x1)},
        \p2 = ($(xi)-(oalphai)$),
        \n2 = {atan2(\y2,\x2)},
    in
    (yi)
        arc[start angle=\n1-360, end angle=\n2, radius=1] node [black, pos =0.8, fill=white] {$\alpha_i$}
       ;

\draw
    let
        \p1 = ($(qi)-(odeltai)$),
        \n1 = {atan2(\y1,\x1)},
        \p2 = ($(si1)-(odeltai)$),
        \n2 = {atan2(\y2,\x2)},
    in
    (qi)
        arc[start angle=\n1, end angle=\n2, radius=1]
       ;

\draw[dashed]
    let
        \p1 = ($(qi1)-(odeltai)$),
        \n1 = {atan2(\y1,\x1)},
        \p2 = ($(si1)-(odeltai)$),
        \n2 = {atan2(\y2,\x2)},
    in
    (qi1)
        arc[start angle=\n1, end angle=\n2, radius=1]
       ;

\draw[dashed]
    let
        \p1 = ($(qi)-(odeltai)$),
        \n1 = {atan2(\y1,\x1)},
        \p2 = ($(pi1)-(odeltai)$),
        \n2 = {atan2(\y2,\x2)},
    in
    (qi)
        arc[start angle=\n1, end angle=\n2, radius=1]
       ;

\draw[dashed, black!50]
    let
        \p1 = ($(qi1)-(odeltai)$),
        \n1 = {atan2(\y1,\x1)},
        \p2 = ($(pi1)-(odeltai)$),
        \n2 = {atan2(\y2,\x2)},
    in (qi1) arc[start angle=\n1-360, end angle=\n2, radius=1] node[black, pos=0.83, fill=white] {$\delta_i$}
       ;

\draw[dashed, black!50]
    let
        \p1 = ($(xi1)-(obetai)$),
        \n1 = {atan2(\y1,\x1)},
        \p2 = ($(xi)-(obetai)$),
        \n2 = {atan2(\y2,\x2)},
    in (xi1) arc[start angle=\n1-360, end angle=\n2, radius=1] 
       ;

\draw[myred, line width=1pt]
    let
        \p1 = ($(xi1)-(obetai)$),
        \n1 = {atan2(\y1,\x1)},
        \p2 = ($(xi)-(obetai)$),
        \n2 = {atan2(\y2,\x2)},
    in (xi1) arc[start angle=\n1, end angle=\n2, radius=1] node[black, pos=0.5, fill=white] {$\beta_i$}
       ;

\draw
    let
        \p1 = ($(qi)-(odeltai1)$),
        \n1 = {atan2(\y1,\x1)},
        \p2 = ($(hi1)-(odeltai1)$),
        \n2 = {atan2(\y2,\x2)},
    in (qi) arc[start angle=\n1, end angle=\n2, radius=1]
       ;

\draw[dashed, black!50]
    let
        \p1 = ($(qi)-(odeltai1)$),
        \n1 = {atan2(\y1,\x1)},
        \p2 = ($(hi1)-(odeltai1)$),
        \n2 = {atan2(\y2,\x2)},
    in (qi) arc[start angle=\n1, end angle=\n2-360, radius=1] node[black, pos=0.15, fill=white] {$\delta_i'$};
   
   \fill[myblue!50, opacity=0.5]
    let
        \p1 = ($(xi)-(obetai)$),
        \n1 = {atan2(\y1,\x1)},
        \p2 = ($(xi1)-(obetai)$),
        \n2 = {atan2(\y2,\x2)},
        \p3 = ($(xi1)-(obetai1)$),
        \n3 = {atan2(\y3,\x3)},
        \p4 = ($(hi1)-(obetai1)$),
        \n4 = {atan2(\y4,\x4)},
        \p5 =($(hi1)-(odeltai1)$),
        \n5={atan2(\y5,\x5)},
        \p6 =($(qi)-(odeltai1)$),
        \n6={atan2(\y6,\x6)},
        \p7 =($(qi)-(oalphai)$),
        \n7={atan2(\y7,\x7)},
        \p8 =($(xi)-(oalphai)$),
        \n8={atan2(\y8,\x8)}
    in
    (xi)
        arc[start angle=\n1, end angle=\n2, radius=1]
        arc[start angle=\n3, end angle=\n4, radius=1]
        arc[start angle=\n5, end angle=\n6, radius=1]
        arc[start angle=\n7, end angle=\n8, radius=1]
        -- cycle;

       \fill[mygreen!50, opacity=0.5]
    let
        \p1 =($(hi1)-(odeltai1)$),
        \n1={atan2(\y1,\x1)},
        \p2 =($(qi)-(odeltai1)$),
        \n2={atan2(\y2,\x2)},
        \p3 =($(qi)-(odeltai)$),
        \n3={atan2(\y3,\x3)},
        \p4 =($(si1)-(odeltai)$),
        \n4={atan2(\y4,\x4)},
        \p5 =($(si1)-(obetai1)$),
        \n5={atan2(\y5,\x5)},
        \p6 =($(hi1)-(obetai1)$),
        \n6={atan2(\y6,\x6)}
    in
    (hi1)
        arc[start angle=\n1, end angle=\n2, radius=1]
        arc[start angle=\n3, end angle=\n4, radius=1]
        arc[start angle=\n5, end angle=\n6, radius=1]
        -- cycle;

    \end{tikzpicture}
    \caption{The red arcs are intersection-free.}
    \label{figure degenerate case step 1 real}
\end{figure}
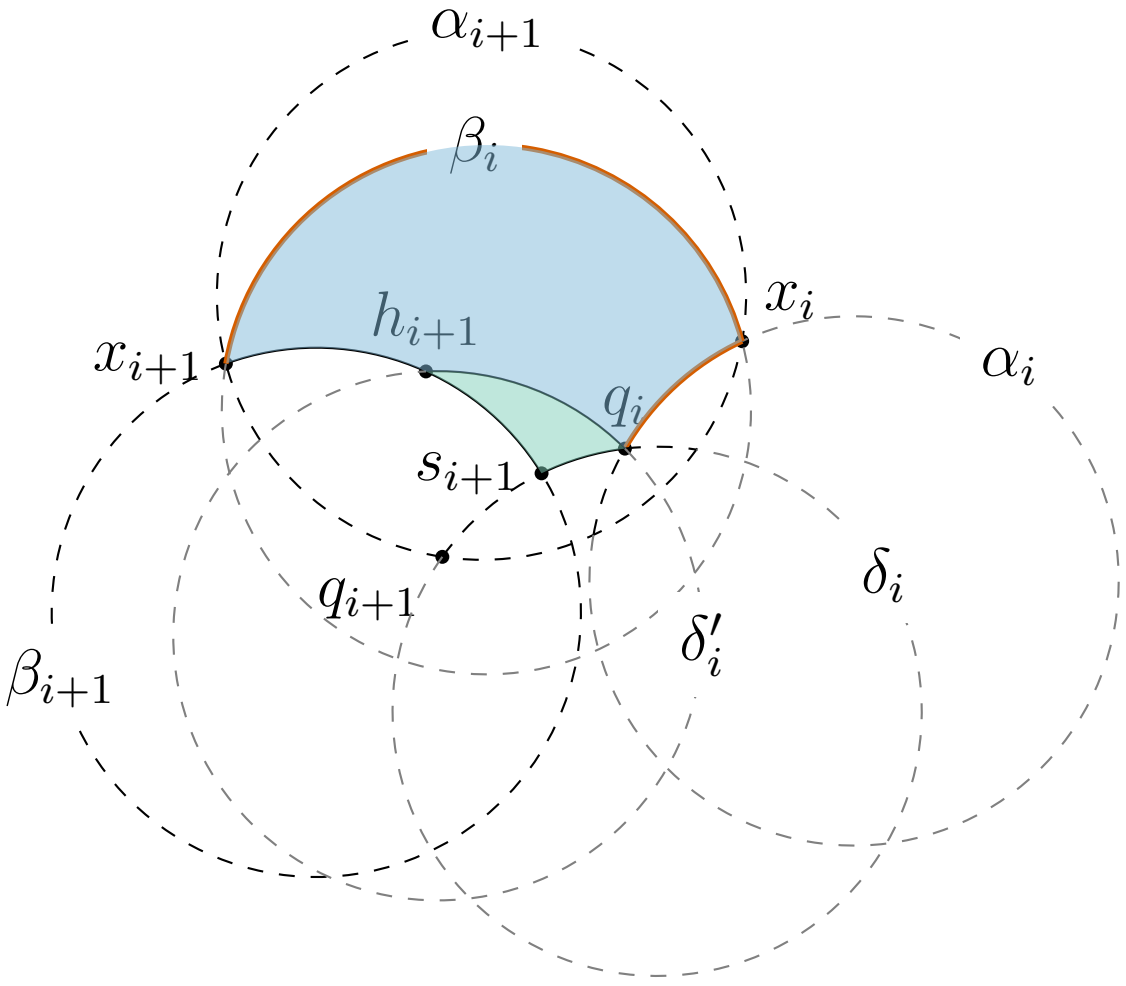

Suppose $s_{i+1} \in \delta_i(q_iq_{i+1}]$. Consider the compact region bounded by the union of the arcs
\[
    \beta_i[x_ix_{i+1}]\cup \beta_{i+1}[s_{i+1}x_{i+1}]\cup {\delta_i}[q_is_{i+1}]\cup \alpha_{i}[x_iq_i],
\]
which lies in $D_{\alpha_{i+1}}$; see the union of the blue and green regions in Figure~\ref{figure degenerate case step 1 real}. By the properties of $\delta_i'$ at $q_i$ (see Section~\ref{subsection degenerate}), it enters the interior of this region at $q_i$ and so meets its boundary at another point. Lemma~\ref{lemma any two circles have at most one common point in Dalphai1} implies that $\delta_i'$ does not intersect the arcs $\delta_i(q_is_{i+1}]$ and $\alpha_i[x_iq_i)$. Since the arc $\beta_i(x_ix_{i+1})$ is almost-outer and so intersection-free, $\delta_i'$ intersects the arc $\beta_{i+1}(s_{i+1}x_{i+1}]$. By Lemma~\ref{lemma any two circles have at most one common point in Dalphai1}, this is the unique common point of $\delta_i'$ and $\beta_{i+1}$ lying in $D_{\alpha_{i+1}}$. Let us denote it by $h_{i+1}$; see Figure~\ref{figure degenerate case step 1 real}.

If $h_{i+1}=x_{i+1}$, then we repeat the preceding argument for the case $s_{i+1}=q_i$ (see Figure~\ref{figure si1 = qi}) with $\delta_i'$ in place of $\beta_{i+1}$. Thus, we assume that $h_{i+1}$ lies on the open arc $\beta_{i+1}(s_{i+1}x_{i+1})$; see Figure~\ref{figure degenerate case step 1 real}. If $h_{i+1}$ is a light point, then there is nothing to prove. So we assume that there are at least two circles from $\mathcal F\setminus\{\beta_{i+1},\delta'_i\}$ passing through $h_{i+1}$.

Consider the region bounded by the union of the arcs
\[
    \beta_i[x_ix_{i+1}]\cup \beta_{i+1}[h_{i+1}x_{i+1}]\cup {\delta_i'}[q_ih_{i+1}]\cup \alpha_{i}[x_iq_i],
\]
see the blue region in Figure~\ref{figure degenerate case step 1 real}. Lemma~\ref{lemma any two circles have at most one common point in Dalphai1} implies that any circle from $\mathcal F\setminus \{\delta_i',\beta_{i+1}\}$ passing through $h_{i+1}$ does not intersect the arcs $\delta_i'[q_ih_{i+1})$ and $\beta_{i+1}(h_{i+1}x_{i+1}]$. Recall that the arc $\beta_i(x_ix_{i+1})$ is almost-outer and so intersection-free, while the arc $\alpha_i(x_iq_i)$ is intersection-free by definition. Hence, a circle from $\mathcal F\setminus \{\delta_i',\beta_{i+1}\}$ entering the interior of that region at $h_{i+1}$ meets its boundary at $x_i$. In other words, any such circle passes through $h_{i+1}$ and $x_i$, which lie in $D_{\alpha_{i+1}}$. However, by the same lemma, there is at most one such circle.

It follows that one of the circles from $\mathcal F\setminus \{\delta_i',\beta_{i+1}\}$ enters, at $h_{i+1}$, the interior of the compact region bounded by the union of the arcs
\[ 
    \delta_i[q_is_{i+1}]\cup \beta_{i+1}[s_{i+1}h_{i+1}]\cup \delta'_i[q_ih_{i+1}], 
\]
which lies in $D_{\alpha_{i+1}}$; see the green region in Figure~\ref{figure degenerate case step 1 real}. Lemma~\ref{lemma any two circles have at most one common point in Dalphai1} implies that this is an $\mathcal F\setminus\{\alpha_{i+1}\}$-MR region. Thus, Lemma~\ref{Motzkin-Rabin lemma} gives a light point.

\subsection{Degenerate case: Step 2}

\begin{figure}[ht]
    \centering
    \begin{tikzpicture}[scale=1.75]
        \coordinate (oalphai1) at (0,0);
        \fill (oalphai) circle[radius=0.75pt] node[above left] {$o_{\alpha_{i}}$};
        \draw[name path = alphai1] ($(oalphai1)+(1,0)$) arc[start angle =0, end angle=360, radius=1] node[pos=0.25,fill=white] {$\alpha_{i+1}$};

        \coordinate (xi) at (-10:1);
        \fill (xi) circle[radius=0.75pt] node[above left] {$x_i$};
        \draw[name path =alphai] (xi) arc[ start angle = 115, end angle=115+360, radius = 1] node [ pos=0.85, fill=white, inner sep=1.5pt] {$\alpha_i$};

        \coordinate (oalphai) at ($(xi)+(-180+115:1)$);
        \fill (oalphai1) circle[radius=0.75pt] node[above right] {$o_{\alpha_{i+1}}$};
        
        \draw[name path = betai, dashed] (xi) arc[start angle =15, end angle =15+360, radius = 1] node [black, pos=0.2, fill = white, inner sep = 1.5pt] {$\beta_i$};
        \coordinate (obetai) at ($(xi)+(-165:1)$);
        \fill (obetai) circle[radius=0.75pt] node[below] {$o_{\beta_i}$};

        \coordinate (qi) at ($(oalphai)+(150:1)$);

        \fill [black] (qi) circle [radius=0.75pt] node[above] {$q_i$};
        
        \coordinate (odeltai) at ($(qi)+(-83:1)$);
        \fill (odeltai) circle[radius=0.75pt] node[right] {$o_{\delta_i}$};
        \draw[name path=deltai, dashed] (qi) arc[start angle=180-83, end angle = 360+180-83, radius = 1] node [pos=0.72, fill = white, inner sep=1.5pt] {$\delta_i$};

        \path[name intersections={of=alphai1 and alphai,by={xi,yi} } ];
        \path[name intersections={of=alphai1 and deltai, by={qi1,pi1} } ];
        \path[name intersections={of=deltai and alphai,by={qii,pi} } ];
    
        \fill (qi1) circle[radius=0.75pt] node[below left] {$q_{i+1}$};
        \fill (pi1) circle[radius=0.75pt] node[above right] {$p_{i+1}$};

        \path [name path =betai1] (obetai) circle[radius =1];
        \path[name intersections={of=alphai1 and betai, by ={xi1,xii}}];
        \fill (xi1) circle[radius=0.75pt] node[left] {$\ell_{i+1}=x_{i+1}$};

        \coordinate (xim1) at ($(oalphai)+(-70:1)$);
        \fill (xim1) circle[radius=0.75pt] node[below right] {$x_{i-1}$};

        \coordinate (ri1) at (-120:1);
        \fill (ri1) circle [radius=0.75pt] node[below left] {$r_{i+1}$};

        \draw[mypurple, line width=1pt]
    let
        \p1 = ($(xi)-(oalphai)$),
        \n1 = {atan2(\y1,\x1)},
        \p2 = ($(pi)-(oalphai)$),
        \n2 = {atan2(\y2,\x2)},
    in
    (xi)
        arc[start angle=\n1, end angle=\n2+360, radius=1]
       ;

        \fill (yi) circle[radius=0.75pt] node[below left] {$y_i$};
        \fill (pi) circle[radius=0.75pt] node[below right] {$p_i$};

        \draw[myblue, -{Latex}] (oalphai1) --(qi1);
        \draw[mygreen, -{Latex}] (oalphai1) -- (ri1);
        \draw[myorange, -{Latex}] (oalphai1) -- (xi1);

        \coordinate (qi11) at ($(oalphai)+(qi1)-(oalphai1)$);

        \coordinate (ri11) at ($(oalphai)+(ri1)-(oalphai1)$);

        \coordinate (ri) at ($(oalphai)+(xi1)-(oalphai1)$);

        \fill (qi11) circle[radius=0.75pt] node[below] {$q_{i+1}'$};

        \fill (ri11) circle[radius=0.75pt] node[below] {$r_{i+1}'$};

        \fill (ri) circle[radius=0.75pt] node[left] {$r_{i}$};

        \draw[myblue, -{Latex}] (oalphai) --(qi11);
        \draw[mygreen, -{Latex}] (oalphai) --(ri11);
        \draw[myorange, -{Latex}] (oalphai) --(ri);
        \draw[myorange, -{Latex}] (xi) --(obetai);
        \draw[myblue,-{Latex}] (pi1) -- (odeltai);
    \end{tikzpicture}
    \caption{Arrangement of points on $\alpha_i$ and $\alpha_{i+1}$.}
    \label{figure rip1 lies on the arc xip1qip1}
\end{figure}
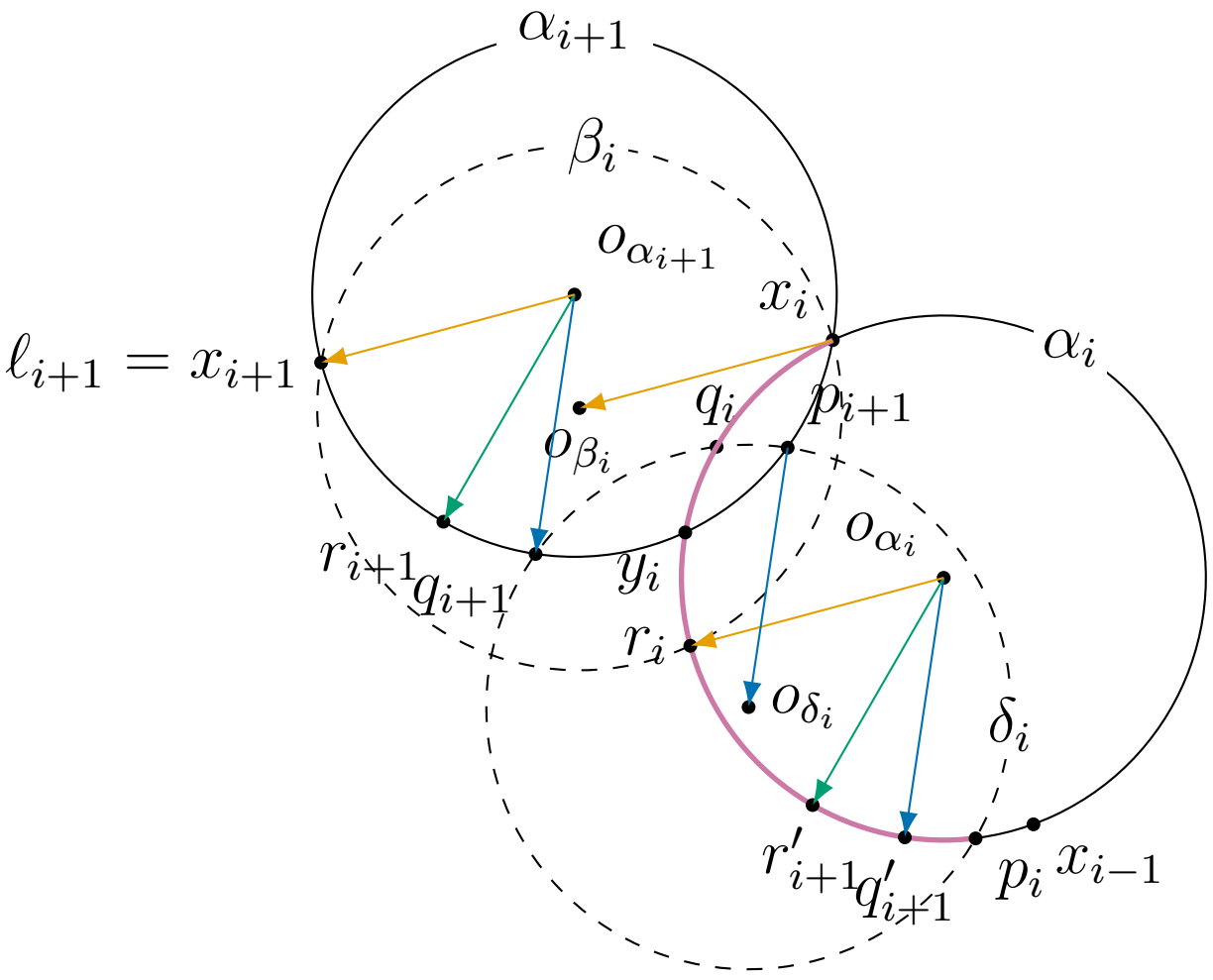

By~\eqref{equation yi ri ui distinct and occur counterclockwise on alphai} and the paragraph after it, we have $r_{i+1}\in \alpha_{i+1}(x_{i+1}x_{i})$. From the preceding subsection, we conclude that we can assume that $r_{i+1}\in \alpha_{i+1}(x_{i+1}q_{i+1})$. The goal of this step is to show that $\ell_i\in\alpha_i[x_ip_i)$; see the purple arc in Figure~\ref{figure rip1 lies on the arc xip1qip1}.

Let $q_{i+1}'$ be the point on the circle $\alpha_i$ such that
\begin{equation}
\label{equation vectors qi1}
            \overrightarrow{o_{\alpha_i} q_{i+1}'}=\overrightarrow{o_{\alpha_{i+1}}q_{i+1}};
\end{equation}
see the blue vectors in Figure~\ref{figure rip1 lies on the arc xip1qip1}. By Observation~\ref{observation vector equalities} applied to $\{\delta_i,\alpha_{i+1}\}$, we have \(\overrightarrow{p_{i+1}o_{\delta_i}}=\overrightarrow{o_{\alpha_{i+1}}q_{i+1}}\). Therefore, $\overrightarrow{p_{i+1}o_{\delta_i}}=\overrightarrow{o_{\alpha_i}q_{i+1}'}$, and hence the points $q_{i+1}'$ and $p_{i+1}$ are centrally symmetric about the midpoint of the  line segment $[o_{\delta_i},o_{\alpha_i}]$. Since $p_{i+1}\in \delta_i[p_iq_i]=\delta_i\cap D_{\alpha_i}$, we have $q_{i+1}' \in \alpha_i[q_ip_i]=\alpha_i\cap D_{\delta_i}\subseteq \alpha_i[x_ix_{i-1}]$.

By Observation~\ref{observation vector equalities} applied successively to $\{\beta_i, \alpha_{i+1}\}$ and $\{\beta_i, \alpha_i\}$, we have \( \overrightarrow{x_io_{\beta_{i}}} =\overrightarrow{o_{\alpha_{i+1}}x_{i+1}} = \overrightarrow{o_{\alpha_i}r_i}\); see the orange vectors in Figure~\ref{figure rip1 lies on the arc xip1qip1}. Combining this with~\eqref{equation vectors qi1}, we conclude that the arc $\alpha_i(r_iq_{i+1}')$ is a translate of the arc $\alpha_{i+1}(x_{i+1}q_{i+1})$, which is a subarc of $\alpha_{i+1}[x_{i+1}x_i]=\alpha_{i+1}\cap D_{\beta_i}$. By Observation~\ref{observation short arc in the disk}, the latter arc is short. Thus, the arc $\alpha_i[r_iq_{i+1}']$ is also short.

Let $r_{i+1}'$ be the point on $\alpha_i$ such that \(\overrightarrow{o_{\alpha_i} r_{i+1}'} = \overrightarrow{o_{\alpha_{i+1}}r_{i+1}}\). By the assumption from the beginning of this subsection, $r_{i+1}\in \alpha_{i+1}(x_{i+1}q_{i+1})$, and so $r_{i+1}'\in \alpha_i(r_iq_{i+1}')$.

We claim that
\begin{equation}
\label{equation order on alphai}
    q_i, y_i\ne r_i\ne r_{i+1}'\ne q_{i+1}',p_i \text{ occur counterclockwise on }\alpha_i(x_ix_{i-1}].
\end{equation}
Indeed, by the definition of $q_i$, it lies on $\alpha_i(x_iy_i]$. By~\eqref{equation yi ri ui distinct and occur counterclockwise on alphai}, the points $y_i\ne r_i$ occur counterclockwise on $\alpha_{i}(x_ix_{i-1}]$. As shown above, $\alpha_i[r_iq_{i+1}']$ is a short arc. By Observation~\ref{observation short arc in the disk}, the arc $\alpha_i[x_ir_i]=D_{\beta_i}\cap\alpha_i$ is also short, and thus these two arcs do not cover $\alpha_i$. In particular, this means that the point $x_i$ does not lie on the arc $\alpha_i[r_iq_{i+1}']$. Since the points $r_i$ and $q_{i+1}'\in \alpha_i[q_ip_i]$ lie on the arc $\alpha_i[x_ix_{i-1}]$, we conclude that $r_i\ne q_{i+1}'$ occur counterclockwise on $\alpha_i(x_ix_{i-1}]$. As shown above, we have  $r_{i+1}'\in \alpha_i(r_iq_{i+1}')$ and $q_{i+1}'\in \alpha_i[q_ip_i]\subseteq\alpha_i(x_ix_{i-1}]$. Therefore, we obtain~\eqref{equation order on alphai}.

By~\eqref{equation order on alphai}, the arc $\alpha_i[r_ir_{i+1}']$ is a subarc of $\alpha_i[x_ix_{i-1}]$. It is also a translate of $\alpha_{i+1}[x_{i+1}r_{i+1}]$, which is a subarc of $\alpha_{i+1}[x_{i+1}x_i]$. Hence, by the definition of $\measuredangle_i$, we have $\measuredangle_i(r_i,r_{i+1}')=\measuredangle_{i+1}(x_{i+1},r_{i+1})$. Combining this equality with the second inequality of~\eqref{equation corollary of 2pi-lemma} and recalling that $\ell_{i+1}=x_{i+1}$, we get
\begin{align*}
0<\measuredangle_{i+1}(\ell_{i+1},r_{i+1})+\measuredangle_i(\ell_i,r_i)=& \measuredangle_{i+1}(x_{i+1},r_{i+1})+\measuredangle_i(\ell_i,r_i)\\
=& \measuredangle_i (r_i,r_{i+1}')+\measuredangle_i(\ell_i, r_i)=\measuredangle_i (\ell_i, r_{i+1}').
\end{align*}
The strict positivity above shows that $\ell_i\ne r_{i+1}'$ occur counterclockwise on $\alpha_i[x_ix_{i-1}]$. By~\eqref{equation order on alphai}, we have $\ell_i\in \alpha_i[x_ip_i)$.

\subsection{Degenerate case: Step 3} In this subsection, we suppose $\ell_i=x_i$. This means that $\beta_{i-1}$ passes through $x_i$ and $x_{i-1}$. By~\eqref{equation sigma passes through xi and xi1}, we have $\beta_{i-1}=\gamma_i$; see Figure~\ref{figure elli=xi arrangement}. By definition (see Section~\ref{subsection introduction}), $t_{i+1}$ is the intersection point of $\alpha_{i+1}$ and $\gamma_i$ distinct from $x_i$.

By Observation~\ref{observation vector equalities} applied successively to $\{\gamma_i,\alpha_{i+1}\}$ and $\{\gamma_i, \alpha_i\}$, we have \( \overrightarrow{x_i o_{\gamma_i}} = \overrightarrow{o_{\alpha_{i+1}}t_{i+1}} = \overrightarrow{o_{\alpha_i}x_{i-1}}\); see the three purple vectors in Figure~\ref{figure elli=xi arrangement}. Combining this with~\eqref{equation vectors qi1} (see the blue vectors in the same figure), we conclude that the arc $\alpha_{i+1}[q_{i+1}t_{i+1}]$ is a translate of $\alpha_i[q_{i+1}'x_{i-1}]$. By~\eqref{equation order on alphai}, the arc $\alpha_i[q_{i+1}'x_{i-1}]$ is a subarc of $\alpha_i[x_ix_{i-1}]=\alpha_i\cap D_{\gamma_i}$, which is a short arc by Observation~\ref{observation short arc in the disk}. Hence, the arc $\alpha_{i+1}[q_{i+1}t_{i+1}]$ is also short. Since the arc $\alpha_{i+1}[x_{i+1}x_i]=\alpha_{i+1}\cap D_{\beta_i}$ is short by the same observation and the points $q_{i+1}$ and $t_{i+1}$ lie on it, we conclude that $q_{i+1}$, $t_{i+1}$ occur counterclockwise on $\alpha_{i+1}[x_{i+1}x_i]$.

By~\eqref{equation elli1 ti1 yi distinct and occur counterclockwise on alphai1}, the points $t_{i+1}\ne y_{i}$ occur counterclockwise on $\alpha_{i+1}(x_{i+1}x_i)$; see Figure~\ref{figure elli=xi arrangement}. According to the position of $p_{i+1}$ on $\alpha_{i+1}$ (see Section~\ref{subsection degenerate}), it lies on $\alpha_{i+1}[y_ix_i)$. Combining these orders, we conclude that $q_{i+1}, t_{i+1}\ne y_i, p_{i+1}\ne x_i$ occur counterclockwise on $\alpha_{i+1}$.

\begin{figure}[ht]
    \centering
    \begin{subfigure}{0.46\linewidth}
       \begin{tikzpicture}[scale=1.75]
        \coordinate (oalphai1) at (0,0);
        
        \coordinate (alphai1start) at ($(oalphai1)+(1,0)$);
        
        \draw[line width=0.75pt] (1,0) arc[start angle =0, end angle=360, radius=1] node[pos=0.25,fill=white, inner sep=1.5pt] {$\alpha_{i+1}$};

    \coordinate (xi) at (-10:1);
    
    \draw[line width=0.75pt] (xi) arc[ start angle = 115, end angle=115+360, radius = 1] node [ pos=0.85, fill=white, inner sep=1.5pt] {$\alpha_i$};

    \coordinate (oalphai) at ($(xi)+(-180+115:1)$);
    
    \coordinate (qi) at ($(oalphai)+(150:1)$);
    
    \coordinate (odeltai) at ($(qi)+(-95:1)$);

    \draw[dashed] (qi) arc[start angle=180-95, end angle = 360+180-95, radius = 1] node [pos=0.32, fill = white, inner sep=1.5pt] {${\delta_i}$};

    \path[overlay, name path=circleAi1] (oalphai1) circle[radius=1];
    
    \path[overlay, name path=circleAi] (oalphai) circle[radius=1];
    
    \path[overlay, name path=circleD] (odeltai) circle[radius=1];
    
    \path[overlay, name intersections={of=circleAi1 and circleAi,by={xi,yi} } ];
    
    \path[overlay, name intersections={of=circleAi1 and circleD, by={qi1,pi1} } ];
    
    \path[overlay, name intersections={of=circleD and circleAi,by={qii,pi} } ];

    \fill (pi) circle[radius=0.75pt] node[below right] {$p_i$};
    \fill (qi1) circle[radius=0.75pt] node[below left] {$q_{i+1}$};
    \fill (pi1) circle[radius=0.75pt] node[right, inner sep=2pt] {$p_{i+1}$};
    \fill (yi) circle[radius=0.75pt] node[below right] {$y_i$};

    \coordinate (obetai) at ($(xi)+(-165:1)$);

    \path[overlay, name path =circleBi] (obetai) circle[radius =1];
    
    \path[overlay, name intersections={of=circleAi1 and circleBi, by ={xi1,xii}}];
    
    \fill (xi1) circle[radius=0.75pt] node[left] {$x_{i+1}$};

    \coordinate (xim1) at ($(oalphai)+(-80:1)$);
    
    \fill (xim1) circle[radius=0.75pt] 
    node[below right] {$x_{i-1}$};

    \draw[black!50, dashed] (xi) arc[start angle =15, end angle =15+360, radius = 1] 
    node [black, pos=0.2, fill = white, inner sep = 1.5pt] {$\beta_i$};

    \fill (xi) circle[radius=0.75pt] node[above left] {$x_i$};

    \fill (oalphai1) circle[radius=0.75pt] node[above right] {$o_{\alpha_{i+1}}$};

    \fill (oalphai) circle[radius=0.75pt] node[above] {$o_{\alpha_{i}}$};
    
    \draw[myblue, -{Latex}] (oalphai1) --(qi1);

    \coordinate (qi11) at ($(oalphai)+(qi1)-(oalphai1)$);

    \coordinate (ri11) at ($(oalphai)+(ri1)-(oalphai1)$);

    \coordinate (ri) at ($(oalphai)+(xi1)-(oalphai1)$);
    
    \fill (qi11) circle[radius=0.75pt] node[below] {$q_{i+1}'$};
    
    \draw[myblue, -{Latex}] (oalphai) --(qi11);

    \coordinate (ogammai) at ($(xim1)+(xi)-(oalphai)$);

\draw[dashed]
    let
        \p1 = ($(xi)-(ogammai)$), \n1 = {atan2(\y1,\x1)}
    in (xi) 
    arc[start angle=\n1, end angle={\n1+360}, radius=1] 
    node [pos=0.77, fill=white, inner sep = 1.5pt] {$\gamma_i$};
    
   \path[overlay, name path=circleG] (ogammai) circle[radius=1];

    \path[overlay, name intersections={of=circleG and circleD, by={ui1, tii}}];

    \path[overlay, name intersections={of=circleG and circleAi1, by={ti1, xiii}}];

    \fill (ti1) circle[radius=0.75pt] node[below left] {$t_{i+1}$};

    \draw[mypurple, -{Latex}] (oalphai1) --(ti1);

    \draw[mypurple, -{Latex}] (oalphai)--(xim1);

    \fill (ogammai) circle[radius=0.75pt] node[below] {$o_{\gamma_i}$};

    \draw[mypurple, -{Latex}] (xi)--(ogammai);
    \end{tikzpicture}
    \caption{Arrangement of points on $\alpha_i$ and $\alpha_{i+1}$.}
    \label{figure elli=xi arrangement}
    \end{subfigure}
    \hfill
    \begin{subfigure}{0.53\linewidth}
    \begin{tikzpicture}[scale=1.75]
        \coordinate (oalphai1) at (0,0);
        \coordinate (alphai1start) at ($(oalphai1)+(1,0)$);
        \draw[dashed, line width=0.75pt] (1,0) arc[start angle =0, end angle=360, radius=1] node[pos=0.25,fill=white, inner sep=1.5pt] {$\alpha_{i+1}$};

    \coordinate (xi) at (-10:1);

    \coordinate (oalphai) at ($(xi)+(-180+115:1)$);
    \coordinate (qi) at ($(oalphai)+(150:1)$);
    \coordinate (odeltai) at ($(qi)+(-95:1)$);

    \draw[dashed, line width=0.5pt] (qi) arc[start angle=180-130, end angle = 360+180-130, radius=1] node [pos=0.82, fill = white, inner sep=1.5pt] {$\delta'_i$};

    \path[overlay, name path=circleAi1] (oalphai1) circle[radius=1];
    \path[overlay, name path=circleAi] (oalphai) circle[radius=1];
    \path[overlay, name path=circleD] (odeltai) circle[radius=1];
    \path[overlay, name intersections={of=circleAi1 and circleAi,by={xi,yi} } ];
    \path[overlay, name intersections={of=circleAi1 and circleD, by={qi1,pi1} } ];
    \path[overlay, name intersections={of=circleD and circleAi,by={qii,pi} } ];

    \coordinate (obetai) at ($(xi)+(-165:1)$);

    \path[overlay, name path =circleBi] (obetai) circle[radius =1];
    \path[overlay, name intersections={of=circleAi1 and circleBi, by ={xi1,xii}}];

    \coordinate (xim1) at ($(oalphai)+(-80:1)$);

    \draw[black!50, dashed] (xi) arc[start angle =15, end angle =15+360, radius = 1] node [black, pos=0.2, fill = white, inner sep = 1.5pt] {$\beta_i$};
    
    \fill (xi) circle[radius=0.75pt] node[above left] {$x_i$};
    \fill (qi) circle[radius=0.75pt] node[right, inner sep=2pt] {$q_i$};
    \fill (qi1) circle[radius=0.75pt] node[below left] {$q_{i+1}$};
    \fill (pi1) circle[radius=0.75pt] node[right] {$p_{i+1}$};
    
    \coordinate (qi11) at ($(oalphai)+(qi1)-(oalphai1)$);
    \coordinate (ri11) at ($(oalphai)+(ri1)-(oalphai1)$);
    \coordinate (ri) at ($(oalphai)+(xi1)-(oalphai1)$);
    \coordinate (ogammai) at ($(xim1)+(xi)-(oalphai)$);

   \path[overlay, name path=circleG] (ogammai) circle[radius=1];

    \path[overlay, name intersections={of=circleG and circleD, by={ui1, tii}}];

    \fill (ui1) circle[radius=0.75pt] node[left] {$u_{i+1}$};
    \fill[mygreen!50, opacity=0.5]
    let
        \p1 = ($(xi)-(ogammai)$),
        \n1 = {atan2(\y1,\x1)},
        \p2 = ($(ui1)-(ogammai)$),
        \n2 = {atan2(\y2,\x2)},
        \p3 = ($(ui1)-(odeltai)$),
        \n3 = {atan2(\y3,\x3)},
        \p4 = ($(qi)-(odeltai)$),
        \n4 = {atan2(\y4,\x4)},
        \p5 = ($(qi)-(oalphai)$),
        \n5 = {atan2(\y5,\x5)},
        \p6 = ($(xi)-(oalphai)$),
        \n6 = {atan2(\y6,\x6)}
    in
    (xi)
        arc[start angle=\n1, end angle=\n2, radius=1]
        arc[start angle=\n3, end angle=\n4, radius=1]
        arc[start angle=\n5, end angle=\n6, radius=1]
        -- cycle;

    \draw    let
        \p1 = ($(qi)-(odeltai)$),
        \n1 = {atan2(\y1,\x1)},
        \p2 = ($(ui1)-(odeltai)$),
        \n2 = {atan2(\y2,\x2)},
    in (qi) arc[start angle=\n1, end angle=\n2, radius=1];

        \draw[dashed, black!50]     let
        \p1 = ($(qi)-(odeltai)$),
        \n1 = {atan2(\y1,\x1)},
        \p2 = ($(ui1)-(odeltai)$),
        \n2 = {atan2(\y2,\x2)},
    in (qi) arc[start angle=\n1, end angle=\n2-360, radius=1] node[black, pos=0.15, fill=white] {$\delta_i$};

    \draw    let
        \p1 = ($(xi)-(oalphai)$),
        \n1 = {atan2(\y1,\x1)},
        \p2 = ($(qi)-(oalphai)$),
        \n2 = {atan2(\y2,\x2)},
    in (xi) arc[start angle=\n1, end angle=\n2, radius=1];

        \draw[dashed]     let
        \p1 = ($(xi)-(oalphai)$),
        \n1 = {atan2(\y1,\x1)},
        \p2 = ($(qi)-(oalphai)$),
        \n2 = {atan2(\y2,\x2)},
    in (xi) arc[start angle=\n1, end angle=\n2-360, radius=1] node[black, pos=0.25, fill=white] {$\alpha_i$};

    \draw    let
        \p1 = ($(xi)-(ogammai)$),
        \n1 = {atan2(\y1,\x1)},
        \p2 = ($(ui1)-(ogammai)$),
        \n2 = {atan2(\y2,\x2)},
    in (xi) arc[start angle=\n1, end angle=\n2, radius=1];

        \draw[dashed, black!50]     let
        \p1 = ($(xi)-(ogammai)$),
        \n1 = {atan2(\y1,\x1)},
        \p2 = ($(ui1)-(ogammai)$),
        \n2 = {atan2(\y2,\x2)},
    in (xi) arc[start angle=\n1, end angle=\n2-360, radius=1] node[black, pos=0.25, fill=white] {$\gamma_i$};

\fill (ti1) circle [radius=0.75pt] node[below left] {$t_{i+1}$};

\fill (yi) circle [radius=0.75pt] node[below right] {$y_i$};

    \end{tikzpicture}
    \caption{The green region is an MR region.}
    \label{figure elli=xi shaded region}
    \end{subfigure}
\caption{} \label{figure elli=xi} 
\end{figure}

This order implies that each pair among the circles $\alpha_i,\delta_i,$ and $\gamma_i$ intersects in $D_{\alpha_{i+1}}$; see Figure~\ref{figure elli=xi arrangement}. Lemma~\ref{lemma any two circles have at most one common point in Dalphai1} shows that each such intersection is unique. For example, $x_i$ is the only common point of $\alpha_i$ and $\gamma_i$ lying in $D_{\alpha_{i+1}}$, while $q_i$ is the only common point of $\alpha_i$ and $\delta_i$ lying in $D_{\alpha_{i+1}}$. Let us denote by $u_{i+1}$ the unique common point of $\gamma_i$ and $\delta_i$ lying in $D_{\alpha_{i+1}}$; see Figure~\ref{figure elli=xi shaded region}. By the properties of $\gamma_i$ at $x_i$ (see Section~\ref{subsection introduction}), the circle $\gamma_i$ points into $\alpha_i$ at $x_i$ clockwise. Since $x_i$ is the only common point of $\gamma_i$ and $\alpha_i$ in $D_{\alpha_{i+1}}$, the points $q_i\ne u_{i+1}$ occur counterclockwise on $\delta_i[p_{i+1}q_{i+1}]=\delta_i\cap D_{\alpha_{i+1}}$.

Consider the compact region bounded by the arcs
\[
    \gamma_i[x_iu_{i+1}]\cup {\delta_i}[q_iu_{i+1}]\cup \alpha_i[x_iq_i],
\]
which lies in $D_{\alpha_{i+1}}$ and outside $\inter D_{\delta_i}$ and $\inter D_{\alpha_i}$; see the green region in Figure~\ref{figure elli=xi shaded region}.  Lemma~\ref{lemma any two circles have at most one common point in Dalphai1} implies that this is an $\mathcal F\setminus\{\alpha_{i+1}\}$-MR region formed by the tuple $(\delta_i,\alpha_i,\gamma_i,\delta_i')$. Indeed, by the properties of $\delta_i'$ at $q_i$ (see Section~\ref{subsection degenerate}), it enters the interior of this region at $q_i$. Thus, Lemma~\ref{Motzkin-Rabin lemma} gives a light point.

\subsection{Degenerate case: Final step}

By the preceding subsection, since the arc $\alpha_i(x_iq_i)$ is intersection-free, we assume that $\ell_i\in\alpha_i[q_ip_i)$.

\subsubsection{Subcase $\ell_i=q_i$} 
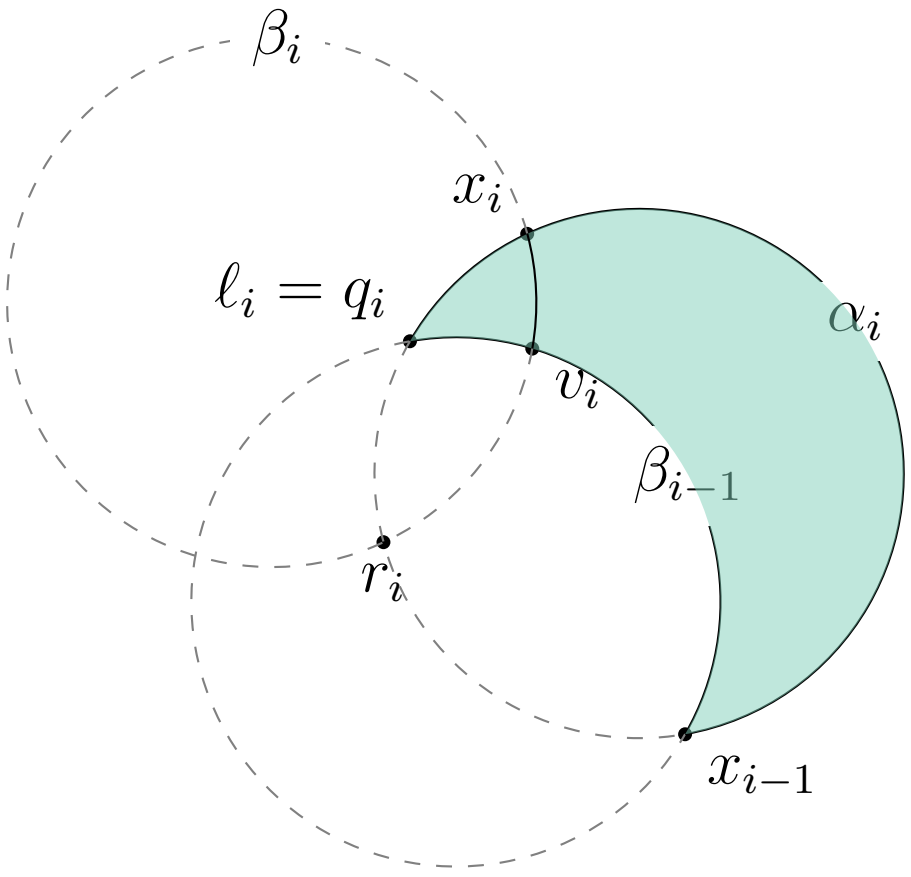
\begin{figure}[ht]
    \centering
    \begin{tikzpicture}[scale=1.75]
        \coordinate (oalphai1) at (0,0);
        \coordinate (alphai1start) at ($(oalphai1)+(1,0)$);


    \coordinate (xi) at (-10:1);

    \coordinate (oalphai) at ($(xi)+(-180+115:1)$);
    \coordinate (qi) at ($(oalphai)+(150:1)$);
    \coordinate (odeltai) at ($(qi)+(-95:1)$);

    \path[name path=circleAi1] (oalphai1) circle[radius=1];
    \path[name path=circleAi] (oalphai) circle[radius=1];
    \path[name path=circleD] (odeltai) circle[radius=1];
    \path[name intersections={of=circleAi1 and circleAi,by={xi,yi} } ];
    \path[name intersections={of=circleAi1 and circleD, by={qi1,pi1} } ];
    \path[name intersections={of=circleD and circleAi,by={qii,pi} } ];

    \coordinate (obetai) at ($(xi)+(-165:1)$);

    \path [name path =circleBi] (obetai) circle[radius =1];
    \path[name intersections={of=circleAi1 and circleBi, by ={xi1,xii}}];

    \coordinate (xim1) at ($(oalphai)+(-80:1)$);
    \fill (xim1) circle[radius=0.75pt] node[below right] {$x_{i-1}$};

    \fill (xi) circle[radius=0.75pt] node[above left] {$x_i$};

    \fill (qi) circle[radius=0.75pt] node[above left] {$\ell_i=q_i$};

    \coordinate (qi11) at ($(oalphai)+(qi1)-(oalphai1)$);

    \coordinate (ri11) at ($(oalphai)+(ri1)-(oalphai1)$);

    \coordinate (ri) at ($(oalphai)+(xi1)-(oalphai1)$);

    \fill (ri) circle[radius=0.75pt] node [below] {$r_i$};

    \coordinate (ogammai) at ($(xim1)+(qi)-(oalphai)$);

    \path [name path={circleBim1}] (ogammai) circle[radius=1];

    \path [name intersections={of=circleBi and circleBim1, by={vii, vi}}];

    \fill (vi) circle[radius=0.75pt] node [below right] {$v_i$};

        \draw     let
        \p1 = ($(qi)-(ogammai)$),
        \n1 = {atan2(\y1,\x1)},
        \p2 = ($(xim1)-(ogammai)$),
        \n2 = {atan2(\y2,\x2)},
    in (qi) arc[start angle=\n1, end angle=\n2, radius=1]  node[black, pos=0.55, fill=white] {$\beta_{i-1}$};
    
        \draw[dashed, black!50]     let
        \p1 = ($(qi)-(ogammai)$),
        \n1 = {atan2(\y1,\x1)},
        \p2 = ($(xim1)-(ogammai)$),
        \n2 = {atan2(\y2,\x2)},
    in (qi) arc[start angle=\n1, end angle=\n2+360, radius=1];

        \draw     let
        \p1 = ($(qi)-(oalphai)$),
        \n1 = {atan2(\y1,\x1)},
        \p2 = ($(xim1)-(oalphai)$),
        \n2 = {atan2(\y2,\x2)},
    in (qi) arc[start angle=\n1, end angle=\n2, radius=1]  node[black, pos=0.5, fill=white] {$\alpha_i$};
    
        \draw[dashed, black!50]     let
        \p1 = ($(qi)-(oalphai)$),
        \n1 = {atan2(\y1,\x1)},
        \p2 = ($(xim1)-(oalphai)$),
        \n2 = {atan2(\y2,\x2)},
    in (qi) arc[start angle=\n1, end angle=\n2+360, radius=1];

    \fill[mygreen!50, opacity=0.5]
    let
        \p1 = ($(xim1)-(oalphai)$),
        \n1 = {atan2(\y1,\x1)},
        \p2 = ($(qi)-(oalphai)$),
        \n2 = {atan2(\y2,\x2)},
        \p3 = ($(qi)-(ogammai)$),
        \n3 = {atan2(\y3,\x3)},
        \p4 = ($(xim1)-(ogammai)$),
        \n4 = {atan2(\y4,\x4)}
    in
    (xim1)
        arc[start angle=\n1, end angle=\n2, radius=1]
        arc[start angle=\n3, end angle=\n4, radius=1]
        -- cycle;
                    \draw     let
        \p1 = ($(vi)-(obetai)$),
        \n1 = {atan2(\y1,\x1)},
        \p2 = ($(xi)-(obetai)$),
        \n2 = {atan2(\y2,\x2)},
    in (vi) arc[start angle=\n1, end angle=\n2, radius=1];
    
        \draw[dashed, black!50]     let
        \p1 = ($(vi)-(obetai)$),
        \n1 = {atan2(\y1,\x1)},
        \p2 = ($(xi)-(obetai)$),
        \n2 = {atan2(\y2,\x2)},
    in (vi) arc[start angle=\n1, end angle=\n2-360, radius=1]
      node[black, pos=0.78, fill=white] {$\beta_{i}$};
    \end{tikzpicture} 
\caption{The point $v_i$ is light.} 
\label{figure li=qi} 
\end{figure}

Consider the compact region bounded by the union of the arcs \(\alpha_i[x_{i-1}q_i]\cup \beta_{i-1}[x_{i-1}q_i]\), which lies in $D_{\alpha_i}$ and outside $\inter D_{\beta_{i-1}}$; see the green region in Figure~\ref{figure li=qi}. Let us show that any circle $\sigma\in\mathcal F$ entering the interior of this region passes through $x_i$. Suppose that $\sigma$ does not pass through $x_i$. Since the arcs $\alpha_i(x_{i-1}x_i)$ and $\alpha_i(x_iq_i)$ are intersection-free, the arc $\alpha_i(x_{i-1}q_i)$ is disjoint from the arc $\alpha_i\cap \inter D_{\sigma}$. Therefore, $\alpha_i\cap \inter D_\sigma\subset \alpha_i \cap \inter D_{\beta_{i-1}}$. By Observation~\ref{observation digon inside of a disk} applied to $\{\alpha_i, \sigma, \beta_{i-1}\}$, the arc $\sigma\cap D_{\alpha_i}$ lies in $D_{\beta_{i-1}}$, and hence the circle $\sigma$ is disjoint from the interior of the region, a contradiction. Therefore, $\sigma$ passes through $x_i$.

By~\eqref{equation order on alphai}, the points $q_i\ne r_i$ occur counterclockwise on $\alpha_i(x_ix_{i-1})$. Hence, the open arcs $\beta_i(r_ix_i)=\beta_i \cap \inter D_{\alpha_i}$ and $\beta_{i-1}(x_{i-1}q_i)=\beta_{i-1} \cap \inter D_{\alpha_i}$ share a unique point, denoted by $v_i$; see Figure~\ref{figure li=qi}. Every circle through $v_i$ other than $\beta_{i-1}$ enters the interior of this region at $v_i$ and therefore passes through $x_i$ by the preceding argument. Since at most two unit circles pass through both $v_i$ and $x_i$, at most three circles pass through $v_i$; hence, $v_i$ is light

\subsubsection{Subcase $\ell_i\in \alpha_i(q_ip_i)$} \label{subsubsection elli in alphai qipi} Suppose $p_i=x_{i-1}$, that is, the circle $\delta_i$ passes through $x_{i-1}$. Using the notation from Section~\ref{subsection introduction}, we have that $\delta_i, \beta_{i-1}\in \mathcal F_{i-1}\setminus \{\alpha_i\}$. By the sentence after~\eqref{equation elli1 ti1 yi distinct and occur counterclockwise on alphai1}, among the circles from $\mathcal F_{i-1}\setminus \{\alpha_i\}$, only $\beta_{i-1}$ intersects $\alpha_i[x_i\ell_i]$. However, $\delta_i\ne \beta_{i-1}$ intersects this arc at $q_i$, a contradiction. Therefore, $p_i\ne x_{i-1}$.

By the assumptions, $q_i\ne \ell_i\ne p_i\ne x_{i-1}$ occur counterclockwise on $\alpha_i$, so the arcs $\delta_i(p_iq_i)=\delta_i\cap  \inter D_{\alpha_i}$ and $\beta_{i-1}(x_{i-1}\ell_i) = \beta_{i-1} \cap  \inter D_{\alpha_i}$ have a unique common point, denoted by $s_i$; see Figure~\ref{figure region omegai}. Let $\Omega_i$ be the compact region bounded by the union of the arcs
    \[
    \alpha_i[x_{i-1}q_i]\cup \delta_i[s_iq_i]\cup \beta_{i-1}[x_{i-1}s_i],
    \]
which lies in $D_{\alpha_i}$; see the green region in Figure~\ref{figure region omegai}. Let $\mathcal F_i'$ be the subfamily of all circles from $\mathcal F\setminus \{\alpha_i\}$ passing through $x_i$, that is, \(\mathcal F_i'\coloneqq\{\sigma\in \mathcal F: x_i\in \sigma\} \setminus \{\alpha_i\}=\mathcal F_i\setminus \{\alpha_i\}.\)
Note that this family contains at least three circles, including $\alpha_{i+1}$, $\beta_i$, and $\gamma_i$.

\begin{figure}[ht]
\centering
\begin{subfigure}[b]{0.48\textwidth}
    \begin{tikzpicture}[scale=1.75]
    
    \coordinate (oalphai1) at (0,0);
    
    \coordinate (alphai1start) at ($(oalphai1)+(1,0)$);
    
    \draw[dashed, black!80] (1,0) arc[start angle =0, end angle=360, radius=1] node[black, pos=0.25,fill=white,
    inner sep=1.5pt] {$\alpha_{i+1}$};

    \coordinate (xi) at (-10:1);

    \coordinate (oalphai) at ($(xi)+(-180+115:1)$);

    \coordinate (qi) at ($(oalphai)+(150:1)$);

    \coordinate (odeltai) at ($(qi)+(-95:1)$);

    \path[overlay, name path=alphai1] (oalphai1) circle[radius=1];

    \path[overlay, name path=alphai] (oalphai) circle[radius=1];

    \path[overlay, name path=deltai] (odeltai) circle[radius=1];

    \path[overlay, name intersections={of=alphai1 and alphai,by={xi,yi} } ];

    \path[overlay, name intersections={of=alphai1 and deltai, by={qi1,pi1} } ];
 
    \path[overlay, name intersections={of=deltai and alphai,by={qii,pi} } ];

    \fill (pi) circle[radius=0.75pt] node[below right] {$p_i$};

    \coordinate (obetai) at ($(xi)+(-165:1)$);

    \path[overlay, name path =betai] (obetai) circle[radius =1];

    \coordinate (xim1) at ($(oalphai)+(-40:1)$);
    
    \fill (xim1) circle[radius=0.75pt] node[below right] {$x_{i-1}$};

    \draw[black!80, dashed] (xi) arc[start angle =40, end angle =40+360, radius = 1] node [black, pos=0.18, fill = white, inner sep = 1.5pt] {$\gamma_i$};

    \draw[black!80, dashed] (xi) arc[start angle =15, end angle =15+360, radius = 1] node [black, pos=0.2, fill = white, inner sep = 1.5pt] {$\beta_i=\gamma_{i+1}$};

    \fill (qi) circle[radius=0.75pt] node[above left] {$q_i$};

    \coordinate (ogammai) at ($(xim1)+(205:1)$);

    \path[overlay, name path=betaim1] (ogammai) circle [radius=1];
    
    \path[overlay, name intersections={of=betaim1 and deltai, by={si,sii}}];

    \path[overlay, name intersections={of=betaim1 and alphai, by={ellii,elli}}];

    \fill (si) circle[radius=0.75pt] node[below left] {$s_i$};

    \fill (elli) circle[radius=0.75pt] node[below] {$\ell_i$};

\draw [myred, line width=1pt]    let
        \p1 = ($(qi)-(oalphai)$),
        \n1 = {atan2(\y1,\x1)},
        \p2 = ($(xim1)-(oalphai)$),
        \n2 = {atan2(\y2,\x2)},
    in (qi) arc[start angle=\n1, end angle=\n2, radius=1]  node[black, pos=0.55, fill=white] {$\alpha_{i}$};

    \fill (xi) circle[radius=0.75pt] node[left] {$x_i$};
    
        \draw[dashed]     let
        \p1 = ($(qi)-(oalphai)$),
        \n1 = {atan2(\y1,\x1)},
        \p2 = ($(xim1)-(oalphai)$),
        \n2 = {atan2(\y2,\x2)},
    in (qi) arc[start angle=\n1, end angle=\n2+360, radius=1];

\draw[line width=0.75pt]     let
        \p1 = ($(qi)-(odeltai)$),
        \n1 = {atan2(\y1,\x1)},
        \p2 = ($(si)-(odeltai)$),
        \n2 = {atan2(\y2,\x2)},
    in (qi) arc[start angle=\n1, end angle=\n2, radius=1];
    
    \draw[dashed, black!50]     let
        \p1 = ($(qi)-(odeltai)$),
        \n1 = {atan2(\y1,\x1)},
        \p2 = ($(si)-(odeltai)$),
        \n2 = {atan2(\y2,\x2)},
    in (qi) arc[start angle=\n1, end angle=\n2-360, radius=1]   node[black, pos=0.55, fill=white] {$\delta_{i}$};

\draw[line width=0.75pt]     let
        \p1 = ($(xim1)-(ogammai)$),
        \n1 = {atan2(\y1,\x1)},
        \p2 = ($(si)-(ogammai)$),
        \n2 = {atan2(\y2,\x2)},
    in (xim1) arc[start angle=\n1, end angle=\n2, radius=1];
    
    \draw[dashed, black!50]     let
        \p1 = ($(xim1)-(ogammai)$),
        \n1 = {atan2(\y1,\x1)},
        \p2 = ($(si)-(ogammai)$),
        \n2 = {atan2(\y2,\x2)},
    in (xim1) arc[start angle=\n1, end angle=\n2-360, radius=1]   node[black, pos=0.55, fill=white] {$\beta_{i-1}$}; 

    \begin{scope}[local bounding box=region]
    \fill[mygreen!50, opacity=0.5]
    let
        \p1 = ($(xim1)-(ogammai)$),
        \n1 = {atan2(\y1,\x1)},
        \p2 = ($(si)-(ogammai)$),
        \n2 = {atan2(\y2,\x2)},
        \p3 = ($(si)-(odeltai)$),
        \n3 = {atan2(\y3,\x3)},
        \p4 = ($(qi)-(odeltai)$),
        \n4 = {atan2(\y4,\x4)},
        \p5 = ($(qi)-(oalphai)$),
        \n5 = {atan2(\y5,\x5)},
        \p6 = ($(xim1)-(oalphai)$),
        \n6 = {atan2(\y6,\x6)}
    in
    (xim1)
        arc[start angle=\n1, end angle=\n2, radius=1]
        arc[start angle=\n3, end angle=\n4, radius=1]
        arc[start angle=\n5, end angle=\n6, radius=1]
        -- cycle; 
        \end{scope}
        
        \node[black, inner sep=1.5pt] at ($(region.center)+(0.2,0.15)$) {$\Omega_i$};

    \end{tikzpicture}
    \caption{The red arcs are intersection-free.}
    \label{figure region omegai}
\end{subfigure}
\hfill
\begin{subfigure}[b]{0.48\textwidth}
    \begin{tikzpicture}[scale=1.75]

    \coordinate (xi) at (-10:1);

    \coordinate (oalphai) at ($(xi)+(-180+115:1)$);
    \coordinate (qi) at ($(oalphai)+(150:1)$);
    \coordinate (odeltai) at ($(qi)+(-95:1)$);

    \path[overlay, name path=alphai] (oalphai) circle[radius=1];
    \path[overlay, name path=deltai] (odeltai) circle[radius=1];
    \path[overlay, name intersections={of=deltai and alphai,by={qii,pi} } ];

    \coordinate (xim1) at ($(oalphai)+(-40:1)$);
    
    \fill (xim1) circle[radius=0.75pt] node[below right] {$x_{i-1}$};

    \fill (qi) circle[radius=0.75pt] node[above left] {$q_i$};

    \coordinate (obetaim1) at ($(xim1)+(180+25:1)$);

    \path [name path=betaim1]
    (xim1) arc[start angle=25, end angle=385, radius=1];

    \path[overlay, name intersections={of=betaim1 and deltai, by={si,sii}}];

    \path[overlay, name intersections={of=betaim1 and alphai, by={ellii,elli}}];

    \fill (si) circle[radius=0.75pt] node[below left] {$s_i$};

    \coordinate (zi) at ($(odeltai)+(53:1)$);

    \fill (zi) circle[radius=0.75pt] node[black, below left] {$z_i$};

    \coordinate (othetai) at ($(zi)+(-110:1)$);

    \coordinate (othetaii) at ($(zi)+(-90:1)$);

    \path[overlay, name path=thetai] (othetai) circle[radius=1];

    \path[overlay, name path=thetaii] (othetaii) circle[radius=1];

    \path[overlay, name intersections={of= thetai and betaim1, by={h12, h11}}];

    \path[overlay, name intersections ={of=thetaii and betaim1, by={g11, g12}}];

    \draw[dashed]
    let
        \p1 = ($(zi)-(othetai)$),
        \n1 = {atan2(\y1,\x1)},
        \p2 = ($(h12)-(othetai)$),
        \n2 = {atan2(\y2,\x2)},
    in (zi) arc[start angle=\n1, end angle=\n2, radius=1] 
       ;

           \draw[dashed]
    let
        \p1 = ($(zi)-(othetai)$),
        \n1 = {atan2(\y1,\x1)},
        \p2 = ($(h12)-(othetai)$),
        \n2 = {atan2(\y2,\x2)},
    in (zi) arc[start angle=\n1-360, end angle=\n2, radius=1] 
       ;

        \draw[line width=0.75pt]
    let
        \p1 = ($(zi)-(othetaii)$),
        \n1 = {atan2(\y1,\x1)},
        \p2 = ($(g11)-(othetaii)$),
        \n2 = {atan2(\y2,\x2)},
    in (zi) arc[start angle=\n1, end angle=\n2, radius=1] 
       ;

         \draw[dashed]
    let
        \p1 = ($(zi)-(othetaii)$),
        \n1 = {atan2(\y1,\x1)},
        \p2 = ($(g11)-(othetaii)$),
        \n2 = {atan2(\y2,\x2)},
    in (zi) arc[start angle=\n1-360, end angle=\n2, radius=1] 
       ;

\draw [line width=0.75pt]    let
        \p1 = ($(zi)-(odeltai)$),
        \n1 = {atan2(\y1,\x1)},
        \p2 = ($(si)-(odeltai)$),
        \n2 = {atan2(\y2,\x2)},
    in (zi) arc[start angle=\n1, end angle=\n2, radius=1];

        \draw[dashed]     let
        \p1 = ($(zi)-(odeltai)$),
        \n1 = {atan2(\y1,\x1)},
        \p2 = ($(si)-(odeltai)$),
        \n2 = {atan2(\y2,\x2)},
    in (zi) arc[start angle=\n1, end angle=\n2+360, radius=1]   node[black, pos=0.9, fill=white] {$\delta_{i}$};    

\draw [line width=0.75pt]    let
        \p1 = ($(si)-(ogammai)$),
        \n1 = {atan2(\y1,\x1)},
        \p2 = ($(g11)-(ogammai)$),
        \n2 = {atan2(\y2,\x2)},
    in (si) arc[start angle=\n1, end angle=\n2, radius=1];

        \draw[dashed]     let
        \p1 = ($(si)-(ogammai)$),
        \n1 = {atan2(\y1,\x1)},
        \p2 = ($(g11)-(ogammai)$),
        \n2 = {atan2(\y2,\x2)},
    in (si) arc[start angle=\n1, end angle=\n2+360, radius=1]   node[black, pos=0.24, fill=white] {$\beta_{i-1}$};    

    \fill[myblue!50, opacity=0.5]
    let
        \p1 = ($(zi)-(othetaii)$),
        \n1 = {atan2(\y1,\x1)},
        \p2 = ($(g11)-(othetaii)$),
        \n2 = {atan2(\y2,\x2)},
        \p3 = ($(g11)-(obetaim1)$),
        \n3 = {atan2(\y3,\x3)},
        \p4 = ($(si)-(obetaim1)$),
        \n4 = {atan2(\y4,\x4)},
        \p5 = ($(si)-(odeltai)$),
        \n5 = {atan2(\y5,\x5)},
        \p6 = ($(zi)-(odeltai)$),
        \n6 = {atan2(\y6,\x6)}
    in
    (zi)
        arc[start angle=\n1, end angle=\n2, radius=1]
        arc[start angle=\n3, end angle=\n4, radius=1]
        arc[start angle=\n5, end angle=\n6, radius=1]
        -- cycle; 

\draw [myred, line width=1pt]    let
        \p1 = ($(qi)-(oalphai)$),
        \n1 = {atan2(\y1,\x1)},
        \p2 = ($(xim1)-(oalphai)$),
        \n2 = {atan2(\y2,\x2)},
    in (qi) arc[start angle=\n1, end angle=\n2, radius=1]  node[black, pos=0.55, fill=white] {$\alpha_{i}$};

\draw[dashed, line width=0.75pt] 
        let
        \p1 = ($(qi)-(oalphai)$),
        \n1 = {atan2(\y1,\x1)},
        \p2 = ($(xim1)-(oalphai)$),
        \n2 = {atan2(\y2,\x2)},
    in (qi) arc[start angle=\n1, end angle=\n2+360, radius=1] ;

\fill (xi) circle[radius=0.75pt] node[left] {$x_i$};
    
    \end{tikzpicture}
    \caption{The blue region is an MR region}
    \label{figure f''-motzkin-rabin region}
\end{subfigure}
\caption{}
\end{figure}

We claim that any two circles from $\mathcal F'_i$ have $x_i$ as their unique common point in $D_{\alpha_i}$. Indeed, for any $\sigma\in \mathcal F_i'$, the arc $\alpha_i\cap \inter D_{\sigma}$ is disjoint from the outer arc $\alpha_i(x_{i-1}x_i)$. So, any two of these arcs overlap near $x_i$. Hence, by Observation~\ref{observation digon inside of a disk} applied to $\alpha_i$ and any two circles from $\mathcal F_i'$, the point $x_i$ is the only common point of these two circles lying in $D_{\alpha_i}$.

We omit the proof of the following lemma, as it is an almost word-for-word repetition of the proof of Lemma~\ref{lemma any two circles from F have at most one common point in omegai1}. It is worth noting that to show that no circle passes through $q_i$ and $x_{i-1}$ at the same time, one repeats the proof that $\delta_i$ does not pass through $x_{i-1}$; see the beginning of Section~\ref{subsubsection elli in alphai qipi}.

\begin{lemma}
    \label{lemma any two circles from fi share at most one common point in omegai}
    Any two circles from $\mathcal F\setminus \mathcal F_i'$ have at most one common point in $\Omega_i$.
\end{lemma}

Suppose that there exists an $\mathcal F\setminus \mathcal F'_i$-MR region that lies in $\Omega_i$. Lemma~\ref{Motzkin-Rabin lemma} gives a point incident to exactly two circles from $\mathcal F\setminus \mathcal F'_i$. By the definition of $\mathcal F'_i$, it is distinct from $x_i$. As shown above, $x_i$ is the only common point of any two arcs of the form $\sigma \cap D_{\alpha_{i}}$, where $\sigma \in \mathcal F_i'$. Hence, the obtained point is incident to at most one circle from $\mathcal F_i'$, so it is a light point. Therefore, it remains to find an $\mathcal F\setminus \mathcal F_i'$-MR region in $\Omega_i$.

Let us show that $\beta_{i-1}(x_{i-1}s_i)\cup\delta_i(s_iq_i)$ contains an intersection point. Every circle from $\mathcal F'_i$ enters $\inter\Omega_i$ at $x_i$ and so meets $\partial\Omega_i$ at another point. Since the arcs $\alpha_i(x_{i-1}x_i)$ and $\alpha_i(x_iq_i)$ are intersection-free, for each $\sigma \in \mathcal F_i'$, the intersection $\sigma \cap (\beta_{i-1}[x_{i-1}s_i]\cup\delta_i[s_iq_i])$ is non-empty. So, for each $\sigma \in \mathcal F_i'$, choose one point from that intersection. Since $x_i$ is the only common point of any two arcs of the form $\sigma\cap D_{\alpha_{i}}$, where $\sigma\in \mathcal F_i'$, the chosen points are distinct. If a circle from $\mathcal F_i'$ passes through $x_{i-1}$, then by~\eqref{equation sigma passes through xi and xi1}, this circle is $\gamma_i=\beta_{i-1}$, that is, $\ell_i=x_i$, a contradiction to the assumption from the beginning of this subsection. Therefore, no circle from $\mathcal F'_i$ passes through $x_{i-1}$. Since there are at least three circles in $\mathcal F_i'$, one of the chosen points lies in $\beta_{i-1}(x_{i-1}s_i)\cup\delta_i(s_iq_i)\subset \inter D_{\alpha_{i}}$. Denote this point by $z_i$; see Figure~\ref{figure f''-motzkin-rabin region}.

Without loss of generality, assume that $z_i\in\delta_i(s_iq_i)\subset \inter D_{\alpha_{i}}$. If $z_i$ is a light point, then there is nothing to prove. Since $z_i\in \inter D_{\alpha_{i}}$ and exactly one circle from $\mathcal F_i'$ passes through $z_i$, there are at least two distinct circles from $(\mathcal F\setminus \mathcal F_i' )\setminus \{\delta_i\}$ passing through $z_i$. Choose two such circles. Each of them enters $\inter \Omega_i$ at $z_i$, so meets the boundary of $\Omega_i$ at another point; see the circles passing through $z_i$ in Figure~\ref{figure f''-motzkin-rabin region}. By Lemma~\ref{lemma any two circles from fi share at most one common point in omegai}, each of these two circles does not intersect the arc $\delta_i[s_iq_i]$ at a point other than $z_i$. Since neither circle belongs to $\mathcal F_i'\cup \{\alpha_{i}\}$, neither passes  through $x_i$. Since the arcs $\alpha_i(x_{i-1}x_i)$ and $\alpha_i(x_iq_i)$ are intersection-free, these circles intersect the arc $\beta_{i-1}[x_{i-1}s_i)$. Therefore, one of these circles, together with $\delta_i$ and $\beta_{i-1}$, bounds a triangular region contained in $\Omega_i$, while the other enters the interior of this region at $z_i$; see the blue region in Figure~\ref{figure f''-motzkin-rabin region}. By Lemma~\ref{lemma any two circles from fi share at most one common point in omegai}, this is an $\mathcal F\setminus \mathcal F'_i$-MR region. This completes the proof of the theorem.

\section{Discussion}
\label{section discussion}

\begin{figure}[ht]
    \centering
    \begin{tikzpicture}[scale=3, line cap=round, line join=round]

    \pgfmathsetmacro{\h}{1/sqrt(5)}
    \pgfmathsetmacro{\rho}{2/sqrt(5)}

    \pgfmathsetmacro{\az}{18}   
    \pgfmathsetmacro{\el}{24}   

    \pgfmathsetmacro{\phi}{(1+sqrt(5))/2}
    \pgfmathsetmacro{\normv}{sqrt(1+\phi*\phi)}

    \newcommand{\RotatePoint}[3]{%
        \pgfmathsetmacro{\xa}{cos(\az)*(#1) - sin(\az)*(#2)}%
        \pgfmathsetmacro{\ya}{sin(\az)*(#1) + cos(\az)*(#2)}%
        \pgfmathsetmacro{\za}{#3}%
        \pgfmathsetmacro{\Xr}{\xa}%
        \pgfmathsetmacro{\Yr}{cos(\el)*\ya - sin(\el)*\za}%
        \pgfmathsetmacro{\Zr}{sin(\el)*\ya + cos(\el)*\za}%
    }

    \newcommand{\DrawProjectedCircle}[3]{%
        \RotatePoint{#1}{#2}{#3}%
        \pgfmathsetmacro{\s}{sqrt(max(\Xr*\Xr + \Yr*\Yr,0.000001))}%
        \pgfmathsetmacro{\cx}{\h*\Xr}%
        \pgfmathsetmacro{\cy}{\h*\Yr}%
        \pgfmathsetmacro{\ux}{\rho*(-\Yr/\s)}%
        \pgfmathsetmacro{\uy}{\rho*( \Xr/\s)}%
        \pgfmathsetmacro{\vx}{\rho*(-\Zr*\Xr/\s)}%
        \pgfmathsetmacro{\vy}{\rho*(-\Zr*\Yr/\s)}%

        \begin{scope}[shift={(\cx,\cy)}, cm={\ux,\uy,\vx,\vy,(0,0)}]
            \foreach \k in {0,...,35} {%
                \pgfmathsetmacro{\tA}{10*\k}%
                \pgfmathsetmacro{\tB}{10*(\k+1)}%
                \pgfmathsetmacro{\tM}{5*(2*\k+1)}%
                \pgfmathsetmacro{\depthraw}{\h*\Zr + \rho*\s*sin(\tM)}%
                \pgfmathsetmacro{\depth}{max(-1,min(1,\depthraw))}%
                \ifdim \depth pt > 0pt
                    \pgfmathsetmacro{\lw}{0.45 + 0.45*\depth}%
                    \draw[black, line width=\lw pt]
                        (\tA:1) arc[start angle=\tA, end angle=\tB, radius=1];
                \else
                    \pgfmathsetmacro{\lw}{0.10 + 0.08*(\depth+1)}%
                    \draw[black!70, dashed, line width=\lw pt]
                        (\tA:1) arc[start angle=\tA, end angle=\tB, radius=1];
                \fi
            }%
        \end{scope}
    }

    \draw[line width=0.35pt] (0,0) circle[radius=1];

    \foreach \x/\y/\z in {
        0/1/\phi,
        0/1/-\phi,
        0/-1/\phi,
        0/-1/-\phi,
        1/\phi/0,
        1/-\phi/0,
        -1/\phi/0,
        -1/-\phi/0,
        \phi/0/1,
        \phi/0/-1,
        -\phi/0/1,
        -\phi/0/-1
    }{
        \DrawProjectedCircle{\x/\normv}{\y/\normv}{\z/\normv}
    }

    \foreach \x/\y/\z in {
        0/1/\phi,
        0/1/-\phi,
        0/-1/\phi,
        0/-1/-\phi,
        1/\phi/0,
        1/-\phi/0,
        -1/\phi/0,
        -1/-\phi/0,
        \phi/0/1,
        \phi/0/-1,
        -\phi/0/1,
        -\phi/0/-1
    }{
        \RotatePoint{\x/\normv}{\y/\normv}{\z/\normv}
        \fill (\Xr,\Yr) circle[radius=0.012];
    }

\end{tikzpicture}
    \caption{Each intersection incident to 5 circles}
    \label{figure spherical configuration}
\end{figure}
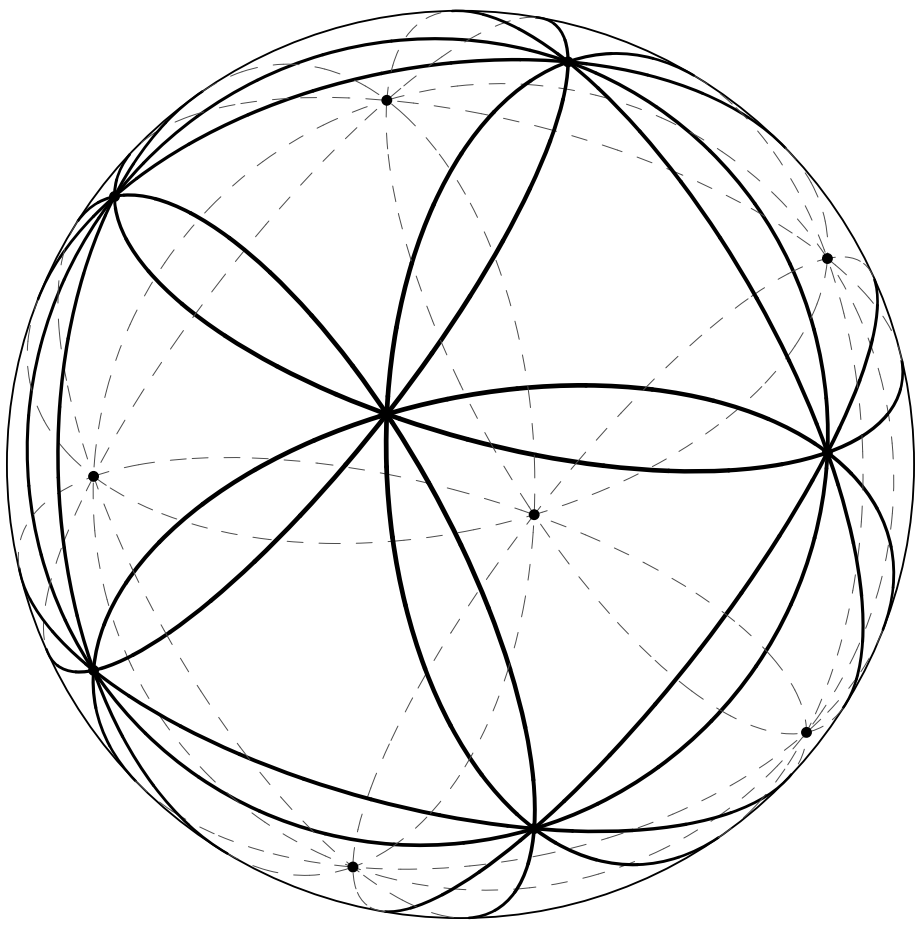

Figure~\ref{figure spherical configuration} shows an arrangement of $12$ congruent circles on the sphere associated with the vertices of a regular icosahedron. Each intersection point is incident to exactly $5$ circles, and no two circles are tangent. Thus, the spherical analogue of Theorem~\ref{theorem:main} fails. 

It is also worth mentioning that the proof of Theorem~\ref{theorem:main} is not specific to the Euclidean norm. In fact, the same argument works, with only minor modifications, for arbitrary centrally symmetric convex curves. \textit{If $\mathcal F$ is a finite family of translates of the unit circle of a normed plane, at least one pair of which intersects, and no two members of $\mathcal F$ are tangent, then $\mathcal F$ has a light point.} Here, under the no-tangency assumption, we mean that any two translates either are disjoint or intersect at exactly two points. We leave this theorem without proof.

\subsection*{Acknowledgements}

The authors are grateful to Rom Pinchasi for his collaboration during the early stages of this project, for numerous fruitful discussions, and for suggesting several useful ideas. After further development and in combination with the new approach introduced in Section~\ref{subsection approach}, these ideas contributed to the proof presented in this paper. Rom Pinchasi chose not to be listed as a coauthor of this work.

No AI model is used in the discovery or proof of any mathematical result presented in this paper.

\subsection*{Funding}
A.P. is partially supported by the NSF grant DMS 2349045.

\subsection*{Data availability statement}
Data sharing not applicable to this article as no datasets were generated or analysed during the current study.

\printbibliography

\end{document}